\documentclass[11pt]{amsart}

\usepackage[T1]{fontenc}
\usepackage[utf8]{inputenc}
\usepackage[english]{babel}
\usepackage{amscd,amsmath,amsthm,amssymb}
\usepackage{mathtools}
\usepackage{mathrsfs}
\usepackage{comment}
\usepackage{xcolor}   
\usepackage{array}
\usepackage{caption}
\usepackage{mathabx}
\usepackage{standalone}
\usepackage{scalerel}
\usepackage{csquotes}
\usepackage{bm}

\usepackage{accents} 

\usepackage{xr-hyper}      

\usepackage{enumitem}
\setlist[enumerate]{label=\textnormal{(\arabic*)}}

\definecolor{cadmiumgreen}{rgb}{0.0, 0.42, 0.24}
\usepackage[
  colorlinks,
  citecolor=cadmiumgreen,
  pdfstartview ={FitV},
]{hyperref}
\hypersetup{
  pdfauthor={Omid Amini, Matthieu Piquerez, Lyuhui Wu},
  pdftitle={Mixed differential calculus and Monge--Ampère equations on tropical varieties}}

\usepackage[
  alphabetic,
  msc-links,
  nobysame,
  lite,
]{amsrefs}

\usepackage{tikz, tikz-cd}
\usetikzlibrary{calc, backgrounds, quotes, arrows.meta}

\usepackage[left=3cm,top=3.5cm,right=3cm]{geometry}
\usepackage{todonotes} 

\def\roundface#1#2[#3]{\fill[#3] (I) -- (I#1) .. controls ($.3*(I#1)+.7*(I#1#1#2)$) and ($.3*(I#1#2)+.7*(I#1#1#2)$) .. (I#1#2) .. controls ($.3*(I#1#2)+.7*(I#2#1#2)$) and ($.3*(I#2)+.7*(I#2#1#2)$) .. (I#2) -- cycle}

\newtheorem{thm}{Theorem}[section]

\newtheorem{lemma}[thm]{Lemma}

\newtheorem{prop}[thm]{Proposition}

\newtheorem{cor}[thm]{Corollary}

\newtheorem*{theoremA}{Theorem A}
\newtheorem*{theoremB}{Theorem B}
\newtheorem*{theoremC}{Theorem C}

\newtheorem*{theoremD'}{Theorem D'}

\theoremstyle{definition}
\newtheorem{defii}[thm]{Definition}

\newenvironment{defi}
  {\pushQED{\qed}\defii}
  {\popQED\enddefii}
\newtheorem{remm}[thm]{Remark}
\newenvironment{remark}
  {\pushQED{\qed}\remm}
  {\popQED\endremm}
\newtheorem{exx}[thm]{Example}
\newenvironment{example}
  {\pushQED{\qed}\exx}
  {\popQED\endexx}
\newtheorem{cccv}[thm]{Convention}
\newenvironment{convention}
  {\pushQED{\qed}\cccv}
  {\popQED\endcccv}
\numberwithin{equation}{section}

\newcommand{\resp}{\textit{resp.}\ }

\newcommand{\Q}{\mathbb{Q}}
\newcommand{\N}{\mathbb N}
\newcommand{\R}{\ssub{\mathbb{R}}}
\newcommand{\Z}{\ssub{\mathbb{Z}}}

\newcommand{\bul}{\bullet} 

\renewcommand{\emptyset}{\varnothing}

\newcommand{\rquot}[2]{#1\big/#2}
\newcommand{\rest}[1]{\raisebox{-1pt}{$\vert$}_{#1}}

\newcommand{\nC}{\ssub{C}!}

\let\oldchi\chi
  \newcommand{\raisechi}[2]{\raisebox{.4ex}{$#1#2$}}
  \renewcommand{\chi}{{\mathpalette\raisechi\oldchi}}

\makeatletter
\let\oldsum\sum
\renewcommand{\sum}{\@ifnextchar_\@mysum\oldsum}
\def\@mysum_#1{\oldsum_{\substack{#1}}}
\let\oldbigoplus\bigoplus
\renewcommand{\bigoplus}{\@ifnextchar_\@mybigoplus\oldbigoplus}
\def\@mybigoplus_#1{\oldbigoplus_{\substack{#1}}}
\let\oldprod\prod
\renewcommand{\prod}{\@ifnextchar_\@myprod\oldprod}
\def\@myprod_#1{\oldprod_{\substack{#1}}}
\makeatother

\let\oldbigwedge\bigwedge
\renewcommand{\bigwedge}{{\textstyle\oldbigwedge\!}}

\DeclareMathOperator{\cl}{cl} 
\DeclareMathOperator{\ord}{ord} 
\DeclareMathOperator{\sed}{sed} 
\DeclareMathOperator{\SedT}{Sed} 
\newcommand{\reg}{\mathrm{reg}}
\DeclareMathOperator{\gyss}{Gys} 
\newcommand{\gys}{\ssub{\gyss}!}
\DeclareMathOperator{\ress}{Res} 
\newcommand{\res}{\ssub{\ress}!}
\newcommand{\bargys}{\ssub{\bar\gyss}!}
\DeclareMathOperator{\id}{id} 

\renewcommand{\u}{\mathbf u} 
\renewcommand{\v}{\mathbf v} 
\newcommand{\w}{\mathbf w} 
\newcommand{\trop}{\mathrm{trop}} 
\newcommand{\eR}{\mathbb T} 
\newcommand{\e}{\ssub{\mathfrak e}!} 
\newcommand{\f}{{\textnormal{\textsl{\textsf f}}}} 
\renewcommand{\P}{\mathbb P} 
\newcommand{\TP}{\mathbb{TP}} 
\newcommand{\bbU}{\ssub[-1pt]{\mathbb U}}
\newcommand{\bbO}{\ssub[-1pt]{\mathbb O}}
\renewcommand{\div}{\mathrm{div}} 
\newcommand{\ssT}{\ssub{T}!} 

\newcommand{\calZ}{\ssub{\mathcal Z}!}
\newcommand{\dual}{{^*}} 
\newcommand{\CC}{\mathcal C} 

\newcommand{\imathh}{\ssub{\imath}!}
\newcommand{\imathb}{\ssub{\comp{\imath}}!}
\renewcommand{\d}{\ssub{{\partial}}!} 
\newcommand{\parr}{{\scaleto{/\!/}{6pt}}} 
\newcommand{\nvect}{\ssub{\mathfrak n}!} 
\newcommand{\barnvect}{\ssub{{\bar{\mathfrak n}}}!}
\newcommand{\x}{\textsc{x}} 
\newcommand{\y}{\textsc{y}} 
\newcommand{\z}{\textsc{z}} 

\newcommand{\st}{\bigm|} 
\newcommand{\Hom}{\ssub{\mathrm{Hom}}} 
\newcommand{\RpMod}{\mathcal M} 

\newcommand{\abs}[1]{\lvert #1\rvert} 

\newcommand{\shiftcomp}[2][0]{{}\mkern#1mu\overline{\mkern-#1mu#2}}
\newcommand{\comp}[1]{\ifx#1N \shiftcomp[3]{#1}\else\ifx#1X \shiftcomp[3]{#1}\else\ifx#1Z \shiftcomp[3]{#1}\else\ifx#1F \shiftcomp[3]{#1} \else \shiftcomp{#1}\fi\fi\fi\fi} 

\newcommand{\X}{\mathfrak X}

\renewcommand{\bar}{\comp}
\renewcommand{\dh}{\d}
\newcommand{\dhb}{\ssub{\bar\d}!}
\newcommand{\dm}{\ssub{\bm \partial}!}
\newcommand{\dmb}{\ssub{\bar\dm}!}

  \newcommand{\dims}[1]{\ss{d}_{#1}}
\newcommand{\suppaux}[2]{\scalebox{1}[1.4]{$#1\lvert$}#2\scalebox{1}[1.4]{$#1\rvert$}}
  \newcommand{\supp}[1]{\mathpalette\suppaux{#1}}
\newcommand{\conezero}{{\underline0}} 

\newcommand{\subface}{\prec}
\newcommand{\subfaceq}{\preceq}
\newcommand{\ssubface}{\mathbin{\mathchoice
  {\subface\!\!\!\cdot}%
  {\subface\!\!\!\cdot}%
  {\subface\!\cdot}%
  {\subface\!\cdot}%
}} 
\newcommand{\supface}{\succ}
\newcommand{\supfaceq}{\succeq}
\newcommand{\ssupface}{\mathbin{\mathchoice
  {\cdot\!\!\!\supface}%
  {\cdot\!\!\!\supface}%
  {\cdot\!\supface}%
  {\cdot\!\supface}%
}}

\newcommand{\cycl}{\mathrm{cl}} 

\newcommand{\maxideal}{\mathfrak m}

\newcommand{\Trop}{\mathrm{Trop}}

\newcommand{\uniform}{\mathsf{t}}

\newcommand{\weight}{\ssub{\varpi}!}

\newcommand{\Spec}{\mathrm{Spec}}

\newcommand{\NN}{{\mathpalette\doscaleNN\relax}}
\newcommand{\doscaleNN}[2]{\ssub{\scalebox{.9}{$#1\mathcal N$}}!}

\renewcommand{\a}{\ssub{\mathfrak a}!}
\renewcommand{\b}{\ssub{\mathfrak b}!}
\newcommand{\rec}{\mathrm{rec}}

\newcommand{\Radonp}{\ssub{\mathrm{Radon}}!_{\ge 0}}

\newcommand{\MA}{\ssub{\mathrm{MA}}!}

\newcommand{\an}{{\mathrm{an}}}
\newcommand{\val}{{\mathrm{val}}}

\newcommand{\NA}{{\mathrm{NA}}}

\NewDocumentCommand{\ssub}{O{0pt} O{.9} m t! e{_^}}{
  #3%
  \IfValueT{#5}{
    \IfBooleanTF{#4}{\sb{\hspace{#1}\scaleobj{#2}{#5}}}{\sb{#5}}
  }
  \IfValueT{#6}{\sp{\scaleobj{#2}{#6}}}
}

\ExplSyntaxOn
\NewDocumentCommand{\tossub}{o o m}{
  \expandafter\let\csname old\cs_to_str:N #3\endcsname#3
  \renewcommand#3%
  {\ssub[#1][#2]{\csname old\cs_to_str:N #3\endcsname}}
}
\ExplSyntaxOff

\tossub\varpi
\tossub\deg
\tossub\omega
\tossub\nu
\tossub\rho
\tossub\varphi

\newcommand{\ssM}{\ssub{M}!}
\newcommand{\sswtM}{\ssub{\widetilde M}!}

\newcommand{\ssN}{\ssub[-1pt]{N}!}
\newcommand{\sswtN}{\ssub[-1pt]{\widetilde N}!}

\newcommand{\ssK}{\ssub[-1pt]{K}!}

\newcommand{\ssA}{\ssub{A}!}
\newcommand{\ssbarN}{\ssub[-1pt]{\bar N}!}
\newcommand{\ssbarT}{\ssub[-1pt]{\bar T}!}

\newcommand{\ssW}{\ssub[-1pt]{W}!}

\newcommand{\ssSigma}{\ssub{\Sigma}!}
\newcommand{\sssigma}{\ssub[-2pt]{\sigma}}
\newcommand{\sstau}{\ssub[-2pt]{\tau}}

\newcommand{\ssOmega}{\ssub{\Omega}!}

\newcommand{\barnu}{\ssub{\bar \nu}!}

\newcommand{\varX}{\ssub{\mathbf X}!}
\newcommand{\varY}{\ssub{\mathbf Y}!}

\newcommand{\varT}{\mathbf T}
\newcommand{\varL}{\mathbf L}
\newcommand{\varC}{\mathbf C}

\newcommand{\fanM}{\mathcal M}
\newcommand{\fanL}{\mathcal L}
\newcommand{\Sk}{\mathrm{Sk}}
\newcommand{\wt}{\mathrm{wt}}
\newcommand{\std}{\mathrm{std}}

\renewcommand{\setminus}{\smallsetminus}

\newcommand{\be}{\begin{equation}}
\newcommand{\ee}{\end{equation}}
\newcommand{\bes}{\begin{equation*}}
\newcommand{\ees}{\end{equation*}}
\newcommand{\ben}{\begin{eqnarray}}
\newcommand{\een}{\end{eqnarray}}
\newcommand{\bens}{\begin{eqnarray*}}
\newcommand{\eens}{\end{eqnarray*}}

\newcommand{\lms}{\longmapsto}
\newcommand{\ol}{\overline}

\newcommand{\codim}{\mathrm{codim}\ }

\newcommand{\vol}{\mathrm{vol}}
\newcommand{\Supp}{\mathrm{Supp}}

\newcommand{\MongeA}{Monge--Amp\`ere }

\newcommand{\PSH}{\mathrm{PSH}}
\newcommand{\CPSH}{\mathrm{CPSH}}
\newcommand{\dCPSH}{\ssub{\mathrm{dCPSH}}!}
\newcommand{\appCPSH}{\ssub{\CPSH}!^{\mathrm{app}}}
\newcommand{\appdCPSH}{\dCPSH^{\mathrm{app}}}

\newcommand{\Conv}{\mathrm{Conv}}

\newcommand{\LConv}{\ssub{\mathrm{LConv}}!}
\newcommand{\appLConv}{\LConv^{\mathrm{app}}}

\newcommand{\PL}{\mathrm{PL}}
\newcommand{\Aff}{\mathrm{Aff}}
\newcommand{\PSm}{\mathrm{P}C^{^{\,\infty}}}

\newcommand{\co}{\mathrm{co}}

\newcommand{\interior}{\mathrm{int}}
\newcommand{\relint}{\mathrm{relint}}

\newcommand{\xo}{X_o}
\newcommand{\MW}{\ssub[-1pt]{\mathrm{MW}}!}
\newcommand{\MWp}{\MW^{\ge 0}}

\newcommand{\MAo}{\MA_{\omega}}

\newcommand{\olPi}{\ol{\Pi}}

\newcommand{\BC}{{\mathbb {C}}}

\newcommand{\BO}{{\mathbb {O}}} \newcommand{\BP}{{\mathbb {P}}}
 \newcommand{\BR}{{\mathbb {R}}}
 \newcommand{\BT}{{\mathbb {T}}}

\newcommand{\CK}{\ssub{{\mathcal {K}}}!} 
 
\newcommand{\CO}{{\mathcal {O}}}

 \newcommand{\CZ}{{\mathcal {Z}}}

\newcommand{\fa}{{\mathfrak{a}}}

 \newcommand{\fl}{{\mathfrak{l}}}
\newcommand{\fm}{{\mathfrak{m}}} 
 \newcommand{\fp}{{\mathfrak{p}}}
\newcommand{\fq}{{\mathfrak{q}}}

 \newcommand{\fL}{\ssub{\mathfrak{L}}!}

 \newcommand{\fX}{\ssub{{\mathfrak{X}}}!}

\newcommand{\valfield}{\mathbb{K}}
\newcommand{\valring}{\mathbb{K}^{\circ}}
\newcommand{\resfield}{\kappa}

\makeatletter
\let\@oldinfty\infty
\newcommand{\@sminfty}{{\hspace{-.02cm}\scaleto{\@oldinfty}{2.8pt}}} 
\newcommand{\@smsminfty}{_{\hspace{-.04cm}\scaleto{\@oldinfty}{2.8pt}}} 
\renewcommand{\infty}{{\mathchoice%
  {\displaystyle{\@oldinfty}}%
  {\textstyle{\@oldinfty}}%
  {\scriptstyle{\@sminfty}}%
  {\scriptscriptstyle{\@smsminfty}}}
}
\makeatother

\begin{document}
\title{Mixed differential calculus and Monge--Ampère equations on tropical varieties}

\allowdisplaybreaks

\author{Omid Amini}
\address{CNRS - LMO, Université Paris-Saclay}
\email{\href{omid.amini@universite-paris-saclay.fr}{omid.amini@universite-paris-saclay.fr}}

\author{Matthieu Piquerez}
\address{Nantes, France}
\email{\href{matthieupi2@yahoo.fr}{matthieupi2@yahoo.fr}}

\author{Lyuhui Wu}
\address{\shortstack[l]{LMO, Université Paris-Saclay, Orsay, France}}
\email{\href{lyuhui.wu@imj-prg.fr}{lyuhui.wu@imj-prg.fr}}

\date{\today}

\begin{abstract} Given a polyhedral complex composed of finitely many faces, a cohomology coefficient is a map that associates a finite dimensional graded algebra to each face,  and satisfies a set of basic properties with respect to inclusion of faces. 
In this paper, we introduce a differential calculus on polyhedral complexes enriched with a cohomology coefficient.
In this framework, differential forms on faces take values in the corresponding graded algebra, and satisfy compatibility conditions along common faces.

A tropical variety is a polyhedral space endowed with a positive weight function on its top dimensional faces that satisfies the so-called balancing condition. 
Each polyhedral structure on the tropical variety provides a natural choice of cohomology coefficients by associating to each face the combinatorial Chow ring of its star fan.
The associated differential calculus by the formalism turns out to be compatible under refinement of polyhedral structures. 
We thus obtain a mixed differential calculus in tropical geometry that offers the flexibility of working with tropical varieties as if they were smooth objects. 
We show that in dimension one, this recovers the existing differential calculus on metric graphs.

As an application of this framework, we define appropriate notions of semipositive forms, and define a Monge--Ampère operator in tropical geometry. 
We establish a Bedford--Taylor theory in this setting, and use it to properly formulate a tropical analogue of the Monge--Ampère equation. 
We prove a comparison theorem between non-Archimedean and tropical Monge--Ampère measures, and illustrate it in the setting of intermediate degenerating families of Calabi--Yau hypersurfaces.

\end{abstract}

\maketitle

\setcounter{tocdepth}{1}

\tableofcontents


\section{Introduction} 

The main objects of study in this paper are 
tropical varieties, and our objective in this work and its sequel is to develop a Kähler geometry and a corresponding pluripotential theory 
in the tropical setting.

Tropical geometry in dimension one is about the mathematics of metric graphs. 
Let $G=(V, E)$ be a finite connected graph with the set of vertices $V$ and the set of edges $E$, 
and let $\ell \colon E \to \R_+$ be an edge length function. The metric graph $\Gamma$ associated to the pair $(G,\ell)$ is the result of inserting an interval of length $\ell(e)$ between the two extremities of each edge $e$. Endowed with the path metric, $\Gamma$ is a compact metric space. The pair $(G,\ell)$ is a polyhedral structure on $\Gamma$ (sometimes called a model of $\Gamma$). In general, a metric graph admits infinitely many polyhedral structures.
Each polyhedral structure $(G, \ell)$ on $\Gamma$ yields a space of continuous edgewise smooth functions. 
 The metric graph Laplacian $\Delta$ associates to such a function $f$ the measure of total mass zero
\[
\Delta(f) = -\sum_{e\in E} f''d \theta_e - \sum_{v\in V} m_v\delta_v
\] 
where $d\theta_e$ is the Lebesgue measure on the edge $e$ in $\Gamma$, and $m_v$ is the sum of the outgoing slopes of $f$ along unit tangent vectors to $\Gamma$ at $v$.

The literature on analysis on metric graphs is rich. For example, for each Radon measure of total mass zero on $\Gamma$, 
it is known that the Poisson equation $\Delta(f)=\mu$ admits a solution which is unique up to addition by a constant. Moreover, $\Delta$ admits a discrete spectrum (with respect to the Lebesgue measure), and the metric graph trace formula relates this spectrum to the closed geodesic spectrum in $\Gamma$, providing a metric graph analogue of the Selberg's trace formula. 
We refer to~\cites{BR07, BK13, Post08} for a survey on analytic aspects of metric graphs. 

On the geometric side, it is now well-understood that metric graphs behave in many ways like Riemann surfaces. For example, the analogues of classical theorems in complex geometry for Riemann surfaces, such as Riemann--Roch, Abel--Jacobi, Torelli,
are established for metric graphs (see the survey paper~\cite{BJ16}).  Moreover, metric graphs can be understood as tropical (large scale) limits of Riemann surfaces. Under a tropical limit $S_t \to \Gamma$ for a one-parameter family  of 
compact Riemann surfaces $S_t$, the Laplace operator $\sqrt{-1}\dh\dhb$ on $S_t$ converges in an appropriate sense to the metric graph Laplacian $\Delta$, see~\cite[\S\,15.4]{AN22}. Moreover, the solution to the metric graph Poisson equation $\Delta(f)=\mu$  on $\Gamma$ describes the asymptotic behavior of the solutions to the Poisson equation $\sqrt{-1}\dh\dhb f_t=\mu_t$ on $S_t$ when the measures $\mu_t$ converge to $\mu$ in the tropical limit~\cite[\S\,16]{AN22}.

There have been several attempts to generalize the above picture to higher dimensional generalizations of metric graphs, called \emph{polyhedral spaces}. 
Roughly speaking, a polyhedral space is obtained by gluing a finite collection $\Pi$ of polyhedra called a \emph{polyhedral complex} along their common faces. 
A basic example of a polyhedral complex is given by a finite collection $\Pi$ of polyhedra in $\R^n$ verifying the following set of properties
\begin{itemize}
\item For $\sigma\in \Pi$ and $\tau$ a face of $\sigma$, then $\tau\in \Pi$.
\item For two elements $\eta, \sigma\in \Pi$ with nonempty intersection, $\eta\cap \sigma$ is a common face of $\eta$ and $\sigma$ (and belongs to $\Pi$ by the first property).
\end{itemize}
The union of these polyhedral complexes defines a polyhedral space in $\R^n$. As metric graphs, a polyhedral space admits in general infinitely many polyhedral complex structures.

The geometric realization of a simplicial complex is a polyhedral space. 
In this setting, Sullivan introduced a differential calculus in~\cite{Sul77} using facewise polynomial differential forms, generalizing smooth differential forms on manifolds to arbitrary simplicial complexes. However, 
Sullivan forms are purely topological, and are mostly useful in an algebraic topological framework. 
When the simplicial complex is the triangulation of a manifold, the discrete differential calculus developed in~\cite{DHLM05} provides a framework for approximating smooth differential calculus. 
The setting is closely related to Regge calculus in gravity~\cite{Reg61, CMS84}.

From a complex geometric perspective, higher dimensional generalization of metric graphs are tropical varieties. These are pure dimensional polyhedral spaces endowed with a tropical weight function that satisfies the balancing condition around codimension one faces.
Geometric realization of simplicial complexes are also
quite relevant to complex geometry,  they arise as the dual complex of a projective complex algebraic variety $\mathcal X$ with \emph{simple normal crossing} singularities. (This means that $\mathcal X$ is a union of finitely many smooth projective complex algebraic varieties of dimension $d$ meeting transversally; the dual complex encodes the combinatorial patterns of nonempty intersections.) 
Both tropical varieties and dual complexes arise as tropicalizations of families of smooth complex algebraic varieties: the first one by putting coordinates on the family, and the second by realizing the dual complex as a space of valuations living in the Berkovich non-Archimedean analytification of the family. 
A precise link between tropical varieties and dual complexes is provided by the concept of \emph{faithful tropicalization}, see~\cite{GRW16}.

A tropical analogue of complex differential calculus on real vector spaces was developed by 
Largerberg~\cite{Lag12}, and extended to a theory of smooth Dolbeault forms on tropical varieties by Chambert-Loir--Ducros~\cite{CD17}, and to a theory of $\delta$-forms by 
Gubler--Künnemann~\cite{GK08} and Mihatsch~\cite{Mih23}.

By analogy with the case of metric graphs, one may proceed first to develop a differential calculus on a polyhedral complex. Once this has been done, one needs as a second step to verify that refining the polyhedral complex structure (by breaking the polyhedra into smaller pieces), the two differential calculus on polyhedral complexes remain compatible. 
These two steps together would lead to a differential calculus on the polyhedral space.

The problem arises already in the first step of the above program. Indeed, at the boundary faces, the result of the derivation of a smooth form 
should take into account a boundary contribution in the sense of distributions. 
This quickly brings us out of the space of forms, forcing to work with the dual space of currents.

In this paper we introduce a way to remedy this issue by absorbing these boundary contributions in a graded (cohomological) algebra associated to each face. 
In a precise sense, the graded algebra remembers only the \emph{cohomology class} associated to the current which is the result of differentiation at the boundary of a face. 
For example, in the case of dual complexes of projective complex algebraic varieties  with simple normal crossing singularities, the graded algebra associated to each simplex can be taken to be 
 the Chow ring or the cohomology algebra of the complex variety associated to the simplex. 
 The result of differentiating a smooth function on the simplex $\sigma$ 
 at a boundary point lying on a codimension one face $\tau$ of  $\sigma$ 
 is an appropriate multiple of the class of the variety associated to $\sigma$ (seen as a hypersurface in the variety corresponding to $\tau$) 
 in the algebra associated to $\tau$, the multiple scalar given by 
 the slope of that function along a unit tangent vector at that point pointing to the interior of $\sigma$.

We apply this idea in this paper to develop a mixed 
differential calculus on tropical varieties that offers the flexibility of working with them as if they were smooth objects. Mixed forms incorporate both discrete and continuous features, the discrete contributions being encoded in the combinatorial Chow rings of the star fans along faces,  
while the continuous parts are tropical Dolbeault forms on polyhedra, arising from the work by 
Lagerberg~\cite{Lag12}. In this way, a mixed differential form is a sum of $(p,q)$-forms on simplices with values in the degree $k$-part of the corresponding Chow rings, for varying $p,q,k$.  

The smooth forms of Chambert-Loir--Ducros~\cite{CD17} become a subset of those mixed forms with values in the degree zero part of the Chow rings ($k=0$). In particular, we get a generalization to the piecewise smooth setting of their work.
 If the tropical variety is a tropical homology manifold in the sense of~\cite{AAPS} (i.e., locally the Poincaré duality holds), 
the $\delta$-forms of Gubler--Künnemann~\cite{GK17} can be recovered as specific types of mixed differential forms. While $\delta$-forms combine by definition both homological and cohomological features, mixed forms as actual differential forms, are purely cohomological. They therefore enjoy the nice properties of having a wedge product and admitting pullbacks under tropical morphisms. 
 We will provide a precise comparison to the above mentioned works, and discuss the existence of Green forms in the mixed differential calculus.

This framework allows us to formulate a notion of semipositive forms, and a Laplace operator acting on forms on tropical varieties. 
Our main application here is to define a tropical \MongeA operator and to formulate a tropical 
Monge--Ampère equation in tropical geometry. This is understood as a coupled system of partial 
differential equations on polyhedra of varying dimensions with boundary conditions along common faces governed by algebraic
relations in the corresponding Chow rings. 
The existence and uniqueness of solutions to tropical Monge--Ampère equations are elaborated in our companion work~\cite{APW2}, which develops a pluripotential theory in the tropical setting.

We prove a comparison theorem between tropical and non-Archiemedean \MongeA measures for piecewise smooth functions using toric geometry,  and as a geometric application, 
illustrate intermediate degenerations of Calabi--Yau hypersurfaces studied in~\cite{Li25Intermediate}.

\smallskip

In the rest of this introduction, we provide an overview of our constructions and results. 

\smallskip

\begin{center}
***
\end{center}

Let $\Pi$ be a simplicial polyhedral complex of dimension $d$. The dimension of $\sigma\in \Pi$ is denoted $\dims{\sigma}$. We write $\sigma \supface \tau$ if $\tau$ is a face of $\sigma$, and 
$\sigma \ssupface \tau$ if $\sigma\supface \tau$ and $\dims{\sigma}=\dims{\tau}+1$. 

\subsection{Mixed differential forms} A \emph{cohomology coefficient $A^\bul$} is the association of a graded $\R$-algebra 
  \[
  A^\bul(\sigma) =A^0(\sigma) \oplus \dots \oplus A^{d-\dims{\sigma}}(\sigma)
  \] 
to each $\sigma\in \Pi$, with $\dims{\sigma}$ the dimension of $\sigma$. 
(The graded algebra appearing in this paper are finite dimensional.) We require the following additional data:
\begin{enumerate}
\item A surjective \emph{degree map} 
\[
\deg_{\sigma}\colon A^{\bul}(\sigma) \to \R
\] 
 that vanishes on $A^j(\sigma)$ for all $j<d-\dims{\sigma}$.

 \smallskip

\item A \emph{restriction map} of graded algebras 
\[
\res_{\tau \subface \sigma} \colon A^\bul(\tau) \to A^\bul(\sigma)
\] 
for each pair of faces $\tau \subface \sigma$, which is functorial in the sense that 
 \[
 \res_{\delta \subface \sigma} = \res_{\tau \subface \sigma} \circ \res_{\delta \subface \tau}
 \]
for each triple $\delta \subface \tau \subface \sigma$ of elements in $\Pi$.

 \smallskip

 \item A \emph{Gysin map} of graded vector spaces
\[
\gys_{\sigma\supface \tau } \colon A^\bul(\sigma)\to A^{\bul+\dims{\sigma}-\dims{\tau}}(\tau),
\]
for each pair of faces $\tau \subface \sigma$, which is functorial in the sense that 
\[
\gys_{\sigma \supface \delta} = \gys_{\tau \subface \delta} \circ \gys_{\sigma \subface \tau}
\]
for each triple $\delta \subface \tau \subface \sigma$.
\end{enumerate}

The three collections of maps are required to verify the compatibility properties

\begin{enumerate}[resume]
\item For each quadruple $\delta \ssubface \tau, \tau'\ssubface \sigma$, we have 
\[
\gys_{\sigma \supface \tau'}\circ\res_{\tau\subface\sigma}  = \res_{\delta\subface\tau'}\circ \gys_{\tau\subface\delta}.
\]

\item For each pair $\tau \subface \sigma$ in $\Pi$, each $\x\in A^{\bul}(\tau)$ and $\y\in A^\bul(\sigma)$,
\[
\deg_\tau\bigl(\x\cdot \gys_{\sigma \supface \tau}(\y)\bigr)= \deg_{\sigma}\bigl(\res_{\tau\subface\sigma}(\x)\cdot \y\bigr).
\]
\end{enumerate}

If $X$ is a tropical variety of dimension $d$, with open part $\xo$, then a simplicial polyhedral structure $\comp\Pi$ on $X$ induces a simplicial polyhedral structure on $\xo$. 
In this case, the cohomology coefficient $A^\bul(\tau)$ is the Chow ring of the star fan $\Pi^\tau$ of $\tau$.
If $\Pi$ is the dual complex of a simple normal crossing complex algebraic variety, then $A^\bul(\tau)$ is the Chow ring of the stratum corresponding to $\tau$ for the numerical equivalence. (Tensoring with the cycle class map from Chow rings to cohomology rings, 
gives a theory of forms with values in cohomology rings.)

\smallskip

Let $\delta$ be an element of $\Pi$. Denote by $\ssT_\delta$ the linear subspace of $\sigma$ generated by the differences $x-y$ for $x,y\in \delta$, and let $\ssT_\delta^{^*}$ be its dual.
We assume in this paper that the polyhedra appearing in $\Pi$ are all rational, and denote by $\ssN_\delta$ the lattice of integer points of $\ssT_\delta$.  
 
Building on the formalism introduced by Lagerberg~\cite{Lag12}, we 
take a second copy $\ssbarT_\delta$ and $\ssbarN_{\delta}$ of $\ssT_\delta$ and $\ssN_{\delta}$, respectively. Let $\ssbarT^{^*}_\delta$ be the dual of $\ssbarT_\delta$, and set
\[
\ssW_{\delta} \coloneqq \ssT_{\delta} \oplus \ssbarT_{\delta} \quad \text{and}\quad \ssW_{\delta}^{^*} \coloneqq \ssT_{\delta}^{^*} \oplus \ssbarT_{\delta}^{^*}.
\]
We have a natural decomposition
\[ 
 \bigwedge^k \ssW_{\delta}^{^*} = \bigoplus_{p+q=k} \bigwedge^{p,q} \ssW_\delta^{^*}, \qquad \bigwedge^{p,q} \ssW_\delta^{^*} = \bigwedge^p\ssT_{\delta}^{^*}\otimes \bigwedge^q\ssbarT_\delta^{^*}.
\]

The isomorphism $\ssT_{\delta} \simeq \ssbarT_{\delta}$ given by the identity map induces an involution $\a \mapsto \bar\a$ on $\ssW_{\delta}$ given by
\[
  \begin{pmatrix}
   0 & \id\\
   \id & 0
    \end{pmatrix} 
    \colon \ssT_{\delta} \oplus \ssbarT_{\delta} \rightarrow \ssT_{\delta} \oplus \ssbarT_{\delta}
\]
that we call the \emph{tropical conjugation}. It extends naturally to $\bigwedge^k\ssW_{\delta}^{^*}$ for all integers $k$, and identifies $\bigwedge^{q,p}\ssW_\delta^{^*}$ with the tropical conjugate of $\bigwedge^{p,q}\ssW_{\delta}^{^*}$, for all integers $p,q$ with $p+q=k$.

\smallskip

For each face $\delta$ in $\Delta$, let $\nC^{^{\,\infty}}_\delta$ be the sheaf of smooth functions on $\delta$. The sheaf of \emph{real-valued tropical Dolbeault forms of bidegree $(r,s)$ on $\delta$} is
\[\nC^{^{\,\infty}}_\delta \otimes \bigwedge^{r,s}\ssW^{^*}_\delta.
\]
We refer to these sheaves as facewise tropical Dolbeault forms.

Consider the sheaf 
\[
\ssA^k(\delta)\otimes \nC^{^{\,\infty}}_\delta \otimes \bigwedge^{r,s}\ssW^{^*}_\delta
\]
that we view as  \emph{$A^k(\delta)$-valued tropical Dolbeault forms of bidegree $(r,s)$ on $\delta$}. For a triple of non-negative integers $p,q, k$, set
\[
\ssOmega^{p,q,k}_{\delta} \coloneqq  \ssA^k(\delta) \otimes   \nC^{^{\,\infty}}_\delta \otimes \bigwedge^{p-k, q-k}\ssW_\delta^{^*}.
\]
Each section of $\ssOmega^{p,q,k}_{\delta}$ is a $(p-k,q-k)$-tropical Dolbeault form that takes values in $\ssA^k(\delta)$. 
We view the elements of $A^k(\delta)$ attributing an extra bidegree $(k,k)$ so that the total degree of such a form is $(p-k,q-k)+(k,k)=(p,q)$. This is justified by the fact that, in practice, an element of $A^k(\delta)$ represents under the cycle class map a cohomology class of degree $2k$ lying in bidegree $(k,k)$ part of the Hodge structure. Using this convention, we set
\[
  \ssOmega^{p,q}_{\delta} \coloneqq \bigoplus_{k\geq 0} \ssOmega^{p,q,k}_{\delta}.
\]

We glue these sheaves using the two restriction maps induced by inclusion of faces. 
Namely, for $\tau \subface \delta$, we have the restriction map of facewise tropical Dolbeault forms
\[ \cdot\rest{\tau}\colon  \nC^{^{\,\infty}}_\delta \otimes\bigwedge^{\bul,\bul} \ssW_\delta^{^*} \to  \nC^{^{\,\infty}}_\tau \otimes \bigwedge^{\bul, \bul}\ssW_\tau^{^*}.
\]
This induces a map 
\[
\id\otimes\cdot\rest{\tau\subface\delta} \colon \ssOmega^{p,q,k}_{\delta} \to A^k(\delta) \otimes  \nC^{^{\,\infty}}_\tau \otimes \bigwedge^{p-k,q-k}\ssW^{^*}_{\tau}.
\]
The second restriction map is given by $\res_{\tau\subface \delta} \colon A^\bul(\tau)\to A^{\bul}(\delta)$ that yields
\[
\res_{\tau\subface\delta}\otimes \id \colon \ssOmega^{p,q,k}_{\tau} \to A^k(\delta) \otimes  \nC^{^{\,\infty}}_\tau \otimes \bigwedge^{p-k,q-k}\ssW^{^*}_{\tau}.
\]

The sheaf $\ssOmega^{p,q,k}$ of \emph{mixed $(p,q,k)$-forms with respect to $\Pi$} 
is the subsheaf of $\bigoplus_{\delta\in \Pi} \ssOmega^{p,q,k}_\delta$ 
whose sections are compatible under the two resriction maps above, 
for all pairs of elements $\tau \subface \delta$ in $\Pi$.  
In other words, $\ssOmega^{p,q,k}$ is obtained by gluing of the sheaves $\ssOmega^{p,q,k}_{\delta}$. The sheaf $\ssOmega^{p,q}$ of \emph{mixed $(p,q)$-forms with respect to $\Pi$} 
is defined as
\[
\ssOmega^{p,q} = \bigoplus_k \ssOmega^{p,q,k}.
\]
When we want to mention dependence on $\Pi$, we use $\ssOmega_\Pi$ instead of $\ssOmega$.

We define two differential operators
\[
\dm \colon \ssOmega^{\bul, \bul} \to \ssOmega^{\bul+1, \bul} \quad \textrm{and} \quad \dmb \colon \ssOmega^{\bul, \bul} \to \ssOmega^{\bul, \bul+1}
\]
on mixed differential forms. The operator $\dm\colon \ssOmega^{\bul,\bul} \to \ssOmega^{\bul+1,\bul}$ is defined as a sum 
\[
\dm \coloneqq \dm_{\parr} + \dm_{\perp}
\]
of a \emph{tangential part} $\dm_{\parr}$ of tridegree $(1,0,0)$, and a \emph{transversal part} $\dm_{\perp}$ of tridegree $(1,0,1)$. 

The operator $\dm_{\parr}$ is given by
  \[\dm_{\parr}\coloneqq \sum_{\delta}\dh_\delta \colon \ssOmega^{p,q,k} \to \ssOmega^{p+1,q,k},
  \]
where $\dh_\delta \colon \ssOmega^{p,q,k}\to \ssOmega^{p+1,q,k}$ is the restriction to $\ssOmega^{p,q,k} \subset \bigoplus_\delta \ssOmega^{p,q,k}_\delta$ of facewise tropical differentials 
$\dh_\delta \colon \ssOmega^{p,q,k}_\delta \to \ssOmega^{p+1,q,k}_\delta$ 
acting on $A^k(\delta)$-valued tropical  Dolbeault forms on $\delta$.

The operator $\dm_{\perp}$ 
 \[
 \dm_{\perp}\colon \ssOmega^{p,q,k} \to \ssOmega^{p+1,q,k+1}
 \]
takes care of the boundary contributions of the facewise differentiation by the $\dh_\delta$. This is obtained by absorbing the normal vector to a codimension one face $\gamma \ssubface \delta$ by a contraction (resulting in an operator of tridegree $(0,-1,0)$), and transforming it to the Chow ring by the Gysin map $A^k(\delta)\to A^{k+1}(\gamma)$ (resulting in an operator of tridegree $(1,1,1)$). 
The operator $\dmb$ has a similar description.

The formal definition is given in Section~\ref{sec:trop-diff-calculus} and requires an auxiliary data which allows to define an operator $\dh_\perp \colon \bigoplus_{\delta\in \Pi}\ssOmega_\delta^{\bul,\bul} \to \bigoplus_{\delta\in \Pi}\ssOmega_\delta^{\bul+1,\bul}$.
It is a nontrivial (and somehow miraculous) fact that the result of applying $\dm$ and $\dmb$ to a mixed form remains a mixed form, that is, it satisfies the gluing conditions imposed in the definition of mixed differentials.

\begin{theoremA}[Theorem~\ref{thm:diff-well-defined-p1}]
The restrictions of $\dm_{\parr}$ and $\dm_{\perp}$ to the subsheaf $\ssOmega^{\bul, \bul} \subseteq \bigoplus\limits_{\delta\in \Pi}\ssOmega_\delta^{\bul,\bul}$ induce 
\[
\dm_{\parr}  \colon \ssOmega^{\bul,\bul} \to \ssOmega^{\bul+1,\bul} \quad \textrm{,} \quad \dm_{\perp}  \colon \ssOmega^{\bul,\bul} \to \ssOmega^{\bul+1,\bul} \quad \textrm{and} \quad \dm = \dm_\parr+\dm_\perp \colon \ssOmega^{\bul,\bul} \to \ssOmega^{\bul+1,\bul}.
\]
The operator $\dm$ is well-defined, that is, it does not depend on the choice of the auxiliary data.

The same statements hold for $\dmb$.
\end{theoremA}
 We show the relations 
\[
\dm\dm=0, \quad \dmb\dmb=0, \,\,\text{and}\,\, \dm\dmb+\dmb\dm=0.
\]

Combining the degree map on the level of the coefficient rings $A^\bul$, and the integration of top-degree tropical Dolbeault forms on simplices, yield an integration operator acting on top-degree mixed forms. 
We prove a Stokes' theorem in this setting, see Theorem~\ref{thm:general_stokes_formula}.

\smallskip

The above formalism was designed with respect to a given polyhedral structure $\Pi$. Denote by $\ssOmega^{\bul,\bul}_\Pi$ the sheaf of mixed forms with respect to $\Pi$. 
We show that when refining the polyhedral structure $\Pi$ 
on the tropical variety to $\Pi'$, 
there is an embedding  $\ssOmega_\Pi^{\bul,\bul}\hookrightarrow \ssOmega_{\Pi'}^{\bul,\bul}$ which commutes with the  operators $\dm$ and $\dmb$, and integration of top-degree forms. 
Therefore, combining all the mixed differentials arising from different polyhedral structures, we get the sheaf of mixed differentials on the tropical variety
\[
\ssOmega^{\bul,\bul} = \lim_{\substack{\longrightarrow\\ \Pi}} \ssOmega^{\bul, \bul}_\Pi. 
\] 

We show in Section~\ref{sec:examples} that in dimension one, this recovers the differential calculus on metric graphs. We also give examples of mixed forms, and discuss the existence of  Green forms.

\smallskip

The main consequence is the existence of a $\dm\dmb$ operator
\[
\dm\dmb \colon \ssOmega^{\bul, \bul} \to \ssOmega^{\bul+1, \bul+1}
\]
behaving in the same way as its complex geometric analogue. Using this operator, we define semipositive forms and a \MongeA operator.

\subsection{Semipositive forms} Let $U$ be an open subset of a tropical variety $X$. We say that a function $u \colon U \to \BR$ is \emph{locally convex} if it is continuous and admits a local affine support at each point; see Section~\ref{sec:semipositive_forms} for more details.

A \emph{real closed semipositive $(1,1)$-form} (or simply a \emph{semipositive form}) on $X$ is a global section $\omega$  of $\ssOmega^{1,1}$ that satisfies the following property. For each point $x \in X$, there exists a neighborhood $U$ of $x$ and a locally convex function $h$ on $U$ such that $h\rest{U\cap \xo}$ is a section of $\ssOmega^{0,0}$ (that is, $h$ is piecewise smooth), 
and the restriction of $\omega$ to $U\cap \xo$ coincides with 
$\dm \dmb h\rest{U\cap \xo}$. If this holds, we refer to $h$ as a \emph{local potential} of $\omega$ on $U$. 
We say that $\omega$ is \emph{simplicial} if the local potentials of $\omega$ are piecewise linear. 

In Section~\ref{sec:semipositive_forms}, we show that each semipositive form can be decomposed at each point as the sum of a nef element of a Chow ring, and a symmetric semi-positive bilinear form on the tangent space of a polyhedron (see Proposition~\ref{prop:semipositivity_convexity}). 
A consequence of this result is the fact that the wedge product 
$\omega_1\wedge \dots \wedge \omega_d$ of $d$ semispotivie forms $\omega_1, \dots, \omega_d$ is a nonnegative Radom measure on the tropical variety, with support in $\xo$.

\subsection{\MongeA measures} We say that a locally convex function $u$ on an open subset of $X$ 
is \emph{locally approximable} by locally convex piecewise linear functions if for each point $x \in U$, there exists an open neighborhood $V$ of $x$ contained in $U$, and a sequence $u_i$ of locally convex piecewise linear functions on $V$, $i\in \mathbb{N}$, such that $u_i \rightrightarrows u$ on $V$. 
Denote by $\appLConv(U)$ the set of locally approximable locally convex functions on $U$. (In the sequel~\cite{APW2}, we will prove a tropical version of Demailly's regularization theorem which shows that 
every locally convex function on $U$ is approximable.) 

We define tropical \MongeA operators in Section~\ref{sec:tropical_monge_ampere}. We first develop a Bedford--Taylor theory in the local setting. The main result is Proposition~\ref{prop:Local_Bedford--Taylor_theory} which establishes
the existence of a \MongeA operator 
\bens
\MA \colon  \LConv^{\mathrm{app}}(U)^d &\longrightarrow& \Radonp(U)\\
(u_1, \dots, u_d) &\lms & \MA(u_1, \dots, u_d)
\eens
that extends continuously the operator on locally convex sections of $\ssOmega^{0,0}(U)$ given by 
\[
(u_1, \dots, u_d) \to \dm\dmb(u_1)\wedge \dots \wedge \dm\dmb(u_d).
\]

Given a semipositive form $\omega$ on $X$, we say that a piecewise linear function $\varphi$ on $X$ is an \emph{$\omega$-psh function} if for each point $x \in \xo$, there exists a neighborhood $U$ of $x$ such that $\omega$ admits a local potential $h$ on $U$, and for any such $h$, we have $h+\varphi \in \LConv(U)$. 
We use $\PSH_{\omega} \cap \PL(X) $ to denote the class of piecewise linear $\omega$-psh functions on $X$.

Given a collection $\omega_1, \dots, \omega_d$ of simplicial semipositive forms on $X$, define the \MongeA operator on $\PSH_{\omega_1} \cap \PL(X) \times \dots \times \PSH_{\omega_d} \cap \PL(X)$ by sending  
$(\varphi_1, \dots, \varphi_d)$ to the nonnegative Radon measure $(\omega_1+\dm\dmb\varphi_1)\wedge \dots \wedge (\omega_d+\dm\dmb\varphi_d)$.

We then extend the Bedford--Taylor theory to the global setting for tropical varieties embedded in a tropical toric variety. 
In such a case, we fix a semipositive simplicial form $\theta$ 
defined on the tropical toric variety. Their restriction to $X$ is a semipositive simplicial form that we denote by $\theta$ as well. 
We say that a function $\varphi$ on $X$ is an \emph{approximable 
$\omega$-PSH function on $X$}  if there exists a decreasing sequence of positive reals $\{\epsilon_k\}_{k \ge 1}$ with $\epsilon_k \to 0$, and a sequence $\{\varphi_k\}_{k \ge 1}$ with $\varphi_k \in \PSH_{\omega+\epsilon_k \theta} \cap \PL(X)$ for all $k$,  such that $\varphi_k \rightrightarrows \varphi$ as $k\to \infty$. 
We denote by $\appCPSH_{\omega}(X)$ the space of approximable $\omega$-PSH function on $X$. (Our regularization theorem in~\cite{APW2} implies that this is the set of finite-valued continuous $\omega$-psh functions on $X$.) 

Our main result in this section is the following.

\begin{theoremB}[Theorem~\ref{thm:projective_Bedford--Taylor_theory}]
  For each tuple $(\omega_1, \dots, \omega_d)$ of semipositive forms, there exists a unique operator  
  \begin{align*}
  \MA_{\omega_1, \dots, \omega_d} \colon \appCPSH_{\omega_1}(X) \times \dots \times \appCPSH_{\omega_d}(X)  &\longrightarrow \Radonp(X)\\
  (\varphi_1, \dots, \varphi_d) &\lms \MA_{\omega_1, \dots, \omega_d} (\varphi_1, \dots, \varphi_d)
  \end{align*}
  which continuously extends the \MongeA operator on $\PSH_{\omega_1} \cap \PL(X) \times \cdots \times \PSH_{\omega_d} \cap \PL(X)$. This operator is locally described by the local \MongeA operator defined above, and is multilinear.
\end{theoremB}
We show in Theorem~\ref{thm:projective_Monge-Ampere-measure-takes-no-mass-boundary} that $ \MA_{\omega_1, \dots, \omega_d}(\varphi_1, \dots, \varphi_d)$ has no mass on the infinity boundary, that is, it is suppored in the open part $\xo$.

\smallskip

When $\omega_1=\dots=\omega_d=\omega$ and $\varphi_1=\dots =\varphi_d=\varphi$, we simply write $\MA_\omega(\varphi)$ or $\MA_{\omega,\trop}(\varphi)$.
  
\subsection{Comparison theorem} In Section~\ref{sec:comparison_theorem}, we prove a comparison theorem between tropical and non-Archimedean psh functions and \MongeA measures. 
Let $\varX$ be a projective algebraic variety over an algebraically closed complete non-Archimedean valued field $\mathbb K$ embedded in a projective toric variety. Let 
$X$ be its tropicalization. Let $\varX^{\an}$ be the Berkovich analytification of $\varX$, and 
\[
\Trop \colon \varX^{\an} \to X
\]
be the tropicalization map.

Let $\omega$ be a polarization on $\varX$ defined by a toric ample line bundle bundle on the ambient toric variety. 
Then, $\omega$ induces a semipositive form on $X$ that we denote by $\omega$ as well. 

Denote by $\CPSH_{\omega, \NA}(\varX^{\an})$ the set of continuous finite-valued $\omega$-psh function on $\varX^{\an}$ in the sense of~\cite{BFJ15}.
Our main result in this section is the following.
\begin{theoremC}[Theorem~\ref{thm:comparison}] Let $\varphi \in \appCPSH_{\omega}(X)$. Then, $\varphi\circ\Trop\in \CPSH_{\omega, \NA}(\varX^{\an})$.
Moreover, the following equality between the measures on $X$ holds:
  \[
  \Trop_*(\MA_{\omega, \NA}(\varphi\circ\Trop)) = \MA_{\omega, \trop}(\varphi).
  \] 
\end{theoremC}
Here, $\MA_{\omega, \NA}(\varphi\circ\Trop)$ is the non-Archimedean \MongeA measure on $\varX^{\an}$ associated to the non-Archimedean 
$\omega$-PSH function $\varphi\circ\Trop$ defined in~\cite{BFJ15}, and $\Trop_*(\MA_{\omega, \NA}(\varphi\circ\Trop))$ is its pushout to $X$ using the tropicalization map. The measure 
$\MA_{\omega, \trop}(\varphi)$ is the tropical \MongeA measure on $X$ associated to $\varphi$.

A comparison theorem for piecewise linear functions was established in \cite[Thm.\,18.5.5]{CLD}, and \cite[Thm.\,10.5]{GK17} provides a proof for piecewise linear functions using the formalism of $\delta$-forms. 
The above theorem extends these results to the piecewise smooth setting; its proof uses a different approach. 

\subsection{Calabi--Yau hypersurfaces}
In the last section of this paper, we consider the intermediate degenerations of Calabi--Yau hypersurfaces studied in~\cite{Li25Intermediate}, and 
give a direct comparison between the solution to the non-archimedean Monge--Ampère equation and an optimal transport problem. 
This provides an arguably more transparent proof of a result previously derived via more involved complex-analytic techniques.

\subsection{Related work} 
Potential theory on finite and compact metric graphs (known as abstract tropical curves) 
has a long history, see e.g.~\cites{Post, KN23, Kurasov}, and~\cites{Zha93, Thu05, BR10} for connections to arithmetic geometry.

Tropical Monge--Ampère equation on tropical toric varieties and tropical hypersurfaces is studied in~\cites{BGJK25} and \cites{HJMM22, Li23Fano, AH23}, respectively.

The recent work \cite[\S\,8]{BGK25} discusses defining \MongeA measures for piecewise smooth functions (metrics) using $\delta$-forms. A comparison theorem for piecewise smooth metrics may be deduced from their approach by developing a Bedford--Taylor theory for $\delta$-forms.

 Finally, we note that a work~\cite{BMPS26} parallel to the work of the authors contains results overlaping partially with the material presented in this article. 
 For tropical varieties embedded in projective tropical spaces, 
the authors formulate a tropical Monge--Ampère equation by associating \MongeA measures to PL functions via intersection products of tropical cycles, and extend it by developing a Bedford--Taylor theory~\cite[Thm.\,4.13]{BMPS26}. We also mention that right before releasing this work, Yanbo Fang informed us that he has obtained similar calculations to what we do in Section~\ref{sec:intermediate_degeneration}.

\subsection*{Acknowledgment} The work presented in this paper was initiated in 2021 after an online reading group organized by Sébastien Boucksom on the work of Yang Li on a non-Archimedean approach to the metric SYZ conjecture.
 We thank him for discussions and comments on earlier drafts of this paper. 
We thank Ana Botero, Enrica Mazzon, and L\'eonard Pille-Schneider for agreeing to exchange the drafts of our papers before their release. 
We thank all three of them, as well as José Ignacio Burgos Gil, Antoine Ducros, and Charles Favre for their helpful suggestions and comments on earlier versions of this work.

The first author was partially supported by ANR (AdAnAr project, ANR-24-CE40-6184). The first and third authors are supported by the SpringBoard package of Université Paris--Saclay. The second author received funding from the European Research
Council under the European Union’s Horizon 2020 research and innovation program
(grant N. 101001995).

\subsection*{AI statement} The mathematical ideas, results, and proofs presented in this paper are all work of the authors. LLM was used occasionally for English grammatical assistance.


\section{Tropical varieties} \label{sec:tropical_varieties}

In this section, we briefly recall basic definitions and results on tropical varieties, closely following \cite{JSS19, AP-tht, ACM}, to which we refer for further details.

\subsection{Polyhedra} Let $N$ be a free abelian group of finite rank, with dual $M = \ssN^\dual = \Hom(N,\Z)$.   Denote by $\ssN_{\Q}, \ssN_{\R}, \ssM_{\Q}, \ssM_{\R}$ the associated rational and real vector spaces, so that $\ssM_{\Q} = \ssN_{\Q}^\dual$ and $\ssM_{\R} = \ssN_{\R}^\dual$.  
Denote the pairing between $M$ and $N$ by $\langle\cdot\,,\cdot\rangle$.

An \emph{affine half-space} in $\ssN_\R$ is a set of the form 
 \[
 \{ v \in \ssN_{\R} \mid \langle u,v\rangle \leq b \}
 \] 
 with $u \in \ssM_{\R}$ and $b \in \R$.  It is called \emph{rational} if $u\in \ssM$. It is \emph{linear} if $b=0$.

 A nonempty intersection of finitely many affine (\resp linear) half-spaces is called a \emph{polyhedron} (\resp \emph{polyhedral cone}). It is called \emph{rational} if the half-spaces can be chosen rational. A compact polyhedron is called a \emph{polytope}.

 Often we drop polyhedral and simply use cone when refering to polyhedral cones.
 The cone $\{0\}$ is written $\conezero$; it is contained in any cone $\sigma$.

 A \emph{face}  of a polyhedron $P$ is a nonempty intersection $\{ v \in \ssN_{\R} \mid \langle u,v\rangle = b \}\cap P
$ such that with $P$ lives in the affine half-space $ \{ v \in \ssN_{\R} \mid \langle u,v\rangle \leq b \}
$. Note that each face is a polyhedron itself. 
 The \emph{relative interior} of $P$ denoted by $\relint(P)$ is the complement in $P$ of the union of its proper faces.

 For polyhedral $P,Q$ we write $Q \subfaceq P$ if $Q$ is a face of $P$. We write $Q\ssubface P$ if $Q$ is a face of codimension one in $P$. 

 For a polyhedral cone $\sigma \subset \ssN_{\R}$, let $\ssN_{\sigma,\R}$ be the real span of $\sigma$ and set  
\[
  \ssN_{\R}^{\sigma} \coloneqq \rquot{\ssN_{\R}}{\ssN_{\sigma,\R}}.
\]
We write $\dims \sigma = \dim \ssN_{\sigma,\R}$. A one-dimensional cone is called a \emph{ray}. If $\sigma$ is rational, we get full-rank lattices $\ssN_{\sigma} = N\cap \ssN_{\sigma,\R} \subset \ssN_
{\sigma,\R}$ and $\ssN^{\sigma} =\rquot{N}{\ssN_\sigma} \subset \ssN_{\R}^{\sigma}$. A rational ray $\rho$ is generated by its \emph{primitive vector} denoted $\e_{\rho}$, uniquely defined by the property that $N\cap \rho = \Z_{\geq 0}\e_{\rho}$.

A face of a cone $\sigma$ is a subset $\tau$ of the form $\sigma \cap u^\perp$ for an element $u \in M_{\mathbb R}$ which is nonnegative on $\sigma$.
 In this case, $\tau$ itself is a polyhedral cone. 
 A face $\rho\subfaceq \sigma$ of dimension one is called a \emph{ray of $\sigma$}. 
A cone $\sigma$ is called \emph{simplicial} if it contains exactly $\dims{\sigma}$ rays. It is called \emph{unimodular} if it is rational and simplicial, and the primitive vectors of its rays can be completed to a lattice basis of $\ssN_\sigma$.

 The \emph{tangent space} of a polyhedron $P$ denoted $\ssub{T}!_P$ 
 is the linear span of the differences of points in $P$.  
It is rational if $N \cap \ssub{T}!_P$ is a full-rank lattice in $\ssub{T}!_P$. This happens if $P$ is rational.
The dimension of $P$ denoted $\dims{P}$ is the dimension of $\ssub{T}!_P$. For a cone $\sigma$, we have $\ssub{T}!_\sigma=\ssN_{\sigma,\R}$.

Each polyhedron $P$ can be written as a Minkowski sum $P +\delta$ of a polytope $P$ and a unique polyhedral cone $\delta$ called the \emph{recession cone of $P$} denoted by $\rec(P)$. 
 A polyhedron $P$ is called \emph{simplicial} if it is the sum of a simplex $\delta$ and a simplicial cone $\tau$ such that the intersection of the two tangent spaces $T_\delta$ and $T_\tau$ is  $\conezero$. In this case, $\delta$ is also unique with this property.
The polyhedron $P$ is called \emph{unimodular} if it is simplicial, the cone $\tau$ is unimodular, and the simplex $\delta$ is \emph{unimodular}. This latter means that $\delta$ is rational, and for each vertex $v$ of $\delta$, 
the rational cone generated in $\ssub{T}!_\delta$ by the $\dims{\delta}$ rays  parallel to the edges of $\delta$ at $v$ 
is unimodular.

\subsection{Tropical fans} 
\subsubsection{} \label{subsubsec:tropical-fans}

A polyhedral cone that contains no line is called \emph{strongly convex}.  A \emph{fan} $\Sigma$ in $\ssN_{\R}$ is a finite, nonempty collection of strongly convex polyhedral cones with the property that every face of a cone $\sigma \in \Sigma$ lies itself in $\Sigma$, and the intersection of each pair of cones in $\Sigma$ is a common face. The face relation induces a partial order on $\Sigma$.  A fan $\Sigma$ is called \emph{simplicial}, \resp \emph{rational}, \resp \emph{unimodular},  if all its cones are simplicial, \resp rational, \resp unimodular.
 Throughout this paper,  we always assume a fan to be simplicial and rational, and sometimes unimodular in order to streamline the presentation.

The set of $k$-dimensional cones is denoted $\ssSigma_k$. The \emph{dimension} of $\Sigma$ is the maximal dimension of cones in $\Sigma$. 
 A fan is \emph{pure-dimensional} if all maximal cones have the same dimension.  

The \emph{support} of $\Sigma$, written $\supp \Sigma$, is the union of its cones.  
A \emph{fanfold} $X \subseteq \ssN_{\R}$ is a closed subset that is the support of some rational fan.  

For a cone $\tau \in \Sigma$, the \emph{star fan} of $\tau$ in $\Sigma$, denoted by $\ssSigma^\tau$, is a fan in the quotient space $\ssN_{\R}^\tau$ defined as follows. Let $\pi_\tau \colon \ssN_{\R} \to \ssN_{\R}^\tau = \rquot{\ssN_\R}{\ssN_{\tau,\R}}$ be the natural projection. The star fan consists of the projected cones $\sssigma^\tau \coloneqq \pi_\tau(\sigma)$ for all cones $\sigma \in \Sigma$ such that $\sigma \supfaceq \tau$. 
If $\Sigma$ is a rational fan of pure dimension $d$, then $\ssSigma^\tau$ is a rational fan with respect to the quotient lattice $\ssN^\tau$ 
of pure dimension $d - \dims \tau$. Note that the rays of $\ssSigma^\tau$ are $\sssigma^\tau$ for $\sigma \ssupface \tau$.

For a cone $\sigma \in \Sigma$ and a codimension-one face $\tau \ssubface \sigma$, the subspace $\ssN_{\tau,\R}$ divides $\ssN_{\sigma,\R}$ into two closed half-spaces, one of which contains $\sigma$.  
A \emph{unit normal vector to $\tau$ in $\sigma$} is any $v \in \ssN_\sigma$ lying in this half-space and satisfying $\ssN_\tau + \Z v = \ssN_\sigma$; we denote such a choice by $\nvect_{\sigma/\tau}$.  
Its image in the quotient lattice $\ssN_{\sigma}^{\tau} \coloneqq \rquot{\ssN_{\sigma}}{\ssN_{\tau}}$ is well-defined and coincides with the primitive vector $\e_{\sigma^\tau}$ of the ray $\sssigma^\tau\in \ssSigma^\tau$.
We denote by $\nvect^{\star}_{\sigma/\tau}\in \ssM_{\sigma}$ the linear form that vanishes on $\ssN_{\tau}$ and takes value one on $\nvect_{\sigma/\tau}$; it is independent of the choice of the unite normal vector.

A \emph{tropical fan} is a pair $(\Sigma,\weight)$ consisting of a rational fan $\Sigma$ in $\ssN_{\R}$ of pure dimension $d \in \Z_{\geq 0}$ and a \emph{tropical weight function}
\[
  \weight \colon \ssSigma_d \to \N
\]
satisfying the following balancing condition: for every cone $\tau \in \ssSigma_{d-1}$,  
\begin{align}\label{eq:codimension_one_balancing} 
  \sum_{\sigma \ssupface \tau} \weight(\sigma)\nvect_{\sigma/\tau} \in \ssN_\tau,
  \qquad\text{equivalently}\qquad
  \sum_{\sigma \ssupface \tau} \weight(\sigma)\e_{\sigma^\tau} = 0 \quad \text{in $\ssN^\tau$}.
\end{align}  
The support of a tropical fan is called a \emph{tropical fanfold}.

A point of $\supp{\Sigma}$ is called \emph{regular} if it admits an open neighborhood homeomorphic to an open subset of $\R^d$. Regular points form a subset denoted by $\ssub{\supp{\Sigma}}!_\reg$. The tropical weight function induces a map $\weight\colon \ssub{\supp{\Sigma}}!_\reg \to \N$. Through this map, each fan $\Delta$ with the same support as $\Sigma$ gets endowed with a tropical weight function, denoted as well $\weight$, which turns it into a tropical fan.

If $(\Sigma, \weight)$ is a tropical fan, it naturally induces a tropical fan structure on $\Sigma^\tau$. We define the weight function $\weight^\tau \colon \ssSigma^\tau_{d - \dims \tau} \to \N$ by setting $\weight^\tau(\sigma^\tau) \coloneqq \weight(\sigma)$ for each maximal cone $\sigma \in \ssSigma_d$ with $\sigma \supfaceq \tau$. 
To see that $(\Sigma^\tau, \weight^\tau)$ satisfies the balancing condition, consider a codimension-one face $\eta^\tau \in \ssSigma^\tau_{d - \dims \tau - 1}$, corresponding to a cone $\eta \in \ssSigma_{d-1}$ with $\eta \supfaceq \tau$. The quotient lattice $(\ssN^\tau)^{\eta^\tau}$ is canonically isomorphic to $\ssN^\eta$, and under this identification, 
 the balancing sum at $\eta^\tau$ in $\Sigma^\tau$ is exactly the balancing sum at $\eta$ in $\Sigma$.

\subsubsection{Canonical compactifications} \label{subsubsec:canonical-compactifications}

A rational fan $\Sigma$ in $\ssN_{\R}$ defines the tropical toric variety $\TP_\Sigma$, a partial compactification of $\ssN_{\R}$ coinciding with the tropicalization of the toric variety $\P_\Sigma$~\cite{BGJK, Kaj08, OR11, Pay09, Thu07}. (See Section~\ref{subsec:toric_varieties} for a brief discussion.) 
The canonical compactification of $\Sigma$ denoted $\comp \Sigma$ is obtained by taking the closure of cones of $\Sigma$ in $\TP_\Sigma$. Its support denoted as well $\comp\Sigma$ is the canonical compactification induced by $\Sigma$ of the fanfold $\supp \Sigma$. We give a brief account of the constructions.

Let $\eR \coloneqq \R \cup \{\infty\}$ with the topology generated by that of $\R$ and the intervals $(a,\infty]$, $a\in \R$, and $(\eR,+)$ the monoid of tropical numbers. Denote $\eR_+ = \R_+ \cup \{\infty\}$ and let $\RpMod$ be the category of $\R_+$-modules.  

For a cone $\sigma \subset \ssN_{\R}$, define its dual $\sssigma^\vee$ and orthogonal $\sssigma^\perp$ by
\[
\sssigma^\vee = \{u \in \ssM_{\R} \st \langle u,v \rangle \ge 0\ \forall v\in \sigma\}, \quad 
\sssigma^\perp = \{u \in \ssM_{\R} \st \langle u,v \rangle = 0\ \forall v \in \sigma\},
\]
and set $\bbU_\sigma = \Hom_{\RpMod}(\sssigma^\vee, \eR)$. We have a decomposition  $\bbU_\sigma = \bigsqcup_{\tau \subfaceq \sigma} \bbO(\tau)$
by the \emph{tropical torus orbits} $\bbO(\tau)$ associated to faces $\tau \subfaceq \sigma$ defined by
\[
\bbO(\tau) = \{v \in \bbU_\sigma \st \langle u, v\rangle = \infty \text{ exactly for } u \in \sssigma^\vee \setminus \sstau^\perp\} \simeq \ssN_{\R}^{\tau}.
\]  
The \emph{tropical toric variety} $\TP_\Sigma$ is obtained by gluing the $\bbU_\sigma$, $\sigma\in \Sigma$, as in the classical setting.  

The \emph{canonical compactification $\comp\sigma$ of $\sigma$} is defined by $\comp{\sigma} = \Hom_{\RpMod}(\sssigma^\vee, \eR_+)$, and coincides with the closure of $\sigma$ in $\bbU_\sigma$. The canonical compactification of $\Sigma$ as a set is defined by $\comp{\Sigma} = \bigcup_{\sigma\in \Sigma} \comp{\sigma}$.  

There is a polyhedral structure on $\comp{\Sigma}$ described as follows.  For $\tau \subface \sigma$, set
\begin{equation*}
  \sssigma_{\infty}^{\tau} \coloneqq \infty_{\tau} + \sigma
  = \{v \in \comp{\sigma} \mid \langle u,v \rangle = \infty 
     \,\, \text{iff } u \in \tau^{\vee} \setminus \tau^{\perp}\} 
  \subset \bbO(\tau).
\end{equation*}
Via the identification $\bbO(\tau) \simeq \ssN_{\R}^{\tau}$, the cone $\sssigma_{\infty}^{\tau}$ is the image of $\sigma$ under the projection map $\pi \colon \ssN_{\R} \to \ssN_{\R}^{\tau}$.  
The family $\{\sssigma_{\infty}^{\tau} \mid \sigma \supfaceq \tau\}$ forms a fan $\ssSigma_{\infty}^{\tau}$ in $\bbO(\tau)$ with origin $\infty_{\tau}$. Then, we have $\comp{\Sigma}=\bigsqcup_{\tau \in \Sigma} |\Sigma_{\infty}^{\tau}|$. Under $\ssN_{\R}^{\tau} \simeq \bbO(\tau)$, $\Sigma_{\infty}^{\tau}$ can be identified with the star fan $\Sigma^{\tau}$ of $\tau$ in $\Sigma$.
Note that $\Sigma_{\infty}^{\conezero} = \Sigma$. 
The collection of canonical compactifications $\comp{\sssigma^\tau_\infty}$, $\tau \subfaceq \sigma$ in $\Sigma$, forms faces of $\comp\Sigma$.

For $x \in \TP_\Sigma$, the \emph{sedentarity of $x$} denoted $\sed(x)$ is the unique cone in $\Sigma$ such that $x \in \bbO(\sed(x))$. The \emph{sedentarity fan} of a subset $U \subset \comp{\Sigma}$ is the minimal subfan $\ssSigma_U \subset \Sigma$ containing all $\sed(x)$ for $x\in U$.  
For a simplicial cone $\delta$ of dimension $k$ with rays $\varrho_1, \dots, \varrho_k$, 
we can identify $\comp \delta = \eR_{\ge 0}\e_{\varrho_1}+\dots + \eR_{\ge 0}\e_{\varrho_k}$. 
 Under this identification, each $x\in \comp\delta$ gets a set of $k$ coordinates, 
 and the sedentarity of $x \in \comp{\delta}$ corresponds to the subset of $[k]$ given by the $\infty$-coordinates of $x$.

Let $\Sigma$ be simplicial.  A point $x \in \comp\Sigma$ of sedentarity $\delta = \sed(x)$ belongs to $\ssSigma^\delta_\infty$. Let $x_{0}$ be its image in $\ssSigma^\delta$ 
under the isomorphism $\ssSigma_{\infty}^{\delta} \simeq \ssSigma^{\delta}$. 
The local structure of $\comp \Sigma$ around $x$ can be modeled by an open subset of the point $(\infty_{\delta}, x_0)$ in $\comp\delta\times \ssSigma^{\delta}$, given by a 
set of $k=\dims{\delta}$ coordinates in $\eR_{\geq 0}$ 
corresponding to the rays $\varrho_1, \dots, \varrho_k$ of $\delta$, and an open neighborhood $V$ of $x_0$ in $\ssSigma^{\delta}$. 
A \emph{basic open neighborhood of $x$}, under this identification,  is an open neighborhood of $(\infty_{\delta}, x_0)$ of the form 
\[
\Bigl((t,\infty]\cdot\e_{\varrho_1}+\dots +(t,\infty]\cdot\e_{\varrho_k}\Bigr)\times V.
\]
 A basic open subset of $\comp\Sigma$ is by definition a basic open neighborhood of some point $x\in \comp{\Sigma}$. They form a basis of open sets 
 for the topology of $\comp\Sigma$.

 All through the paper, $\comp\Sigma$ refers to the canonical compactification of $\Sigma$.

 \subsubsection{Affine functions}\label{subsubsec:affine-fan} An \emph{affine function} on a basic open subset $U$, as above, is a function $u \colon U \to \R$ such that 
$u = l \circ \pi$ for an affine function $l$ on $V$ and $\pi \colon U \to V$ is the projection. 
Denote by $\Aff(U)$ the set of affine functions on $U$. More generally, for each open subset $W$ of $\comp\Sigma$, a continuous function whose restrictions to basic 
open subsets $U \subset W$ is affine is called an affine function on $W$. 
They form the set $\Aff(W)$, and together they define the 
sheaf of affine functions on $\comp\Sigma$. This is a sheaf of abelian groups.

\subsection{Tropical varieties}  \label{subsec:tropical-varieties}
Recall that all the fans in the paper are simplicial and rational.
\subsubsection{}
Let $X$ be a connected Hausdorff space.  A \emph{polyhedral chart} is a pair $(W,\phi)$ consisting of a nonempty open set $W \subset X$  and  a homeomorphism $\phi \colon W \to U$ onto a basic open neighborhood $U$ in the canonical compactification of a fan $\Sigma$, as in the previous section.
 We refer to the lattice of $\Sigma$ (the set of integer points of the vector space generated by $\Sigma$) as the ambient lattice of the chart $(W, \phi)$.

We say that two charts $(W_i,\phi_i \colon W_i \to U_i)$ and $(W_j,\phi_j\colon W_j \to U_j)$ with ambient lattices $\ssN_i$ and $\ssN_j$ are \emph{compatible} if the transition map
\[
\phi_i \circ \phi_j^{-1} \colon \phi_j(W_i \cap W_j) \to \phi_i(W_i \cap W_j)
\]
is induced by a global $\Z$-linear map $\psi_{ij}\colon \ssN_j \to \ssN_i$ that restricts to a $\Z$-linear isomorphism between the sedentarity fans of $\phi_j(W_i \cap W_j)$ and $\phi_j(W_i \cap W_j)$. Note that this automatically holds if $W_i \cap W_j = \emptyset$.

An \emph{extended polyhedral space} is a connected Hausdorff space endowed with an atlas of pairwise compatible polyhedral charts.  

For a given chart $(W_i,\phi_i \colon W_i \to U_i)$, we say that two points $x,y \in W_i$ have the same sedentarity if their images $\phi_i(x)$ and $\phi_i(y)$ in $U_i$ do.  
The transitive closure in $X$ of the property of having the same sedentarity in a chart yields a stratification of $X$ into \emph{sedentarity types} that we denote by $\SedT(X)$. 
For $s \in \SedT(X)$, denote by $X_s$ the stratum coinsisting of points of sedentarity $s$. 

The set $\SedT(X)$ carries a natural partial order defined by declaring $s_1 \prec s_2$ if each point of type $s_2$ is a limit of points of type $s_1$.  It is proved in~\cite[Prop. 2.2]{ACM} that $\SedT(X)$ has a minimum. We denote by $o$ this element, and refer to $\xo$ as the \emph{open part} of $X$. The complement $X\setminus \xo$ is called the \emph{$\infty$-boundary}, or simply the boundary, of $X$.

As for fanfolds, a point $x \in X$ is called \emph{regular} if it has a neighborhood homeomorphic to an open subset of $\R^d$.  
We denote by $\ssub X!_{\reg}$ the locus of regular points. Note that $\ssub X!_\reg \subset \xo$.

 A \emph{tropical weight function} on $X$ an extended polyhedral space is a map $\weight \colon \ssub{X}!_{\reg} \to \N$ such that, on each chart $(W_i,\phi_i)$ with image $U_i \subset \comp{\Sigma_i}$, 
 the restriction $\weight\rest{W_{i,\reg}}$ is the pullback of a tropical weight function on $\Sigma_i$ (restricted to $\ssub{U}!_{i,\reg}$).  A \emph{tropical variety} is a pair $(X,\weight)$  consisting of an extended polyhedral space $X$ and a tropical weight function $\weight$.  

Each sedentarity stratum $\comp X_s$ inherits the structure of a tropical variety, as follows. Take a local polyhedral chart $(W, \phi \colon W \to U)$ in $X$ around a point of $X_s$ with $U\subset \comp\Sigma$. Denote by $\delta \in \Sigma$ the corresponding cone to $s$. 
Then, $W\cap X_s$ is identified via $\phi$ with an open subset of $\comp{\Sigma_\infty^\delta} \simeq \comp{\Sigma^\delta}$. These local charts turn $X_s$ into an extended polyhedral space.
Using this correspondance, the weight function in $W\cap X_s$ corresponds to the weight function on $\Sigma^\delta$ induced by the weight function on $\Sigma$.

A continuous map $\varphi \colon X\to X'$ between two tropical varieties $X$ and $X'$  is a \emph{tropical morphism} if the image $\varphi(X_o)$ lies in a single sedentarity stratum  $X_{s}'$ of $X'$, and there exist compatible charts  $\{(\ssW_i,\phi_i)\}_{i\in I}$ covering $X$ and compatible charts $\{(\ssW_j',\phi_j')\}_{j\in J}$ covering $\comp{X_{s}'}$, with lattices $N_i$ and $N'_j$
 such that, for each $i\in I$, there is some $j\in J$ satisfying 
 $\varphi(\ssW_i) \subset \ssW_{j}'$, and  $\phi_j'\circ \varphi \circ \phi_{i}^{-1}$ is induced by a  $\Z$-linear map of lattices $\ssN_{i} \to \ssN_{j}'$.

\subsubsection{Polyhedral structures on tropical varieties} \label{subsubsec:polyhedral_structures_on_tropical_varieties}

Let $\Sigma$ a be a fan. 
A \emph{rational polytope} $P$ in $\comp\Sigma$ is the closure of a polyhedran $Q$ that lies in a face $\sssigma_\infty^\tau$ of $\ssSigma_\infty^\tau \simeq \ssSigma^\tau$, for a pair $\tau\subface \sigma$ of cones in $\Sigma$, 
and has the property that its recession cone is a face of $\sssigma^\tau_\infty$. 
Writing $Q$ as the Minkowski sum of a polytope $\delta$ and the cone $\eta =\rec(Q)$,  
the polytope $P$ can be written as $\delta+\comp{\tau}$ (with the natural meaning one can give to this sum).  
 
A \emph{rational polytope} in a tropical variety $X$ is a closed set $P \subset X$ such that there exists a chart $(W,\phi \colon W \to U \subset \comp\Sigma)$ with $P \subset W$, such that the image $\phi(P)$ is a rational polytope in $\comp{\Sigma}$.  
The polytope $P$ is called \emph{simplicial}, \resp unimodular, if $Q$ is simplicial, \resp unimodular.  
The tangent space $T_{P}$ and the relative interior $\relint(P)$ is defined to be $T_{Q}$ and $\relint(Q)$ respectively. 
Note that each nonempty intersection $P \cap \ssSigma_{\infty}^{\gamma}$ for $\gamma \in \Sigma$ is a polyhedron in $\BO(\gamma) \cong \ssN_{\R}^{\gamma}$. A \emph{face} of $P$ is the closure of a nonempty intersection $P \cap \Sigma_{\infty}^{\gamma}$ for some $\gamma \in \Sigma$.

A \emph{rational polyhedral structure} on a compact tropical variety $X$ is a collection $\olPi$ of rational polytopes in $X$ satisfying:
\begin{itemize} 
  \item For each $P\in \olPi$ and each face $F$ of $P$, we have $F\in \olPi$.
  \item If $P_1, P_2 \in \olPi$ have nonempty intersection, then their intersection $P_1 \cap P_2$ belongs to $\olPi$ and is a common face of $P_1$ and $P_2$.
 \item The union of $P\in \olPi$ is $X$.
\end{itemize}
We refer to $\comp{\Pi}$ as a \emph{polyhedral complex with support $X$}. A collection of polytopes which satisfy the first two properties is called a \emph{polyhedral complex}. A polyhedral complex is \emph{simplicial}, \resp \emph{unimodular}, if all its polytopes are simplicial, \resp unimodular. 

Given a polyhedral complex $\comp{\Pi}$, the collection $\{P\cap \xo \st P\in \comp\Pi\}$ is called \emph{the induces rational polyhedral complex in $\xo$} and is denoted by $\Pi$. If $\comp\Pi$ has support $X$, then $\Pi$ has support $\xo$, and 
verifies the analogues of the three properties listed above.

Given a polyhedral complex $\comp \Pi$, 
the dimension of $\comp{\Pi}$ (\textit{resp.} $\Pi$) is defined to be the maximal dimension of polytopes in $\comp{\Pi}$ (\textit{resp.} $\Pi$). We say that $\comp{\Pi}$ (\textit{resp.} $\Pi$) is of pure dimension $d$ if it is of dimension $d$, and each maximal polytope $P \in \comp{\Pi}$ (\textit{resp.} $P \in \Pi$) is $d$-dimensional.
We denote by $\comp{\Pi}_k$ (\textit{resp.} $\Pi_k$) the set of $k$-dimensional polytopes in $\comp{\Pi}$ (\textit{resp.} $\Pi$).
Any polyhedral structure on $X$ is of pure- dimension equal to the dimension of $X$.

Let $\comp{\Pi}$ be a polyhedral complex.  A \emph{polyhedral subcomplex} $\comp{\Pi'}$ of $\comp{\Pi}$ is a subset which is a polyhedral complex itself. Let $X$, $Y$ be extended polyhedral spaces. We say that $Y$ is a \emph{polyhedral subspace} of $X$ if there exists polyhedral structures $\comp{\Pi}$  on $X$ and $\comp{\Pi'}$ on $Y$, such that $\comp{\Pi'}$ is a polyhedral subcomplex of $\comp{\Pi}$.

All polyhedral structures in this paper are rational and simplicial.

\subsubsection{The sheaf of affine functions} \label{subsubsec:affine-functions}
Given a chart $(W, \phi \colon W \to U)$ on a tropical variety $X$, the \emph{sheaf of affine functions on $W$} is the result of pulling back the sheaf of affine functions on $U$.
The \emph{sheaf of affine functions on $X$} is obtained by gluing the sheaf of affine functions on the charts. This is a sheaf of abelian groups.

\subsubsection{Pushforward of weight functions} \label{subsubsec:pushforward_of_weight_functions}
Let $f \colon X \to X'$ be a proper tropical morphism between two tropical varieties with $\dim X = n$.  
The \emph{pushforward} $f_*(X)$ is the (possibly empty) tropical variety of dimension $n$ contained in $X'$. It is defined as follows. 
Note that the image $f(\xo)$ is contained in a sedentarity stratum of $X'$.
Therefore, without loss of generality, after replacing $X'$ by the closure of this sedentarity stratum, we can assume that $f(\xo) \subset \xo'$. 
Let $\comp\Pi$ and $\comp\Pi'$ be  polyhedral structures on $X$ and $X'$ with induced polyhedral structures $\Pi$ and $\Pi'$ on $\xo$ and $xo'$, respectively. 
Refining $\comp\Pi$ if necessary, we assume that for each $n$-dimensional polytope $P$ in $\comp\Pi$, there exists $P' \in \comp\Pi'$ such that  $f(P\cap \xo) \subseteq P'\cap \xo'$. 
Let $Y$ be the union of all $f(P\cap \xo)$ for $P\in \comp\Pi_n$ such that $f(P\cap \xo)$ is $n$-dimensional, and, as a set, define $f_*(X)$ to be the closure of $Y$ in $X'$. 

We define a weight function on $Y$ as follows. Let $Z \subseteq \ssub{Y}!_{\reg}$ be the set of all points $z$ such that $f^{-1}(z)$ is a finite subset included in $\ssub{X}!_{\reg}$. 
Here, $\ssub{Y}!_{\reg}$ is the set of points in $Y$  admitting an open neighborhood homeomorphic to an open ball in $\R^n$. Define $\weight_Y \colon Z \to \N$ by
\begin{equation} \label{equation:definition_weight_projection}
  \weight_Y(z) \coloneqq \sum_{x \in f^{-1}(z)} 
  \left| N_z / df(N_x) \right| \, \weight_X(x).
\end{equation}
Here $N_x$ (\resp $N_z$) denotes the lattice $N_{\tau}$ (\resp $N_{\tau'}$) of integral points in $T_\tau$ (\resp $T_{\tau'}$) for $\tau \in \Pi_n$ (\resp $\tau' \in \Pi'$) containing $x$ (\resp $z$), and  $df$ is the linear part of $f$ at $x$. 
By \cite[Prop.\,6.2.1]{MikhalkinRau}, the function $\weight_Y$ extends to a weight function on $\ssub{Y}!_{\reg}$ such that $(Y, \weight_Y)$ is a tropical variety. 
The pushforward $f_*(X)$ is the closure of $Y$ in $X'$ endowed with this weight function.

Note that, in general, this is not a tropical variety in the sense of this section, because of possible ``singularities at infinity''. We therefore view $\varphi_*(X)$ as a tropical variety with singularities at infinity.

\subsection{Projective tropical toric varieties} \label{subsubsec:projective_tropical_variety-p1}
Let $\Xi$ be a simplicial rational fan on $E=\R^n$. We say that the tropical toric variety $\BT \BP_{\Xi}$ is \emph{projective} if the corresponding toric variety $\BP_{\Xi}$ is projective. By the toric-convex geometry dictionary, this is equivalent to the rational fan $\Xi $ satisfying the following two properties:
\begin{enumerate}
  \item $\Xi$ is complete (its support is $E$.
  \item There exists a strictly convex conewise linear function $g$ on $\Xi$, that is, for each $\delta \in \Xi$, there exists a linear function $l$ which agrees with $g$ on $\delta$, and satisfies $g>l$ on $E \setminus \delta$.
\end{enumerate}

We recall the following result in the toric geometry.
\begin{thm} \label{thm:toric_resolution} \textnormal{[Thm.\,6.1.18 and Thm.\,11.1.9 in \cite{CLS11}]}
For any complete simplicial rational fan $\Xi$ on $E=\R^n$, there exists a successive stellar subdivision $\Xi'$ of $\Xi$, such that $\Xi'$ is rational and unimodular, and $\BT \BP_{\Xi'}$ is projective. 
\end{thm}

 We say that $X$ is a \emph{tropical subvariety} of $\BT \BP_{\Xi}$ if $X$ is a closed polyhedral subspace of $\BT \BP_{\Xi}$ and $X \cap (\BT \BP_{\Xi})_{o}$ is nonempty. Such a tropical subvariety can be obtained as follows.
 Let $Y$ be a tropical variety embedded in $E$ admitting a simplicial rational polyhedral structure $\Pi$ such that the collection $\rec(\Pi)$ of recession cones of the polyhedral in $\Pi$ forms a subfan of $\Xi$. Let $X$ be the closure of $Y$ in $\BT \BP_{\Xi}$. Then, $X$ is a tropical subvariety of $\BT \BP_{\Xi}$.

We say that a tropical variety $X$ is \emph{projective} if it is isomorphic to a tropical subvariety of a projective tropical toric variety.

\subsection{Chow rings and Minkowski weights} \label{sec:chow-ring} 
Let $\Sigma$ be a simplicial rational fan of dimension $d$ in $N_{\R}$. A \emph{real Minkowski weight of dimension $p$} is a map $w \colon \ssSigma_{p} \to \R$ that satisfies the balancing condition:
\[ 
\forall\:\tau\in \ssSigma_{p-1},\qquad \sum_{\sigma\ssupface\tau} w(\sigma) \e_{\sigma^\tau} = 0 \,\, \text{in}\,\,\ssN^{\tau}_\R. 
\]
Denote by $\MW_{p}(\Sigma)$ the set of Minkowski weights of dimension $p$ on $\Sigma$ with real coefficients. 
Conewise addition and multiplication by scalars turn $\MW_{p}(\Sigma)$ into a real vector space. 

A Minkowski weight $w \in \MW_p(\Sigma)$ is \emph{nonnegative} if $w(\sigma) \ge 0$ for each $\sigma \in \Sigma$. They form convex cone in $\MW_p(\Sigma)$ that we denote by 
 $\MWp_p(\Sigma)$. 

\smallskip

The \emph{Chow ring of $\Sigma$} with real coefficients is the graded algebra 
\[
  \ssA^\bul (\Sigma) \coloneqq 
  \rquot{\R[\x_\zeta]_{\zeta\in \Sigma_1}}{(I + J)},
\]
defined as the quotient of the polynomial ring in generators $\x_\zeta$, $\zeta$ ray of $\Sigma$,
where
\begin{itemize}
  \item $I$ is the homogeneous ideal generated by the monomials $\x_{\zeta_1}\dots \x_{\zeta_k}$, $k\in \N$, for rays $\zeta_1,\dots,\zeta_k$ that do not span a cone in $\Sigma$, and
  \item $J$ is the homogeneous ideal generated by the elements
  \[
    \sum_{\zeta \in \Sigma_1} m(\e_\zeta)\, \x_\zeta, \qquad m \in \ssM_{\R}.
  \]
\end{itemize}
For each face $\sigma \in \Sigma$, set
\[ 
\x_\sigma \coloneqq \prod_{\zeta \in\Sigma_1 \\ \zeta \subface\sigma} \x_{\zeta}. 
\]
The degree $p$ part $\ssA^p$ is spanned by square-free monomials, i.e.\ by elements of the form $\x_\sigma$ with $\sigma \in \ssSigma_p$.  
In particular, $\ssA^p(\Sigma) = 0$ unless $0 \leq k \leq d$. Throughout we use $\x, \y,\z$ for elements of the Chow rings.

For each $\sigma\in \ssSigma_p$, define $\vol(\sigma)$ as the index of the sublattice of $\ssN_\sigma$ 
generated by the primitive vectors of rays of $\sigma$. If $\sigma$ is unimodular, $\vol(\sigma)=1$.
We have $\vol(\sigma) = \abs{\det\left(\e_{\rho_1}\dots \e_{\rho_p}\right)}$ where $\left(\e_{\rho_1}\dots \e_{\rho_p}\right)$ is the square matrix with columns the primitive vectors of the rays $\rho_1, \dots, \rho_p$ of $\sigma$, expressed in a basis of the lattice $\ssN_\sigma$. 

We have the following duality theorem, see~\cite[\S\,5]{AHK} and~\cite[Thm.\,3.3]{AP-hodge-fan}.

\begin{thm}[Duality Theorem] \label{theo:duality_A_MW}
There exists an isomorphism $\MW_p(\Sigma) \simeq \ssA^p(\Sigma)^\dual$. The linear map $\ssA^p(\Sigma) \to \R$ associated to $w\in \MW_p(\Sigma)$ sends $\x_\sigma$ to $w(\sigma)/\vol(\sigma)$, for each $\sigma \in \ssSigma_p$.
\end{thm}

  Let $(\Sigma, w)$ be a pair consisting of a simplicial rational fan of dimension $d$ and a Minkowski weight $w \in \MW_d(\Sigma)$. Then, the Minkowski weight $w$ induces a map 
  \[
  \deg_w\colon \ssA^d(\Sigma) \to \R.
  \]
For each face $\sigma$ of $\Sigma_d$, we have 
\[
\deg_w(\x_\sigma) = \frac{w(\sigma)}{\vol(\sigma)}.
\]
The degree map $\deg_w$ yields for each $p$ an \emph{intersection pairing} 
  \[
  \ssA^p(\Sigma) \times \ssA^{d-p}(\Sigma) \xrightarrow{\cdot}  \ssA^d(\Sigma) \xrightarrow{\deg_w}  \R
  \]
  which further induces a map $\ssA^p(\Sigma) \to \ssA^{d-p}(\Sigma)^\dual$. Using the duality theorem, we get a map
  \[
  \cycl_w \colon A^p(\Sigma) \to \MW_{d-p}(\Sigma), \qquad \y\mapsto \bigl(\sigma \mapsto \deg_w(\x_\sigma\y) \,\, \text{ for all } \sigma\in \ssSigma_{d-p}\bigr).
  \]

In particular, if $(\Sigma, \weight)$ is a tropical fan, we have $\weight \in \MW_d(\Sigma)$.  We thus get a degree map $\deg = \deg_{\weight}\colon \ssA^d(\Sigma) \to \R$ and a map $\cycl=\cycl_{\weight} \colon A^p(\Sigma) \to \MW_{d-p}(\Sigma)$, for each $p$.

\subsection{Conewise linear functions on fans and their divisors} \label{sec:intersection-divisors} 
 Let $\Sigma$ be a simplicial rational fan of dimension $d$ and let $w\in \MW_d(\Sigma)$.
A \emph{conewise linear function on $\Sigma$} is a real valued function $f \colon \supp{\Sigma} \to \R$ such that the restriction $f\rest{\sigma}$ is linear for each $\sigma\in\Sigma$.  We denote by $f_\sigma$ the linear function on $\ssT_\sigma$ whose restriction to $\sigma$ coincides with $f\rest{\sigma}$.
 
Let $(\Sigma, w)$ be a simplicial rational fan of dimension $d$ endowed with a Minkowski weight $w\in \MW_d(\Sigma)$. To a conewise linear function $f$ on $\Sigma$, we associate an element of $\MW_{d-1}(\Sigma)$ denoted $\div_w(f)$ and called \emph{divisor of $f$}, defined as follows. For each $\tau\in \Sigma_{d-1}$, set 
\begin{equation} \label{equation:description_divisors_fans}
\div_w(f)(\tau) = \sum_{\sigma \ssupface \tau} w(\sigma)f_\sigma(\nvect_{\sigma/\tau}) -f_\tau(\sum_{\sigma \ssupface \tau} w(\sigma)\nvect_{\sigma/\tau})
\end{equation}
Denote by $\fl(f)$ the element of $A^1(\Sigma)$ given by 
\[
\fl(f) = \sum_{\zeta\in \Sigma_1} f(\e_\zeta)\x_\zeta.
\]
We have $\div_w(f)= \cl_w(\fl(f))$, see~\cite[\S9]{AR10} and~\cite[Prop~4.9]{AP-hodge-fan}, giving $\div_w(f) \in \MW_{d-1}(\Sigma)$.

For conewise linear functions $f_1, f_2, \dots, f_k$ on $\Sigma$, define the \emph{intersection product}
\[
\div_{w}(f_1) \cdot \div_{w}(f_2) \cdot {\dots}  \cdot \div_{w}(f_k) \coloneqq \cl_{w}(\prod_{1 \le i \le k}\fl(f_i) ) \quad \in \quad \MW_{d-k}(\Sigma).
\]

For each $0\leq k\leq d$, let $\ssSigma_{\le k}$ be the \emph{$k$-skeleton of $\Sigma$}, the subfan of $\Sigma$ consisting of all the cones of dimension at most $k$. Obviously, we have $\MW_k(\Sigma) = \MW_{k}(\ssSigma_{\le k})$.
In the proposition, we view each $w\in \MW_k(\Sigma)$ as endowing the fan $\ssSigma_{\leq k}$ with the Minkowski weight $w$, and write $f\rest{w}$ for the restriction of $f$ to the support of $w$, for each function $f$ defined on $\supp{\Sigma}$.
\begin{prop} \label{prop:compatibility_intersection_products_divisor_fans}  
Let $\Sigma$ be a simplicial rational fan of dimension $d$ endowed with a Minkowski weight $w\in \MW_d(\Sigma)$. Let $k, l\in[d]$ such that $k+l \le d$, and let $g_{1}, \dots, g_l$ be conewise linear functions on $\Sigma$.  Then, the following holds.
\begin{enumerate}
  \item Let $\y \in A^k(\Sigma)$ and $w_{\y} \coloneqq \cl_{w}(\y) \in \MW_{d-k}(\Sigma)$ the corresponding element. Then,
  \[
  \cl_w\bigl(\y \,\fl(g_1)\cdots \fl(g_l) \bigr) = \cl_{w_{\y}}\bigl(\fl(g_1\rest{\ssSigma_{\le (d-k)}}) \cdot{\dots}\cdot \cl_{w_{\y}}\bigl(\fl(g_l\rest{\ssSigma_{\le (d-k)}}) \bigr)  \quad \text{in}\quad \MW_{d-k-l}(\Sigma).
  \]
  \item Let $f_1, \dots, f_k$ be conewise linear functions on $\Sigma$. For $i\in[k]$, define $w_i \in \MW_{d-i}(\Sigma)$ recursively by setting $w_1 \coloneqq \div_{w}(f_1) \in \MW_{d-1}(\Sigma)$, and $w_{i+1} \coloneqq \div_{w_i}(f_{i+1}\rest{w_i})$. Then, we have $w_i=\div_{w}(f_1) \cdot {\dots}\cdot \div_{w}(f_i)$ for each $1 \le i \le k$. 
  \smallskip

  \item Using the notation in (2), suppose further that $l=d-k$. Then, we have 
  \[
  \deg_{w} \bigl( \fl(f_1) \cdots \fl(f_k) \, \fl(g_1) \cdots \fl(g_{d-k}) \bigr)=\deg_{w_k}\bigl(\fl(g_1)\cdots \fl(g_{d-k})\bigr).
  \]
\end{enumerate} 
\end{prop}
\begin{proof}
  To see (1), it is enough to show that for any $\sigma \in \ssSigma_{d-k-l}$, we have 
  \[
  \deg_{w}(\y \, \x_{\sigma} \, \fl(g_1) \cdots \fl(g_l))=\deg_{w_\y}(\underline{\x}_{\sigma} \, \fl(g_1|_{\Sigma_{\le (d-k)}}) \cdots \fl(g_l|_{\Sigma_{\le (d-k)}})).
  \]
  Here, $\x_{\sigma}$ and $\underline{\x}_{\sigma}$ are the elements corresponding to $\sigma$ in
  \[A^{\bul}(\Sigma) \quad \text{and} \quad  A^{\bul}(\ssSigma_{\le (d-k-l)})=A^{\bul}(\Sigma)/A^{\bul\geq d-k-l+1}(\Sigma), 
  \]
  respectively (see Remark~\ref{rmk:localization lemma} for the second equality). Write
  \[
  \underline{\x}_{\sigma} \, \fl(g_1\rest{\ssSigma_{\le (d-k)}}) \cdots \fl(g_l\rest{\ssSigma_{\le (d-k)}})= \sum_{i} a_i \underline{\x}_{\tau_i} \in A^{d-k}(\ssSigma_{\le (d-k)})
  \]
  for $a_i \in \R$ and  $\tau_i \in \ssSigma_{d-k}$. Then we have 
  \(
  \x_{\sigma} \, \fl(g_1) \cdots \fl(g_l)= \sum_{i} a_i \x_{\tau_i} \in A^{d-k}(\Sigma).
  \)
  Therefore, 
  \bens
  &&\deg_{w_\y}(\underline{\x}_{\sigma} \, \fl(g_1\rest{\ssSigma_{\le (d-k)}}) \cdots \fl(g_l\rest{\ssSigma_{\le (d-k)}}))= \sum_i a_i \deg_{w_\y}(\underline{\x}_{\tau_i}) =\sum_{i}a_i w_\y(\tau_i) \\
  &=&\sum_i a_i \deg_{w}(\y \, \x_{\tau_i}) = \deg_w( \y \, (\sum_i a_i \x_{\tau_i}))=\deg_w (\y \, \x_{\sigma} \, \fl(g_1) \cdots \fl(g_l)).
  \eens
  For statement (2), suppose that we have proven $w_i=\div_w(f_1) \cdot {\dots}\cdot \div_w(f_i)$. Then, by applying statement (1) to $\y =\fl(f_1) \cdots \fl(f_i) \in A^i(\Sigma)$, we obtain $w_{i+1}=\cl_{w_i}(\fl(f_{i+1}\rest{w_i}))=\cl_w(\fl(f_1) \cdots \fl(f_i) \, \fl(f_{i+1}))$, as desired. 
  Statement (3) directly follows by applying (1) to  $\y=\fl(f_1) \cdots \fl(f_k) \in A^k(\Sigma)$.  
\end{proof}
\begin{remark}\label{rmk:localization lemma} In the proof  above we used the equality:
  \[
  A^{\bul}(\ssSigma_{\le s})=A^{\bul}(\Sigma)/A^{\bul\geq s+1}(\Sigma),
  \]
for all nonnegative integers $s$.
We expand on this. By definition there is a canonical surjective map 
\[
A^{\bul}(\Sigma) \to A^{\bul}(\ssSigma_{\le s})
\]
which sends the generator $\x_\zeta$ in $A^{\bul}(\Sigma)$ to the generator $\x_\zeta$ in $A^{\bul}(\Sigma_{\le s})$, for all $\zeta\in \Sigma_1$. Since $A^\bul(\ssSigma_{\leq s})$ is 
concentrated in degrees $0, \dots, s$, this map factorizes through
\[
\rquot{A^{\bul}(\Sigma)}{A^{\bul\geq s+1}(\Sigma)} \to A^{\bul}(\ssSigma_{\le s}).
\] 
This map is an isomorphism. Indeed, since the Chow ring of a fan is generated by square-free monomials in the generators $\x_\zeta$, $\zeta\in \ssSigma_1$, each piece $A^k$ is generated as a vectors space by $\x_\sigma = \prod_{\zeta \text{ ray of }\sigma}\x_\zeta$, for $\sigma$ of dimension $k$. 
The injectivity now follows from the Localization Lemma (see~\cite[Thm.1]{FMSS} and~\cite[Thm.1.13]{AP-hodge-fan}) which gives all the relations between $\x_\sigma$ for $\sigma$ of dimension $k$.
\end{remark}

\subsection{PL functions and Minkowski weights on tropical varieties} \label{subsec:PL_functions_and_Minkowski_weights_on_tropical_varieties}

Let $X$ be a compact extended polyhedral space of dimension $d$. Let $\olPi$ be a simplicial rational polyhedral structure on $X$, and let $\Pi$ be the induced polyhedral structure on $\xo$. 

Let $U \subset X$ be an open subset.  A function $f\colon U \to \R$ is called \emph{facewise affine} (with respect to $\olPi$) if the restriction of $f$ to each face $\sigma \cap U$  is affine for each $\sigma \in \olPi$. In this case, we say that $f$ is facewise affine on $\olPi$, and denote by $f_\sigma$ the linear form on $T_\sigma$ defined by $f$, for each $\sigma \in \comp{\Pi}$. 
We say that $f$ is \emph{piecewise linear} if it is facewise affine with respect to some polyhedral structure on $X$. The set of piecewise linear functions on $U$ is denoted $\PL(U)$.
 
Suppose now that $U \subset \xo$ is an open subset. We say that a function $f \colon U \to \R$ is \emph{facewise smooth} (with respect to $\Pi$) if the restriction of $f$ to $\sigma \cap U$ is smooth for each $\sigma \in \Pi$. We define the set $\PSm(U)$ of \emph{piecewise smooth functions} on $U$ as the set of all functions $f\colon U \to \R$ which are facewise smooth with respect to some polyhedral structure on $\xo$.

A \emph{Minkowski weight of dimension $k$} on $\Pi$ is a map $w\colon \Pi_k \to \R$ that verifies the balancing condition $\sum_{\sigma \ssupface \tau} w(\sigma) \e_{\sigma^\tau} = 0$  in $\ssN^\tau_\R$, for each face $\tau$ of dimension $k-1$ in $\Pi$. Denote by $\MW_k(\Pi)$ the set of Minkowski weights of dimension $k$ on $\Pi$. The set of Minkowski weights of dimension $k$ on $X$ is defined by 
\[ \MW_k(X) \coloneqq \lim_{\substack{\longrightarrow\\\Pi}} \MW_{k}(\Pi). \]

A Minkowski weight $w\in \MW_{k}(\Pi)$ is called nonnegative if $w(\sigma) \ge 0$ for each $\sigma \in \Pi$. We use $\MWp_{k}(\Pi)$ (\resp $\MWp_{k}(X)$) to denote the set of nonnegative Minkowski weights of dimension $k$ on $\Pi$ (\resp $X$). For $w \in \MWp_{k}(\Pi)$, the support of $w$ is the polyhedral subcomplex of $\Pi$ of pure dimension $k$, with the set of $k$-dimensional faces given by $\{\sigma \in \Pi_k \st w(\sigma )>0 \}$. We associate to $w$ a compact subset of dimension $k$ by setting its support to be the closure of the support of $w$ in $X$, and endowed with the Minkowski weight $w$.

Let $w\in \MW_{d}(\Pi)$.  To a facewise affine function $f$ on $\Pi$, we associate the Minkowski weight $\div_w(f) \colon \Pi_{d-1}\to \R$, $\tau \mapsto \div(f)(\tau)$,  in $\MW_{d-1}(\Pi)$ by setting
 \[
 \div_w(f)(\tau) = \sum_{\sigma \ssupface \tau} w(\sigma) f_\sigma(\nvect_{\sigma/\tau}) -f_\tau(\sum_{\sigma \ssupface \tau} w(\sigma)\nvect_{\sigma/\tau}).
 \]
 For facewise affine functions $f_1, \cdots, f_k$ on $\Pi$, we define the \emph{intersection products} 
 \[
 w_i=\div(f_1) \cdot {\dots}\cdot \div(f_i) \in \MW_{d-i}(\Pi)
 \] 
 recursively by setting $w_{i+1} \coloneqq \div_{w_i}(f_{i+1}\rest{w_i})$, where as before, $f_{i+1}\rest{w_i}$ refers to $f_{i+1}$ restricted to the support of $w_i$.

Let $v \in \Pi_0$ be a vertex of $\Pi$. The weight function $w$ induces a weight function on the star fan $\Sigma^v$, which by an abuse of notation we also denote by $w$. Moreover, each facewise affine function $f_i$ on $\Pi$ induces a conewise linear function $f_i^v$ on the star fan $\Pi^v$. Then, Proposition \ref{prop:compatibility_intersection_products_divisor_fans} (2) implies that the definitions of divisors and intersection products between divisors on $X$ are compatible with the corresponding notions on $\Pi^v$ given in Section \ref{sec:intersection-divisors}.


\section{Mixed differential calculus} \label{sec:trop-diff-calculus}

Let $X$ be a compact tropical variety of dimension $d$ with tropical weight function $\weight$, and let $\olPi$ be a rational simplicial polyhedral structure on $X$, with induced polyhedral structure $\Pi$ on $\xo$. We denote by $\Pi_\f$ the polyhedral subcomplex of $\Pi$ given by compact faces in $\xo$.

We first develop a differential calculus on $\xo$ defined with respect to $\olPi$. Then, we show that passing from $\olPi$  to a refinement $\olPi'$ is well-behaved. This leads to a differential calculus on the tropical variety $X$.

For each $\tau \in \Pi$, let $\dims\tau$ be the dimension of $\tau$, and denote by $\iota_\tau\colon \tau \hookrightarrow X$ the inclusion map. The star fan of $\tau$ is denoted by $\Pi^\tau$; it has dimension $d-\dims\tau$. The cones in $\Pi^\tau$ are in bijection with the faces $\sigma$ of $\Pi$ that contain $\tau$. We denote by $\sssigma^\tau$ the corresponding cone in $\Pi^\tau$, it has dimension $\dims\sigma-\dims\tau$. The tropical weight function $\weight$ on $X$ induces a tropical weight function on $\Pi^\tau$, denoted $\weight$ by an abuse of notation, turning it into a tropical fan. 

\subsection{Coefficients}  \label{sec:Chow-rings-p1} 

For each simplex $\tau \in \Pi$, let $\ssA^\bul(\tau) = \ssA^{\bul}(\Pi^\tau)$ be the Chow ring of $\Pi^\tau$. This is a graded $\R$-algebra
\[
  \ssA^\bul(\tau) = \ssA^0(\tau) \oplus \dots \oplus \ssA^{d-\dims\tau}(\tau)
\]
In the presentation given in Section~\ref{sec:chow-ring}, the generator given by the ray $\delta^\tau$ of $\Pi^\tau$, for $\delta \ssupface \tau$ in $\Pi$, is denoted by $\x_{\delta^\tau}$. 
For a cone $\sssigma^\tau$ in $\Pi^\tau$, we denote by $\x_{\sigma^\tau}$ the element in $A^{\dims\sigma-\dims\tau}(\tau)$ obtained by the product of $\x_{\delta^\tau}$ over rays $\delta^\tau$ of $\sigma^\tau$.
Denote by 
\[
\deg_\tau \colon A^{d-\dims\tau}(\tau)\to \R
\] 
the degree map induced by $\weight$ on $\Pi^\tau$. 
  
Consider the application  $\ssA^\bul$ from  $\Pi$ to the category of finite-dimensional graded $\R$-algebras, that sends $\tau$ to $\ssA^\bul(\tau)$.  We make a list of properties,  the proofs can be found in~\cite[\S\,3.7]{AP-hodge-fan}.

\begin{itemize}
  \item For each pair of elements $\tau \subface \sigma$ of $\Pi$, there is a \emph{restriction map}
  \[
    \res_{\tau \subface\sigma} \colon \ssA^\bul(\tau) \to \ssA^\bul(\sigma).
  \]
  \item For each pair of elements $\tau \subface \sigma$ of $\Pi$, there is a \emph{Gysin map} 
  \[
    \gys_{\sigma \supface \tau} \colon \ssA^\bul(\sigma) \to \ssA^{\bul+\dims\sigma-\dims\tau}(\tau).
  \]
  \end{itemize}
  
 The following compatibility properties between the degree, restriction and Gysin maps hold:
  
  \begin{itemize}
    \item (\emph{Functoriality}) For each triple $\tau \subface \sigma \subface \delta$ in $\Pi$,
    \[ \gys_{\sigma\supface\tau}\circ\gys_{\delta\supface\sigma}=\gys_{\delta\supface\tau}, \quad\text{and}\quad \res_{\sigma\subface\delta}\circ\res_{\tau\subface\sigma}=\res_{\tau\subface\delta}. \]

    \smallskip
    \item (\emph{Composition} and \emph{Projection formula}) For each pair $\tau \subface \sigma$ in $\Pi$, the composition 
    \[\gys_{\sigma\supface\tau}\circ\,\res_{\tau\subface\sigma}\colon \ssA^\bul(\tau) \to \ssA^{\bul+\dims\sigma-\dims\tau}(\tau)
    \] 
    is multiplication by $\x_{\sigma^\tau} \in \ssA^{\dims\sigma-\dims\tau}(\tau)$. 
    
  \smallskip
    \item (\emph{Diamond property}) For each \emph{diamond} 
$\begin{tikzpicture}[baseline=(c.base), scale=.4, every node/.style={circle, fill=black, inner sep=1pt}],
    \node[label=below:\tiny$\tau$] (0) at (0,0) {};
    \node[label=left:\tiny$\delta$]  (a) at (-1,1) {};
    \node[label=right:\tiny$\delta'$] (b) at (1,1) {};
    \node[label=above:\tiny$\sigma$] (1) at (0,2) {};
    \coordinate (c) at (0,.7) {};

    \draw (0) -- (a) -- (1);
    \draw (0) -- (b) -- (1);
\end{tikzpicture},
$
\textit{i\,e.} with $\tau\ssubface\,\delta,\!\delta'\,\ssubface\sigma$ in $\Pi$, we have
    \[ \gys_{\sigma\ssupface\delta}\circ\,\res_{\delta'\ssubface\sigma} = \res_{\tau\ssubface\delta}\circ\gys_{\delta'\ssupface\tau}. \]
  
    \smallskip
   
    \item (\emph{Compatibility of degree, Gysin and restriction}) For each pair $\tau\subface\sigma$ in $\Pi$,
      \[\deg_{\sigma}=\deg_{\tau} \circ \gys_{\sigma\supface\tau}.\]
         More generally, the \emph{projection formula} holds: for each pair $\tau \subface \sigma$ in $\Pi$, each $\x\in A^{\bul}(\tau)$ and $\y\in A^\bul(\sigma)$,
\[
\deg_\tau\bigl(\x\cdot \gys_{\sigma \supface \tau}(\y)\bigr)= \deg_{\sigma}\bigl(\res_{\tau\subface\sigma}(\x)\cdot \y\bigr).
\]
  \end{itemize}
  Moreover, by definition of the Chow rings, 
  we have the following  vanishing condition. 
  
  \begin{itemize}
  \item For each  $\tau \in \Pi$, and each linear form $\ell$ on (the ambient space of) $\Pi^\tau$, we have 
    \[
    \sum_{ \text{ray}\,\sigma^\tau \in \Pi^\tau} \ell(\e_{\sigma^\tau})\, \x_{\sigma^\tau} =0.
    \]
  \end{itemize}
  
\subsection{Tropical conjugation} We use the Lagerberg formalism~\cite{Lag12}. Let $\delta$ be a face of $\Pi$, $\ssT_\delta$ the tangent space to $\delta$, and 
  $\ssN_\delta$ the lattice of integral points of $\ssT_\delta$.  Take a second copy $\ssbarT_\delta$ and $\ssbarN_{\delta}$ of $\ssT_\delta$ and $\ssN_{\delta}$, respectively, and set
\[
\ssW_{\delta} \coloneqq \ssT_{\delta} \oplus \ssbarT_{\delta}.
\]
For each nonnegative integer $k$, we have a natural decomposition:
\[ 
 \bigwedge^k \ssW_{\delta} = \bigoplus_{p+q=k} \bigwedge^{p,q}\ssW_\delta \quad \text{where} \quad \bigwedge^{p,q}\ssW_\delta \coloneqq\bigwedge^p\ssT_\delta \otimes \bigwedge^q\ssbarT_{\delta}\,.
\]

The isomorphism $\ssT_{\delta} \simeq \ssbarT_{\delta}$ (by the identity map) induces an involution $a \mapsto \bar a$ on $\ssW_{\delta}$,
\[
  \begin{pmatrix}
   0 & \id\\
   \id & 0
    \end{pmatrix} 
    \colon \ssT_{\delta} \oplus \ssbarT_{\delta} \rightarrow \ssT_{\delta} \oplus \ssbarT_{\delta}
\]
that we call the \emph{tropical conjugation}. It  naturally extends to $\bigwedge^k\ssW_{\delta}$, for all nonnegative integers $k$, and yields the identification $\comp{\bigwedge^{p,q}\ssW_{\delta}} = \bigwedge^{q,p}\ssW_{\delta}$, for  $p,q$ with $p+q=k$.

Let $\ssW_\delta^{^*} = \ssT_\delta^{^*}\oplus \overline{\ssT_\delta^{^*}}$ be the dual of $\ssW_\delta$. Denote by $\bigwedge^k\ssW_\delta^{^*}$ and $\bigwedge^{p,q}\ssW_\delta^{^*}$ the duals of $\bigwedge^k\ssW_{\delta}$ and of $\bigwedge^{p,q}\ssW_{\delta}$, respectively. 
We have a similar decomposition
\[
\bigwedge^{k}\ssW_{\delta}^{^*} = \bigoplus_{p+q=k} \bigwedge^{p.q}\ssW_{\delta}^{^*},\]
and also an induced tropical conjugation on $\bigwedge^k\ssW_\delta$ that verifies $\overline{\bigwedge^{p,q}\ssW_{\delta}^{^*}} = \bigwedge^{q,p}\ssW_{\delta}^{^*}$.

\smallskip

We say that multivectors $\v \in \bigwedge^k\ssW_{\delta}$ (\resp $\v \in \bigwedge^{r,s}\ssW_{\delta}$) and multicovectors $\alpha \in \bigwedge^k\ssW_\delta^{^*}$ (\resp $\alpha \in \bigwedge^{r,s}\ssW_\delta^{^*}$) are of degree $k$ (\resp bidegree $(r,s)$).

\begin{convention} We adopt the following convention: if $D$ is a morphism of vector spaces endowed each with a tropical conjugation (as spaces above), we denote by $\bar D$ the \emph{tropical conjugate of $D$} defined by setting for each element $a$ of the source vector space,
  \[\bar D(a) \coloneqq \bar{D(\bar a)}. \qedhere\]  
\end{convention}

\subsection{Dolbeault forms on faces}

For each $\delta \in \Pi$, let $\nC^{^{\,\infty}}_{\delta}$ be the sheaf of smooth functions on $\delta$. The sheaf of \emph{Dolbeault forms of bidegree $(r,s)$} on $\delta$ is the sheaf
\[
\nC^{^{\,\infty}}_{\delta} \otimes \bigwedge^{r,s}\ssW_\delta^{^*}.
\]
By an abuse of notation, we use the same notation for the sheaf on $\xo$ defined by the pushout.

For an inclusion $\tau \subface \delta$, we have the \emph{restriction map} 
\[ 
 \cdot\rest{\tau}\colon \nC^{^{\,\infty}}_{\delta} \otimes\bigwedge^{r,s}\ssW_\delta^{^*} \to \nC^{^{\,\infty}}_{\tau} \otimes\bigwedge^{r,s}\ssW_\tau^{^*}.
\]

\subsection{The sheaf of mixed forms relative to $\Pi$} 

Let $\delta$ be an element of $\Pi$. The sheaf 
\[
\ssA^\bul(\delta)\otimes \nC^\infty_\delta \otimes \bigwedge^{\bul, \bul} \ssW_{\delta}^{^*}
\]
is viewed as the sheaf of $(r,s)$-forms on $\delta$ with values in the ring $A^\bul(\delta)$.

For a triple of nonnegative integers $p,q, k$, set
\[
\ssOmega^{p,q,k}_{\delta} \coloneqq  \ssA^k(\delta) \otimes \nC^{^{\,\infty}}_\delta \otimes \bigwedge^{p-k,q-k}\ssW_\delta^{^*}.
\]
Therefore, sections of $\ssOmega^{p,q,k}_{\delta}$ are $(p-k,q-k)$-differential forms which take values in $\ssA^k(\delta)$. We view elements of the Chow ring $A^k$ as contributing by bidegree $(k,k)$ so that the bidegree of the elements in the right hand side is precisely $(p,q)$. 
Therefore, in the triple $(p,q,k)$ on the left hand side, $(p,q)$ is the bidegree, and $k$ indicates the part that comes from the Chow ring (cohomology) of the star fan. This will be helpful later when we deal with derivations.

\begin{remark}\label{rem:vanishing-mixed}
Sections of $\ssOmega^{p,q,k}_{\delta}$ are $(p-k,q-k)$-differential forms on $\delta$ which take values in $\ssA^k(\delta)$. 
The sheaf $\ssOmega^{p,q,0}_{\delta}$ coincides with the sheaf of Dolbeault forms $\nC^{^{\,\infty}}_\delta \otimes \bigwedge^{p,q}\ssW_\delta^{^*}$ on $\delta$. 
In the ranges $k> \min(p,q, d-\dims{\delta})$ and $k<\max(p-\dims{\delta}, q-\dims{\delta})$, 
we get $\ssOmega^{p,q,k}_{\delta} =0$. In particular, $\ssOmega^{p,d,k}_{\delta} = \ssOmega^{d,q,k}_{\delta}= 0$ if $k\neq d-\dims{\delta}$.
\end{remark}
The sheaf $\ssOmega^{p,q}_{\delta}$ of \emph{mixed $(p,q)$-forms on $\delta$} is 
\[
  \ssOmega^{p,q}_{\delta} \coloneqq \bigoplus_{k\geq 0} \ssOmega^{p,q,k}_{\delta}.
\]

Similar to our convention before, we simply write $\ssOmega^{p,q}_{\delta}$ and $\ssOmega^{p,q,k}_{\delta}$ for the pushout of these sheaves to $X$ via the inclusion map $\delta \hookrightarrow X$.

For an inclusion of faces $\tau \subface \delta$, the two restriction maps $\res_{\tau \subface \delta}$ and $\cdot\rest{\gamma}$ yield the following 
\begin{equation}\label{eq:gluing}
\begin{tikzcd}
  \ssOmega^{p,q,k}_{\delta} = \ssA^k(\delta) \otimes \nC^{^{\,\infty}}_\delta \otimes \bigwedge^{p-k,q-k}\ssW_\delta^{^{*}}\arrow[r, "\,\id\otimes-\rest\tau\,"] & \ssA^k(\delta) \otimes \nC^{^{\,\infty}}_\tau \otimes \bigwedge^{p-k,q-k}\ssW_\tau^{^{*}}\\
& \ssOmega^{p,q,k}_{\tau} = \ssA^k(\tau) \otimes \nC^{^{\,\infty}}_\tau \otimes \bigwedge^{p-k,q-k}\ssW_\tau^{^{*}}  \arrow[u, "\res_{\tau\subface\delta}\otimes\id"']
\end{tikzcd}.
\end{equation}

The sheaf $\ssOmega^{p,q,k}$ of \emph{mixed $(p,q)$-forms with values in $A^k$ on $X$, relative to $\Pi$}, is the result of the gluing of sections of $\ssOmega^{p,q,k}_{\delta}$, $\delta \in \Pi$, 
along the diagrams in~\eqref{eq:gluing}. 
In other words, $\ssOmega^{p,q,k}$ is the kernel of the map of sheaves on $X$
\begin{equation}\label{eq:gluing2}
\begin{tikzcd}[column sep=6cm]
\bigoplus\limits_{\delta\in \Pi} \ssOmega^{p,q,k}_{\delta} \arrow[r, "\bigoplus_{\tau\subface \delta}\Bigl(\,\bigl(\id\otimes-\rest\tau\bigr) - \bigl(\res_{\tau\subface\delta}\otimes\id\,\bigr)\Bigr)"] & \bigoplus\limits_{\substack{\tau,\delta\in \Pi \\ \tau\subface\delta}} \ssA^k(\delta) \otimes \nC^{^{\,\infty}}_\tau \otimes \bigwedge^{p-k,q-k}\ssW_\tau^{^*}.
\end{tikzcd}
\end{equation}
Concretely, a section of $\ssOmega^{p,q,k}$ on an open set $U\subset X$ is a collection 
\[
\a = (\a_\delta)_\delta \,\, \text{ with } \,\, \a_\delta \in \ssA^k(\delta) \otimes \nC^{^{\,\infty}}_\delta(U\cap \delta) \otimes \bigwedge^{p-k,q-k}\ssW_\delta^{^{*}}
\]
such that 
\[ \a_\delta\rest\tau = \res_{\tau \subface\delta}(\a_\tau) \qquad \text{ for all } \tau \subface \delta \text{ in } \Pi. \]

The sheaf  $\ssOmega^{p,q}$ of \emph{mixed $(p,q)$-forms} on $X$ relative to $\Pi$ is given by
\begin{equation} \label{eq:decomp_toric_weight}
\ssOmega^{p,q} \coloneqq \bigoplus_{k\geq 0}\ssOmega^{p,q,k}.
\end{equation}
In particular, $\ssOmega^{0,0}$ is the sheaf of facewise smooth functions (with respect to $\Pi$). 
On the other extremity, it follows from Remark~\ref{rem:vanishing-mixed} that we have for all $p,q$
\begin{equation}\label{eq:omegadd}
\ssOmega^{p,d} = \bigoplus_{\delta \in \Pi}\ssOmega^{p,d,d-\dims{\delta}}_\delta \quad \text{and}\quad \ssOmega^{d,q} = \bigoplus_{\delta \in \Pi}\ssOmega^{d,q,d-\dims{\delta}}_\delta.
\end{equation}

In the following, we write $\ssOmega^{\bul,\bul}_\Pi$ when we wish to mention the dependency on $\Pi$.

\subsection{Tropical conjugation on mixed forms} \label{sec:sign-convention}

We extend the tropical conjugation to the sheaves $\ssOmega_\delta^{p,q,k}$,  and the subsheaf $\ssOmega^{p,q} \hookrightarrow \bigoplus_k\left(\bigoplus_{\delta} \ssOmega_\delta^{p,q,k}\right)$ by setting
\[
\bar{\z\otimes\alpha} \coloneqq (-1)^k \z\otimes\bar{\alpha} \quad \text{for all}\,\, \delta\in \Pi, \,\, \z\in \ssA^k(\delta), \text{ and }\, \text{section } \alpha  \text{ of }\nC^{^{\,\infty}}_\delta \otimes \ssW^{p-k,q-k}_\delta, 
\]
extended by linearity to all sections of $\ssOmega_\delta^{p,q,k} =A^k(\delta) \otimes \nC^{^{\,\infty}}_\delta \otimes \bigwedge^{p-k,q-k}\ssW_{\delta}^{^*}$.

\begin{remark}[Significance of the sign]
  Let $\delta \ssupface \tau$ be a pair of faces in $\Pi$ and let $1_\tau$ denote the constant function taking value 1 on $\tau$. Via the integration map defined in Section~\ref{subsec:degree_map}, the element 
  $\x_{\delta^\tau} \otimes 1_\tau \in A^1(\tau)\times \nC^{^\infty}_\tau(\tau) = \ssOmega^{1,1,1}_\tau(\tau)$ can be viewed as a current of integration on $\delta$ 
  given by the Dirac mass on $\tau \ssubface \delta$ times $\nvect^{\star}_{\delta/\tau} \wedge \barnvect_{\delta/\tau}^\star$, where $\nvect^{\star}_{\delta/\tau}$ is the linear form that vanishes on $\ssT_\tau$ and takes value 1 on $\nvect_{\delta/\tau}$.  This explains the sign convention appearing in the tropical conjugation of a mixed form.
\end{remark}

\subsection{Wedge product of mixed forms}\label{sec:wedge-product-p1} 
There is a natural wedge product on the sheaves $\ssOmega_{\delta}^{p,q,k}$ and $\ssOmega^{p,q}$:
\[
\begin{tikzcd}[row sep=0pt]
\ssOmega_{\delta}^{p,q,k} \times \ssOmega_{\delta}^{r,s,l} \arrow[r, "\wedge"]& \ssOmega_\delta^{p+r, q+s, k+l} & \ssOmega^{p,q} \times \ssOmega^{r,s} \arrow[r, "\wedge"]& \ssOmega^{p+r, q+s}, \\
\bigl(\a_\delta, \b_\delta\bigr) \arrow[r, mapsto]& \a_\delta\wedge \b_\delta & \bigl(\,(\a_\delta)_\delta, (\b_\delta)_\delta\,\bigr) \arrow[r, mapsto]& (\a_\delta\wedge \b_\delta)_\delta
\end{tikzcd}
\]
with the product $\a_\delta \wedge \b_\delta$ on the level of sections given by the natural wedge product on the level of sheaves
\[
\begin{tikzcd}[row sep=0pt]
\left(\ssA^k(\delta) \otimes \nC^{^{\,\infty}}_{\delta}\otimes \bigwedge^{p-k,q-k}\ssW_\delta^{^*} \right) \times \left(\ssA^l(\delta) \otimes \nC^{^{\, \infty}}_\delta \otimes \bigwedge^{r-l,s-l}\ssW_\delta^{^*} \right)\arrow[r, "\wedge"]& \ssOmega_\delta^{p+r, q+s, k+l}\\
\bigl( \y\otimes b, \z\otimes d\bigr) \arrow[r, mapsto]& (\y\cdot \z) \otimes (b \wedge d), 
\end{tikzcd}
\]
for $\y\in \ssA^k(\delta)$ and $\z \in \ssA^l(\delta)$, and $b, d$ sections of $\nC^{^{\,\infty}}_{\delta}\otimes \bigwedge^{p-k,q-k}\ssW_\delta^{^*}$ and $\nC^{^{\, \infty}}_\delta \otimes \bigwedge^{r-l,s-l}\ssW_\delta^{^*}$.

\subsection{Mixed differential operators $\dm$ and $\bar\dm$} \label{subsec:mixed-differential-operators}
We define differential operators $\dm$ and $\dmb$ that act on mixed forms.

\subsubsection{Operators $\dh_\delta$ and $\dhb_\delta$, and contraction by multivectors on facewise Dolbeault forms} \label{sec:dd} 
Let $\delta$ be a face of $\Pi$.
There are two operators $\d_\delta$ and $\dhb_\delta$ acting on Dolbeault forms $\nC^{^{\,\infty}}_\delta \otimes \bigwedge^{\bul,\bul}\ssW_\delta^{^*}$. Namely,  
\begin{equation*}
\dh_\delta \colon \nC^{^{\,\infty}}_\delta \otimes \bigwedge^{p,0}\ssW_\delta^{^*} = \nC^{^{\,\infty}}_\delta \otimes \bigwedge^{p}\ssT_\delta^* \longrightarrow \nC^{^{\,\infty}}_\delta \otimes \bigwedge^{p+1,0}\ssW_\delta^{^*} = \nC^{^{\,\infty}}_\delta \otimes \bigwedge^{p+1}\ssT_\delta^{^*}
\end{equation*}
is the usual differentiation on smooth forms on $\delta$. Tensoring on both sides by $\bigwedge^q \overline{\ssT_\delta^{^*}}$, this gives 
\[
\dh_\delta\colon \nC^{^{\,\infty}}_\delta \otimes \bigwedge^{p,q}\ssW_\delta^{^*} \longrightarrow \nC^{^{\,\infty}}_\delta \otimes \bigwedge^{p+1,q}\ssW_\delta^{^*}.
\]
Similarly, we get
 \[
 \dhb_\delta\colon \nC^{^{\,\infty}}_\delta \otimes \bigwedge^{p,q}\ssW_\delta^{^*} \longrightarrow \nC^{^{\,\infty}}_\delta \otimes \bigwedge^{p,q+1}\ssW_\delta^{^*}.
 \]
It is easy to see that $\dhb_\delta$ is the tropical conjugate of $\dh_\delta$, that is, 
\[ \dhb_\delta\alpha = \bar{(\dh_\delta\bar\alpha)}. \]

If $\v\in \bigwedge^{r,s}\ssW_\delta$ is an $(r,s)$-multivector, we denote by $\imathh_\v$ 
the contraction of Dolbeault forms on $\delta$ by $\v$, that is,  
\[
\imathh_\v\colon \nC^{^{\,\infty}}_\delta \otimes \bigwedge^{\bul,\bul}\ssW_\delta^{^*} \to \nC^{^{\,\infty}}_\delta \otimes \bigwedge^{\bul-r,\bul-s}\ssW_\delta^{^*}, \qquad \alpha \longmapsto \imathh_\v(\alpha) = \alpha(\v\wedge{}\cdot\,).
\]
By our convention on the tropical conjugation, we have $\imathb_\v = \imathh_{\bar\v}$.

\smallskip

For two operators $f,g$, set $\{f,g\}\coloneqq f\circ g+g\circ f$.
\begin{prop} \label{prop:commutation_operators}
  Let $D$ be an operator among $\dh_\delta,\dhb_\delta,\imathh_{\nu},\imathb_{\nu}$ for some vector $\nu\in \ssT_{\delta}$. Then:
  \begin{itemize}
    \item \emph{(Leibniz rule)} For two Dolbeault forms $\alpha$ and $\beta$ on an open subset of $\delta$, we have
  \[ D(\alpha\wedge\beta) = (D\alpha)\wedge\beta +(-1)^{\deg(\alpha)}\alpha\wedge(D\beta). \]

    \item \emph{(Commutator rule)} We have
  \[ \{\d,\imathh_{\nu}\} = \{\imathh_{\nu},\d\} = \{\bar\d,\imathb_{\nu}\} = \{\imathb_{\nu},\bar\d\} = \frac{\partial}{\partial \nu}. \]
  For any other pair of operators $D_1,D_2$ among $\d,\bar\d,\imathh_{\nu},\imathb_{\nu}$, we have $\{D_1,D_2\} = 0$.
  \end{itemize}
\end{prop}
\begin{proof}
  This follows from direct computations.
\end{proof}

Tensoring by $A^\bul(\delta)$, the operators $\dh_\delta$, $\dhb_\delta$, and $\imathh_{\v}$ extend to 
\[
\dh_\delta \colon \ssOmega_\delta^{p, q, k} \to \ssOmega_\delta^{p+1, q, k}, \quad \dh_\delta \colon \ssOmega_\delta^{p, q, k} \to \ssOmega_\delta^{p, q+1, k}, \quad \imathh_{\v}\colon \ssOmega_{\delta}^{p,q,k} \to \ssOmega_\delta^{p-r, q-s, k}, \text{ for each } p, q, k.
\]

Proposition~\ref{prop:commutation_operators} gives a Leibnitz and a commuator rule for mixed differentials on $\delta$.

\subsubsection{Differential operators $\dm$ and $\dmb$} We now define two differential operators
\[
\dm \colon \ssOmega^{\bul, \bul} \to \ssOmega^{\bul+1, \bul} \quad \textrm{and} \quad \dmb \colon \ssOmega^{\bul, \bul} \to \ssOmega^{\bul, \bul+1}
\]
on mixed differential forms. 

We will define first $\dm$ and $\dmb$ on $\bigoplus_{\delta\in \Pi} \ssOmega^{\bul, \bul, \bul}_\delta$ using an auxiliary data. We will then show that they preserve the subsheaf $\ssOmega^{\bul, \bul}$, thus yielding the two differntial operators on mixed differential forms.
Although the definition of $\dm$ and $\dmb$ on $\bigoplus_{\delta\in \Pi} \ssOmega^{\bul, \bul, \bul}_\delta$ depends on the choice of the auxiliary data, we show that the induced differntials on $\ssOmega^{\bul, \bul}$ is independent of these choices.

The definition is local, so we can assume that $\Pi$ is embedded in  $\ssN_\R=\R^n$.
For each $\delta \in \Pi$, we choose an arbitrary complement $\NN^\delta$ to $\ssN_{\delta}$ in $\ssN=\Z^n$ so that we have
\[
\NN^\delta \oplus \ssN_{\delta} =\Z^n.
\]
For each pair $\delta\ssupface\tau$, we pick $\nvect_{\delta/\tau}$ to be the primitive vector in $\ssN_{\delta}\cap\NN^\tau$ pointing to $\delta$.

\smallskip

We define 
\[
\dm \coloneqq \dm_{\parr} + \dm_{\perp} \colon \bigoplus_{\delta\in \Pi}\ssOmega_\delta^{\bul,\bul} \to \bigoplus_{\delta\in \Pi}\ssOmega_\delta^{\bul+1,\bul} \quad \text{ as the sum of}
\]
\begin{itemize}[leftmargin=*]
\item[$-$] a \emph{tangential part} $\dm_{\parr}$ is given by the sum of facewise differential operators $\dh_\delta$ 
\[
\dm_{\parr}\coloneqq \sum_{\delta \in \Pi}\dh_\delta \colon \bigoplus_{\delta\in\Pi}\ssOmega_\delta^{\bul,\bul} \to \bigoplus_{\delta\in\Pi}\ssOmega_\delta^{\bul+1,\bul}, \quad \text{ and }
\]
\smallskip
\item[$-$] a \emph{transversal part} $\dm_{\perp}$ that measures the boundary effect of differentiation
 \[
 \dm_{\perp}\colon \bigoplus_{\delta\in \Pi}\ssOmega_\delta^{\bul,\bul} \to \bigoplus_{\delta\in\Pi}\ssOmega_\delta^{\bul+1,\bul}
 \]
 It is defined componentwise 
 \begin{align*}
 \dm_{\perp} \colon \ssOmega_{\delta}^{\bul,\bul} \to \bigoplus_{\tau\ssubface \delta}\ssOmega_{\tau}^{\bul+1,\bul} \hookrightarrow \bigoplus_{\tau\in \Pi} \ssOmega_{\gamma}^{\bul+1, \bul},
 \end{align*}
 by sending a section $\z\otimes\alpha$ of $\ssOmega_{\delta}^{\bul,\bul}$ (on an open set of $X$, with $\z$ the part in the Chow ring) 
 to the section $\dm_{\perp}(\z\otimes\alpha)$ of $\bigoplus\limits_{\tau\ssubface \delta}\ssOmega_{\tau \ssubface\delta}^{\bul+1,\bul}$ given by 
 \[ \begin{array}{rrcl}
    \dm_{\perp}(\z\otimes\alpha) \coloneqq   \sum\limits_{\tau\ssubface\delta} \gys_{\delta\ssupface\tau}(\z)\otimes\left(\imathb_{\nvect_{\delta/\tau}}(\alpha)\right)\rest\tau,
 \end{array} 
 \]
 extended by linearity to more general sections. 
\end{itemize}

In particular, the boundary contribution in the distributional sense of $\dm_{\parr}$, via contraction by the unitary vector  at each face of codimension one, is transferred by $\dm_\perp$ into the Chow ring via the Gysin map. 

 Note that for $\z$ of degree $k$, $\gys_{\delta\ssupface\gamma}(\z)$ has degree $k+1$. Also, if $\alpha$ has bidegree $(p-k, q-k)$, then $\imathb_{\nvect_{\delta/\gamma}}(\alpha)\rest\gamma$ has bidegree $(p-k, q-k-1)$. Therefore, 
 \[
 \dm_{\perp} \colon \ssOmega_\delta^{p,q,k} \longrightarrow \bigoplus_{\tau \ssubface \delta}\ssOmega_\tau^{p+1,q,k+1}.
 \]

 We define the operator $\dmb$ as the tropical conjugate of $\dm$, by the relation
\[
\dmb(\a) \coloneqq \bar{\dm(\bar\a)}.
\]
Therefore, with $\z\otimes \alpha$ a section of $\ssOmega_\delta^{\bul, \bul}$ as above, we have
\[
\dmb = \dmb_\parr + \dmb_\perp, \qquad \dmb_\parr = \sum\limits_{\delta\in \Pi} \dhb_\delta, \quad  \text{ and } \quad  \dmb_\perp(\z\otimes \alpha) = \sum\limits_{\tau \ssubface \delta} \gys_{\delta \supface \tau}(\z)\otimes \left(\imathh_{\nvect_{\delta/\tau}}(\alpha\right)\rest{\tau}.
\]

\begin{thm}\label{thm:diff-well-defined-p1}
\begin{enumerate}[label=$(\arabic*)$]
  \item \label{thm:diff-well-defined1} The restrictions of $\dm_{\parr}$ and $\dm_{\perp}$ to the subsheaf $\ssOmega^{\bul, \bul} \subseteq \bigoplus\limits_{\delta\in \Pi}\ssOmega_\delta^{\bul,\bul}$ induce 
\[
\dm_{\parr}  \colon \ssOmega^{\bul,\bul} \to \ssOmega^{\bul+1,\bul} \quad \textrm{,} \quad \dm_{\perp}  \colon \ssOmega^{\bul,\bul} \to \ssOmega^{\bul+1,\bul} \quad \textrm{and} \quad \dm = \dm_\parr+\dm_\perp \colon \ssOmega^{\bul,\bul} \to \ssOmega^{\bul+1,\bul}.
\]

\smallskip

\item \label{thm:diff-well-defined2} The operators $\dm_{\parr}$ and $\dm_{\perp}$ on $\ssOmega^{\bul,\bul}$ are independent of the choices of the subspaces $\NN^\delta$ for $\delta\in \Delta$. 
\end{enumerate}
The same statements hold for $\dmb$.
\end{thm}
This result justifies omitting the mention of $\NN$ when working with the differentials on the sheaf of mixed differentials $\ssOmega^{\bul,\bul}$. Its proof will be given in Section~\ref{sec:proof-thm:diff-well-defined-p1}.

 \smallskip

In the following, a choice of $\NN$ is understood from the context, which fixes the vectors $\nvect_{\sigma/\tau}$ for all pairs $\sigma \ssupface\tau$ in $\Pi$.

\subsection{Constant sections} Let $x\in \xo$ be a point lying in the relative interior of face  $\gamma \in \Pi$.
Let $\ssN_\R =\R^n$ be the real vector space where a local chart at $x$ lives, and consider the dual vector space 
$\ssM_\R = \ssN_\R^\dual$. For each face $\tau \supfaceq \gamma$, and 
each pair of nonnegative integers 
$r,s$,  the inclusion $\ssW_\tau \subseteq \ssN_\R\oplus \overline{\ssN_\R}$ yields a restriction map 
\[
\rest{\tau}{\cdot}\colon\bigwedge^{p-k} \ssM_\R \otimes \bigwedge^{q-k} \overline{\ssM_\R} \to \bigwedge^{p-k,q-k}\ssW_\tau^{^*}. 
\]
For an element $\z \in A^k(\gamma)$, we 
also get the element $\res_{\gamma \subface \tau}(\z)\in A^k(\tau)$. 

\begin{defi}[Constant sections] \label{def:vanishing-constant} 
  Let $\gamma$ be a face of $\Pi$ and let $x$ be a point in the relative interior of $\gamma$. 
  Pick an element $\z \in A^k(\gamma)$ and an element $\alpha \in \bigwedge^{p-k} \ssM_\R \otimes \bigwedge^{q-k} \overline{\ssM_\R}$.
  By restriction, $\z\otimes\alpha$ defines a section $\a$ of the sheaf $\ssOmega^{p,q}$ in a neighborhood $U$ of $x$.
 Such a section of $\ssOmega^{p,q}$ is called \emph{constant}. By an abuse of notation, we denote it by $\z\otimes \alpha$. 
 
 More generally, a linear combination with real coefficients 
 of sections of the form $\z\otimes \alpha$ as above (with possibly varying $k$), will be also called constant. 
\end{defi}

\begin{lemma}\label{lem:vanishing-constant}  Let $x$ be a point in the relative interior of a face $\gamma$ of $\Pi$, and let $\a = \z\otimes \alpha$ be a constant section in a neighborhood $U$ of $x$. The differentials $\dm(\a)$ and $\dmb(\a)$ are zero. 
\end{lemma}
\begin{proof}  
  The tangential part $\dm_{\parr}(\a)$ is clearly zero, so we need to show that the transversal part $\dm_{\perp}(\a)$ is also zero at all points $y$ in the neighborhood $U$ of $x$. 
  Let $\delta\supface\gamma$ be a face such that $y\in \ring{\delta} \cap U$.
   The transversal part at $y$ is given by the contribution from faces $\tau \ssupface \delta$. By definition, using the projection formula, this is
  \[ 
  \sum_{\tau\ssupface\delta} \gys_{\tau\supface\delta}\left(\res_{\gamma\subface\tau}(\z) \right) \otimes \imathb_{\nvect_{\tau/\delta}}(\alpha)\rest\delta = \sum_{\tau\ssupface\delta} \left(\res_{\gamma\subface\delta}(\z)\cdot\x_{\tau^\delta}\right) \otimes \imathb_{\nvect_{\tau/\delta}}(\alpha)\rest\delta. 
  \]
  The evaluation of the above sum at $\w \in \bigwedge^{p-k, q-k-1}\ssW_{\delta}$ is the element of $A^{k+1}(\delta)$ given by
  \[ 
  (-1)^{p+q-2k-1}\res_{\gamma\subface\delta}(\z)\cdot\sum_{\tau\ssupface\delta} \alpha(\w\wedge \barnvect_{\tau/\delta}) \x_{\tau^\delta} = (-1)^{p+q-1}\res_{\gamma\subface\delta}(\z)\cdot\sum_{\tau\ssupface\delta} \overline{\imath_{\w}(\alpha)}(\nvect_{\tau/\delta}) \x_{\tau^\delta}. 
  \]
   Note that $\overline{\imath_\w(\alpha)}$ is a linear form on $\ssN_\R$, and its restriction to $\NN^\delta \subset \ssN_\R$ 
   naturally induces a linear form that lives in $\ssM^\delta_{\R}$. The above sum is then zero in the Chow ring $A^\bul(\delta)$ of $\Sigma^{\delta}$, by the Vanishing Condition in Section~\ref{sec:Chow-rings-p1}. 
   Since this holds for all $\w$, we infer that $\dm_{\perp}(\a)$ vanishes at $y$, and the claim follows. 
   The proof for $\dmb(\a)$ is similar.
\end{proof}

\subsection{Proof of Theorem~\ref{thm:diff-well-defined-p1}} \label{sec:proof-thm:diff-well-defined-p1}
We only need to prove the statements for $\dm$; the assertions for $\dmb$ follow by taking the tropical complex conjugation.
  
\smallskip

Assume~\ref{thm:diff-well-defined1} holds. We explain how deduce~\ref{thm:diff-well-defined2}. Let $\a$ be a section in $\ssOmega^{p,q}(V)$ for some open set $V$ in $\xo$. Take a point $x \in V$, and
  let $\delta$ be a face of $\Pi$ that contains $x$. Let $\b$ be a constant section of $\ssOmega^{p,q}$ defined 
  on a neighborhood $U\subset V$ of $x$ whose restriction to $\delta\cap U$ is the value of $\a_\delta$ at $x$. 
  
 By Lemma~\ref{lem:vanishing-constant}, $\dm(\b) = 0$. Therefore, replacing $\a$ with $\a-\b$ if necessary, we can suppose that $\a_\delta$ vanishes at $x$. 
 The parallel part $\left(\dm_{\parr}\a\right)_\delta$ is clearly independent of $\NN$, 
 we thus need to prove that $\left(\dm_{\perp}\a\right)_\delta$ does not depend on $\NN$. 
  
  For each face $\tau\in \Pi$ with $\tau \ssupface \delta$, consider the restriction $\a_\tau$ of $\a$ to $\tau \cap U$. Let $\nvect_{\tau/\delta}^\star$ be the unique element of $\ssM_\tau$ that takes value 1 on $\nvect_{\tau/\delta}$ and vanishes on $\ssN_\delta$.
  Since the restriction $\a_\tau\rest{U\cap \delta}=\a_{\delta}$ vanishes at $x$, $\a_\tau(x)$ can be decomposed as a sum of terms of the form $\z\otimes\nvect^{\star}_{\tau/\delta}\wedge\alpha$ and of the form $\z\otimes\bar\nvect_{\tau/\delta}^\star\wedge\alpha$. 
  This decomposition is independent of the choice of splitting $\NN$. 
  Moreover, we have 
  \[
 \imathb_{\nvect_{\tau/\delta}}(\barnvect^\star_{\tau/\delta}\wedge\alpha)\rest{\delta\cap U}(x) = \alpha\rest{U\cap \delta}(x) \quad \text{and} \quad \imathb_{\nvect_{\tau/\delta}}(\nvect_{\tau/\delta}^\star\wedge\alpha)\rest\delta = 0,
 \]
  independently of the choice of $\NN$. 
  Combining these facts, from the definition of $\dm_\perp$, we get
  \[
  \dm_\perp(\z\otimes \barnvect^\star_{\tau/\delta}\wedge\alpha)\rest{U\cap \delta}(x) = \res_{\delta \subface \tau}(\z)\otimes \alpha\rest{U\cap \delta}(x)\quad \text{and}\quad \dm_\perp(\z\otimes\nvect^{\star}_{\tau/\delta}\wedge\alpha)\rest{U\cap \delta}(x) = 0.
  \]
This proves the independence the definition of $\dm$ from the choice of the splitting.
 
  \smallskip

  It remains to prove \ref{thm:diff-well-defined1}. We need to show that $\dm\a$ verifies the compatibility conditions verified by the sections of the sheaf $\ssOmega^{p+1,q}$. 
  Via the decomposition given in~\eqref{eq:decomp_toric_weight}, we can moreover assume that $\a \in \ssOmega^{p,q,k}(U)$ for some $k$ and open subset $U\subset \xo$. 
  
  Let $x \in U$ and consider a pair of faces $\gamma \ssubface \delta$ with $x \in \gamma$. Proceeding as above, we can assume without loss of generality that $\a_{\delta}$, and therefore $\a_\gamma$, both vanish at $x$.
  
  Since the compatibility $\dm_\parr\a_\gamma = {\dm_{\parr}\a_\delta}\rest{U\cap \gamma}$ is automatic, we only 
  need to show the compatibility for the transversal parts at $x$, that is, we
    have to prove the following equality at the point $x$ 
  \[ 
  (\dm_\perp\a)_\delta)\rest\gamma(x) = \res_{\gamma\subface\delta}\left((\dm_\perp\a)_\gamma(x)\right) \in A^{k+1}(\delta) \otimes \bigwedge^{p-k, q-k-1}\ssW_\gamma^{^*}.
  \]
 This amounts to showing that for any $\v\in \bigwedge^{p-k, q-k-1}\ssW_{\gamma}$, we have
  \[ 
  \imathh_\v((\dm_\perp\a)_\delta(x)) = \imathh_\v(\res_{\gamma\subface\delta}((\dm_\perp\a)_\gamma(x))) \in A^{k+1}(\delta).
  \]

  \smallskip

For each face $\tau \supface \gamma$, let $\b_\tau\coloneqq\imathh_\v(\a_\tau) \in \ssOmega_\tau^{k,k+1,k}(U\cap \tau)$. Using the identity
\[
\imathh_\v \dm_\perp = (-1)^{\deg(\v)}\dm_\perp \imathh_\v,
\] 
we reduce to showing the equality
  \[ (\dm_\perp\b)_\delta(x) = \res_{\gamma\subface\delta}((\dm_\perp\b)_\gamma(x)) \in A^{k+1}(\delta). \]

  For each face $\tau\ssupface\delta$, let $\delta'$ be the unique face of $\tau$ distinct from $\delta$ such that $\gamma\ssubface\delta'\ssubface\tau$. 
  Note that, since $\a_\delta(x)=0$, we have
  \[
  \barnvect_{\tau/\delta}-\barnvect_{\delta'/\gamma} \in \ssbarT_{\delta} \subseteq \ker(\b_\delta(x)) \subseteq \ker(\b_\tau(x)).
  \]
   Hence, we have 
  \begin{align*}
    (\dm_\perp\b)_\delta(x)
      &= \sum_{\tau\ssupface\delta} \gys_{\tau\supface\delta}(\imathb_{\nvect_{\tau/\delta}}(\b_\tau(x))) 
      = \sum_{\tau\ssupface\delta} \gys_{\tau\supface\delta}(\imathb_{\nvect_{\delta'/\gamma}}(\b_\tau(x))) \\
      &= \sum_{\tau\ssupface\delta} \gys_{\tau\supface\delta}(\res_{\delta'\subface\tau}(\imathb_{\nvect_{\delta'/\gamma}}(\b_{\delta'}(x)))) 
      = \sum_{\tau\ssupface\delta} \res_{\gamma\subface\delta}(\gys_{\delta'\supface\gamma}(\imathb_{\nvect_{\delta'/\gamma}}(\b_{\delta'}(x)))).
  \end{align*}
  For each $\delta' \ssupface \gamma$, three cases can occur:
  \begin{itemize}
    \item  Either $\delta'$ already appears in the above sum; 
    \item or, $\delta' = \delta$ and then $\b_{\delta'}(x) = 0$; 
    \item or, the ray $\delta'^\gamma$ verifies $\res_{\gamma\subface\delta}(\x_{\delta'^\gamma}) = 0$.
  \end{itemize}  
Therefore,  we get that
  \begin{align*}
    (\dm_\perp\b)_\delta(x)
      &= \sum_{\delta'\ssupface\gamma} \res_{\gamma\subface\delta}(\gys_{\delta'\supface\gamma}(\imathb_{\nvect_{\delta'/\gamma}}(\b_{\delta'}(x)))) = \res_{\gamma\subface\delta}\Bigl( \sum_{\delta'\ssupface\gamma} \gys_{\delta'\supface\gamma}(\imathb_{\nvect_{\delta'/\gamma}}(\b_{\delta'}(x))) \Bigr)\\ 
      &= \res_{\gamma\subface\delta}((\dm_{\perp}\b)_\gamma(x)), 
  \end{align*}
as required. \qed

\begin{remark}[Alternate definition of the transversal part]\label{rem:alternative-diff}
  The proof suggests an alternate way to define the transversal part of the differential $\dm \colon \ssOmega^{\bul,\bul} \to \ssOmega^{\bul+1, \bul}$, that does not use the splitting $\NN$. Let $\a = \z \otimes \alpha$ be a section of $\ssOmega^{\bul,\bul}$ defined in a neighborhood $U$ of a point $x \in \delta$, for $\delta\in \Pi$. Choose a constant section $\b = \z\otimes \beta$ of $\ssOmega^{\bul,\bul}$ on a neighborhood $U'\subset U$ of $x$ such that $(\alpha-\beta)\rest{\delta\cap U'}(x)=0$. Then, let $\a'=\a\rest{U'}-\b = \z\otimes \alpha'$, with $\alpha'=\alpha\rest{U'}-\beta$. Set
  \[
    (\dm_\perp\a)_\delta(x)  \coloneqq  \sum_{\eta\ssupface\delta} \gys_{\eta\supface\delta}(\z)\otimes\imathb_{\nvect_{\eta/\delta}}(\alpha')\rest\delta(x).
  \]
    This does not depend on the choice of the normal vectors $\nvect_{\eta/\delta}$. 
\end{remark}

\subsection{Composition of differentials} We start by the following.
\begin{prop}
  We have $\dm\dm = 0$.
\end{prop}

\begin{proof} It is enough to prove the vanishing of $\{\dm, \dm\}=2\,\dm\dm$.
  As a direct consequence of Lemma \ref{prop:commutation_operators}, we get that $\{\dm_{\parr},\dm_{\parr}\} = \{\dm_{\perp},\dm_{\parr}\} = 0$. The relation $\{\dm_{\perp}, \dm_{\perp}\} = 0$ comes from the fact that, for a diamond configuration $\gamma\ssubface\delta,\!\delta'\ssubface\tau$, we have
  \[ \nvect_{\tau/\delta}\wedge\nvect_{\delta/\gamma} = -\nvect_{\tau/\delta'}\wedge\nvect_{\delta'/\gamma}. \qedhere \]
\end{proof}

\begin{prop}
  We have $\{\dm,\bar\dm\} = 0$.
\end{prop}

\begin{proof}
  Once again, by Lemma \ref{prop:commutation_operators}, it is clear that $\{\dm_{\parr}, \dmb_{\parr}\} = 0$, and that $\{\dm_{\perp},\dmb_{\parr}\} = -\{\dm_{\parr}, \dmb_{\perp}\}$. Note that the minus sign comes from the fact that 
  $\bargys_{\delta\supface\gamma}=-\gys_{\delta\supface\gamma}$, by the sign convention in Section~\ref{sec:sign-convention}:
  \[
  \bargys_{\delta\supface\gamma}(\z)=  \overline{\gys_{\delta\supface\gamma}(\bar\z)} = (-1)^k\overline{\gys_{\delta\supface\gamma}(\z)}=(-1)^{2k+1}\gys_{\delta\supface\gamma}(\z), \quad \text{ for }\z\in A^k(\delta),
  \] 
 with the last equality because of the degree change 
 in the Chow ring. 
 
 \smallskip

 It remains to check the vanishing $\{\dm_{\perp},\dmb_{\perp}\} = 0$. Take a diamond configuration $\gamma\ssubface\delta,\!\delta'\ssubface\tau$ as in the proof of the previous proposition. The above vanishing statement reduces to checking the following identity
  \[ \nvect_{\tau/\delta}\wedge\barnvect_{\delta/\gamma} + \nvect_{\tau/\delta'}\wedge\barnvect_{\delta'/\gamma} = -\barnvect_{\tau/\delta}\wedge\nvect_{\delta/\gamma} - \barnvect_{\tau/\delta'}\wedge\nvect_{\delta'/\gamma}. \]
  To prove this identity, note that by the choice of the primitive vectors in terms of $\NN$, 
  there exist integer numbers $\lambda, \lambda'$ such that
  \[ \nvect_{\tau/\delta} = \nvect_{\delta'/\gamma} + \lambda\nvect_{\delta/\gamma}, \quad\text{and}\quad \nvect_{\tau/\delta'} = \nvect_{\delta/\gamma} + \lambda'\nvect_{\delta'/\gamma}. \]
 Using these relations, we get by a direct verification
  \begin{align*}
    \nvect_{\tau/\delta}\wedge\barnvect_{\delta/\gamma} + \nvect_{\tau/\delta'}\wedge\barnvect_{\delta'/\gamma}
      &= (\nvect_{\delta'/\gamma} + \lambda\nvect_{\delta/\gamma}) \wedge \barnvect_{\delta/\gamma} + (\nvect_{\delta/\gamma} + \lambda'\nvect_{\delta'/\gamma})\wedge\barnvect_{\delta'/\gamma} \\
      &= -(\barnvect_{\delta'/\gamma} + \lambda\barnvect_{\delta/\gamma}) \wedge \nvect_{\delta/\gamma} - (\barnvect_{\delta/\gamma} + \lambda'\barnvect_{\delta'/\gamma})\wedge\nvect_{\delta'/\gamma} \\
      &= -\barnvect_{\tau/\delta}\wedge\nvect_{\delta/\gamma} - \barnvect_{\tau/\delta'}\wedge\nvect_{\delta'/\gamma}. \qedhere
  \end{align*}
\end{proof}

\subsection{$\dm\dmb$ operator}\label{sec:description-ddbarf}
We provide an explicit description of the $\dm\dmb$ operator on piecewise smooth functions.
Let $U$ be an open subset of $\xo$. For $f\in \ssOmega^{0,0}(U)$ (with respect to $\Pi$), $\dm\dmb(f)\in \ssOmega^{1,1}(U) = \ssOmega^{1,1,1}(U)\oplus \ssOmega^{1,1,0}(U)$. The components are described as follows. 
We have $\dmb_{\perp}f=0$, as by definition it belongs to $\ssOmega^{0,-1,1}(U)$. Therefore, 
\[
\dm\dmb f= \dm_{\parr}\dmb_\parr f + \dm_{\perp}\dmb_\parr f, \quad \dm_{\parr}\dm_\parr f\in \ssOmega^{1,1,0}(U) \,\, \text{and} \,\, \dm_{\perp}\dm_\parr f \in \ssOmega^{1,1,1}(U).
\]

The $\delta$-component of $\dm\dmb(f)$, for $\delta\in \Pi$, is thus given by 
\[
(\dm_{\parr}\dmb_\parr f)_\delta =  \dm_{\parr}\dmb_{\parr}f\rest{\delta\cap U} = \dh\dhb(f\rest{\delta\cap U})\in \ssOmega_\delta^{1,1,0}(U\cap\delta) \quad \text{ and } \quad
(\dm_{\perp}\dmb_\parr f)_\delta\in \ssOmega_\delta^{1,1,1}(U\cap \delta).
\] 
The (1,1,1)-component is given as follows. For a point $x\in U\cap \delta$ and each face $\tau \supfaceq \delta$, 
let $h_\tau$ be the linear function on the tangent space $\ssT_{\tau}$ given by the differential of $f\rest{\tau}$ at $x$. Choose a chart of $\xo$ given by on open neighborhood $U'\subset U$ of $x$ embedded in a linear space $\ssN_\R \simeq \R^n$ with $x$ identified with the origin,
 and let $l$ be a linear function on $\ssN_\R$ 
such that $l\rest{\ssT_\delta} = h_\delta$ (with $\ssT_\delta$ naturally identified with a subspace of $\ssN_\R$). 
Then, for each face $\tau \supface \delta$, $h_\tau-l\rest{\ssT_\tau}$  vanishes on $\ssT_{\delta}$. Therefore, the collection of functions $h_\tau-l\rest{\ssT_\tau}$, $\tau \supface \delta$, induces a conewise linear function $g$ on the star fan $\Pi^\delta$. This yields an element $\fl(g) \in A^1(\delta)$. 
We have
\[
\dm_\perp\dmb_\parr(x) =\fl(g)\in A^1(\delta).
\] 
As $x$ varies in $\delta$, the $\dm_\perp\dmb_\parr(x)$ form a smooth section of the constant 
sheaf $A^1(\delta)$ on $\delta$.

\subsection{Integration of mixed differential forms} \label{subsec:degree_map} 

In this section, we define integration of top-degree mixed forms. 
The integration map $\int\,\colon \ssOmega^{d,d} \to \R \cup\{\infty\}$
will be defined for sections with support in bounded open sets of $\xo$ or for semipositive forms. 

By~\eqref{eq:omegadd}, we have 
 \[
 \ssOmega^{d,d} = \bigoplus_{\delta\in \Pi}\ssOmega_\delta^{d,d, d-\dims{\delta}}.
 \] 

Let $U\subset X$ be an open set. For a face $\delta\in \Pi$ of dimension $\dims{\delta}=k$, a mixed $(d,d)$ form on 
$U\cap\delta$ is a linear combination of elements of the form $\z \otimes \alpha$ for  $\z \in A^{d-k}(\delta)$ and $\alpha$ a section in 
$\nC^{^{\,\infty}}_\delta(U\cap \delta) \otimes \bigwedge^{k,k}\ssW_\delta^{^*}$. (By Remark~\ref{rem:vanishing-mixed}, we have $\ssOmega_\delta^{d,d,j} =0$ if $j\neq d-\dims{\delta}$.)

We say that $\nu_{\delta} \in \bigwedge^k \ssT_{\delta}$ is a \emph{canonical multivector of $\delta$} if $\nu_{\delta} = \nvect_1 \wedge \dots \wedge \nvect_k $ for a basis $\nvect_1, \dots, \nvect_k$ of $\ssN_{\delta}$. 
There exist two choices for $\nu_\delta$ differing by a sign. 
This choice defines an orientation of $\delta$. The integration of $d$-forms on $\delta$ is defined relative to this orientation. 
Changing the multivector changes the orientation, therefore, the definition of the integral 
is independent of the choice of the canonical multivector.

Fix a volume multivector $\nu_{\delta}$, and denote by $\bar{\nu}_\delta \in \nu_{\delta} \in \bigwedge^k \ssbarT_{\delta}$ the conjugate of $\nu_{\delta}$.  
We have the contraction map given by $\imathb_{\nu_\delta} \colon \bigwedge^{k,k}\ssW^{^*}_\delta \to \bigwedge^{k,0}\ssW^{^*}_\delta$ by $\imathb_{\nu_\delta}(\alpha)(\cdot) = \alpha(\bar{\nu}_\delta \wedge{}\cdot\,)$. 

  Then, we set 
\[ 
\int_{U\cap \delta} \z \otimes \alpha \coloneqq \varepsilon(\delta)\deg_{\delta}(\z) \, \int_{U\cap \delta} \bar\imath_{\nu_\delta}(\alpha), \qquad \varepsilon(\delta) =(-1)^{\binom{k+1}{2}},
\]
and extend it by linearity to all of $\ssOmega_{\delta}^{d,d}$. 

For each section $\fa = (\fa_{\delta})_{\delta\in \Pi}$ of $\ssOmega^{d,d}$ with compact support and a bounded open set $U \Subset \xo$ over which $\fa$ is defined, we set 
\[
\int_U\fa = \sum_{\delta\in \Pi} \int_{U\cap \delta} \fa_\delta.
\]

The \emph{degree map} is by definition the integration of top-degree mixed forms on $X$, for those that are either semipositive or compactly supported. In particular, we use $\deg(\omega^d)=\int\omega^d$ for a semipositive $(1,1)$-form on $\xo$.

\begin{remark}\label{rem:chosen-sign}
  The chosen sign $\epsilon(\delta)$ in the right had side of the above definition ensures that for a semipositive $(1,1)$-form $\omega$, we have $\int \omega^d \geq 0$ (see Section \ref{sec:tropical_monge_ampere}). 
\end{remark}

More generally, given a continuous function $\varphi \colon \xo\to\R$ with compact support, we set 
\[
\int \varphi \fa = \sum_{\delta\in \Pi} \int_{\delta} \varphi\rest{\delta}\fa_\delta.
\]

We provide an explicit description of this integral in a special case of interest. Let $\a_1, \dots, \a_d \in \ssOmega^{1,1}(\xo)$, mixed $(1,1)$-forms defined with respect to the polyhedral structure $\Pi$ on $\xo$ induced from a polyhedral structure $\comp\Pi$ on $X$. For each $\delta\in \Pi$, write $\a_{j,\delta} = \y_{j,\delta}+\alpha_{j,\delta}$, with $\y_{j,\delta}\in \Omega^{1,1,1}_\delta(\delta)$ and $\alpha_{j,\delta} \in  \Omega^{1,1,0}_\delta(\delta)$. In particular, at each point $x\in \delta$, we get an element $\y_{j,\delta}(x)\in A^1(\delta)$. 

Let $\deg_\delta \colon A^{d-\dims{\delta}}(\delta)\to \R$ be the degree map on the Chow ring of the star fan of $\delta$.
 Then for any subset $J \subset [d]$ of cardinality $d-\dims{\delta}$, we get the function
 \[
 \deg_\delta(\prod_{j\in J} \y_{j,\delta}) \colon \delta \to \R, \qquad x\mapsto \deg_\delta(\prod_{j\in J} \y_{j,\delta}(x)).
 \]

\begin{prop}\label{prop:integration-formula} Let $\varphi\colon \xo\to \R$ be a continuous function with compact support $K \subset \xo$.
 Then, we have
  \[
  \int\varphi\, \a_1\wedge \dots \wedge \a_d =  \sum_{\delta} \sum_{\substack{j_1<\dots<j_l \\ l=d-\dims{\delta}}}\varepsilon(\delta)\int_{\delta} \deg_{\delta}(\y_{j_1,\delta}\dots\y_{j_l,\delta}) \varphi\rest{\delta}  \alpha_{1,\delta}\wedge \dots \wedge \widehat{\alpha_{j_1,\delta}}\wedge \dots \wedge \widehat{\alpha_{j_l,\delta}}\wedge \dots \wedge \alpha_{d,\delta}.
  \]
  where $\varepsilon(\delta) = (-1)^{\binom{\dims\delta+1}{2}}$.
\end{prop}
\begin{proof}
By definition, we have 
\[
\int \varphi \a_1\wedge \dots \wedge \a_d = \sum_{\delta \in \Pi} \int_\delta \varphi\rest{\delta}\,\a_{1,\delta}\wedge \dots \wedge \a_{\delta, d}.
\]
For $\delta\in\Pi$ and $J\subseteq [d]$, we have $\bigwedge_{j\in J}\alpha_{j,\delta} =0$ provided that $|J|>d-\dims{\delta}$. Similarly, for $I\subseteq [d]$, we have $\prod_{i\in I}\y_{i,\delta}=0$ provided that $|I|> \dims{\delta}$. Therefore, we can write 
\[
  \int_\delta \varphi\rest{\delta}\a_{1,\delta}\wedge \dots \wedge \a_{\delta, d} = \sum_{j_1<\dots<j_l} \int_\delta \varphi\rest{\delta}\,\y_{j_1,\delta}\dots\y_{j_l,\delta}\alpha_{1,\delta}\wedge \dots \wedge \widehat{\alpha_{j_1,\delta}}\wedge \dots \wedge \widehat{\alpha_{j_l,\delta}}\wedge \dots \wedge \alpha_{d,\delta},
\]
from which the result follows from the definition of the integration given above.
\end{proof}

\subsection{Behavior of $\ssOmega^{\bul,\bul}$ under refinements} \label{subsec:mixed_forms_and_subdivisions}

Let $\ol{\Pi'}$ be a refinement of $\olPi$, and denote by $\Pi'$ the corresponding refinement of $\Pi$. Denote by $\ssOmega_{\Pi'}^{\bul,\bul}$ and $\ssOmega_{\Pi}^{\bul,\bul}$ the corresponding sheaves of mixed forms relative to $\Pi$ and $\Pi'$, respectively. 
There is a natural injection $\Phi\colon \ssOmega^{\bul,\bul}_{\Pi} \hookrightarrow \ssOmega_{\Pi'}^{\bul,\bul}$ defined as follows.
Let  $U$ be an open subset of $\xo$, and let $\a=(\a_{\delta})_{\delta\in \Pi}$ be an element of $\ssOmega^{\bul,\bul}_{\Pi}(U)$. We define $\a' \coloneqq \Phi(\a) =(\a'_{\delta'})_{\delta'\in \Pi'}\in \ssOmega_{\Pi'}^{\bul,\bul}(U)$ as follows.
Let $\delta'$ be a face of $\Pi'$ and let $x$ be a point of $\relint(\delta') \cap U$. 
Let $\delta$ be the smallest face of $\Pi$ containing $\delta'$. Assume without loss of generality that $\a_\delta(x)$ is of the form $\z \otimes \alpha$ with $\z \in A^k(\Pi^\delta)$ and $\alpha \in \ssW^{p-k,q-k}_\delta$, for some integer $k$,
 with $\Pi^\delta$ the star fan of $\delta$ in $\Pi$. 

Let $\Pi'^{\delta'}$ be the star fan of $\delta'$ in $\Pi'$. Then, $\Pi'^{\delta'}$ is a refinement of $\Pi^{\delta}$. 
In particular, we have an injection of graded real algebras $\iota\colon A^{\bul}(\Pi^{\delta}) \hookrightarrow A^{\bul}(\Pi'^{\delta'})$, see \cite[Thm.\,10.8]{AP-hodge-fan}. 
At the level of the $A^1$, that generates the algebra, this is given by the injection of the space of conewise linear functions on $\Pi^\delta$ into the space of conewise linear functions on $\Pi'^{\delta'}$. 
Then, $\a'_{\delta'}(x) = \z' \otimes \alpha'$ with $\alpha' = \alpha_{\delta}\rest{\delta'}$ and $\z' =\iota(\z)\in A^k(\Pi'^{\delta'})$.

Note that for $k=\dims{\delta'}=\dims{\delta}$, the inclusion $\iota\colon A^{d-k}(\Pi^{\delta}) \hookrightarrow A^{d-k}(\Pi'^{\delta'})$ is comptible with the degree maps $\deg_{\delta'}$ and $\deg_{\delta}$, that is $\deg_{\delta}\circ\iota = \deg_{\delta'}$,
 see~\cite[Lem.\,10.9]{AP-hodge-fan}. 

\begin{prop}
  The injection $\Phi\colon \ssOmega^{\bul,\bul}_{\Pi} \hookrightarrow \ssOmega_{\Pi'}^{\bul,\bul}$ respects the inclusions of $\ssOmega^{0,0}_{\Pi}$ and $\ssOmega_{\Pi'}^{0,0}$ into $C^0(X)$, and commutes with the tropical conjugation, the wedge product, the differentials, and the degree map.
\end{prop}
\begin{proof} The statements follow from the definition of $\Phi$ and compatibility of the degree map under refinements on the level of star fans. 
\end{proof}

\begin{defi}
For each pair of nonnegative integers $p,q$, we define the \emph{sheaf of mixed $(p,q)$-forms} $\ssOmega^{p,q}_{X}$ on $X$, simply denoted $\ssOmega^{p,q}$ if there is no risk of confusion, by
\[
\ssOmega^{p,q}_{X} \coloneqq \lim_{\substack{\longrightarrow\\\Pi}} \ssOmega^{p,q}_{\Pi},
\]
where $\Pi$ varies over polyhedral structures on $\xo$ induced by polyhedral structures $\olPi$ on $X$.
\end{defi}

\subsection{Stoke's Theorem} 
We fix a polyhedral structure  $\comp{\Pi}$ of $X$ and denote by $\Pi$ the induced polyhedral structure on $\xo$.
Let $\Pi_\f$ be the collection of compact faces of $\Pi$.

Let $\delta \in \Pi_\f$ and $\a_{\delta}$ a section of $\ssOmega^{d-1,d}_\delta(\delta)$. By~\eqref{eq:omegadd}, 
extension by zero yields a global section $\a=(\a_\tau)_{\tau\in \Pi}$ 
 of $\ssOmega^{d-1,d}(\xo)$, with $\a_\tau=0$ for all  $\tau\neq \delta$.  We say that $\a$ is \emph{supported in $\delta$}.

\begin{prop} \label{prop:stokes_formula_for_one_face} 
   Let $\a$ be an element of $\ssOmega^{d-1,d}(\xo)$  supported on $\delta$. Then we have 
   \[ 
   \int \dm \a=0. 
   \]
\end{prop}

\begin{proof}
  Let $k = \dims\delta$ be the dimension of $\delta$.  We can suppose $\a_\delta\neq 0$, otherwise, the proof is trivial. 
  Fix a volume multivector $\nu_{\delta}$ of $\delta$, and let $\bar{\nu}_\delta^\dual \in \bigwedge^k\ssbarT_\delta^\dual \simeq \R$ be the unique element that takes value one on the tropical conjugate $\bar{\nu}_\delta \in \bigwedge^k\ssbarT_\delta$. 
  By~\eqref{eq:omegadd}, 
  we can suppose without loss of generality that $\a_\delta=\z \otimes (\alpha \wedge \barnu^\dual_\delta)$ 
  with $\z \in A^{d-k}(\delta)$ and $\alpha \in \nC^{^{\,\infty}}_\delta(\delta) \otimes \bigwedge^{k-1}\ssT_\delta^{^*}$. 
  
By definition of $\dm\a=\bigl((\dm\a)_\tau\bigr)_{\tau\in \Pi}$, we have 
\[
(\dm\a)_\delta = \z \otimes (\dh\alpha \wedge \barnu^\dual_\delta), \quad \text{and} \quad
(\dm\a)_{\gamma} = \gys_{\delta\supface\gamma}(\z)\otimes \imathb_{\nvect_{\delta/\gamma}}(\alpha\wedge \barnu^\dual_\delta)\rest{\gamma}  \,\text{ for }\gamma \ssubface \delta,
\]
and $(\dm\a)_{\tau}=0$ for all other faces $\tau$ of $\Pi$.

  For each codimension 1 face $\gamma \ssubface \delta$, choose a volume multivector $\nu_{\gamma}$ requiring that $-\nvect_{\delta/\gamma}\wedge\nu_{\gamma}=\nu_{\delta}$. Note that $\imathb_{\nu_\gamma} \circ \imathb_{\nvect_{\delta/\gamma}} = - \imathb_{\nu_\delta}$. With the corresponding orientations of $\gamma$, we have
    \begin{align*}
    \int\dm\a
      &= (-1)^{\binom{k+1}{2}} \deg_{\delta}(\z) \int_\delta \imathb_{\nu!_\delta}(\d\alpha \wedge \barnu_\delta^\dual) \\
        &\qquad + \sum_{\gamma\ssubface\delta} (-1)^{\binom{k}{2}} \deg!_{\gamma}\circ \gys_{\delta\supface\gamma}(\z) \int_\gamma \bigl(\imathb_{\nu!_\gamma}\circ\imathb_{\nvect_{\delta/\gamma}}(\alpha\wedge\barnu_\delta^\dual)\bigr)\rest\gamma \\
      &= (-1)^{\binom{k+1}{2}} \deg_{\delta}(\z) \int_\delta (-1)^{k^2}\d\alpha - \sum_{\gamma\ssubface\delta} (-1)^{\binom{k}{2}} \deg_{\delta}(\z) \int_\gamma \bigl(\imathb_{\nu!_\delta}(\alpha\wedge\barnu_\delta^\dual)\bigr)\rest\gamma \\
      &= (-1)^{\binom{k}{2}} \deg_{\delta}(\z)\int_\delta \d\alpha - \sum_{\gamma\ssubface\delta} (-1)^{\binom{k}{2}}  \deg_{\delta}(\z)\int_\gamma (-1)^{k(k-1)}\alpha\rest\gamma \\
      &= (-1)^{\binom{k}{2}} \deg_{\delta}(\z)\Bigl(\int_{\partial\delta} \alpha - \sum_{\gamma\ssubface\delta}  \int_\gamma \alpha\rest\gamma\Bigr) = 0.
  \end{align*}

In the second equality, we use that $\imathb_{\nu!_\delta}(\d\alpha \wedge \barnu_\delta^\dual)=(-1)^{k^2}(\d\alpha \wedge \imathb_{\nu!_\delta}\barnu_\delta^\dual) = (-1)^{k^2}\dh\alpha$, and the equality $\deg_{\delta} = \deg_\gamma\circ \gys_{\delta\ssupface\gamma}$ (see Section~\ref{sec:Chow-rings-p1}).
Similarly, in the third equality, we use $\imathb_{\nu!_\delta}(\alpha \wedge \barnu_\delta^\dual)=(-1)^{k(k-1)}(\alpha \wedge \imathb_{\nu!_\delta}\barnu_\delta^\dual) = (-1)^{k(k-1)}\alpha$.
The term $\int_{\partial\delta} \alpha$ in the last line comes from the usual Stoke's formula $\int_\delta \d\alpha = \int_{\partial\delta} \alpha$ applied to the smooth $(k-1)$-form $\alpha$ on the simplex $\delta$, where $\partial \delta$ is given the orientation induced from $\delta$ by the outward-normal-first convention. This orientation coincides with the orientation determined by $\nu_{\gamma}$ on each $\gamma \ssubface \delta$.  This yields the last equality, and 
 $\int\dm\a=0$ follows.
\end{proof}

From this proposition, we deduce the following.
\begin{thm}[Stokes' Theorem] \label{thm:general_stokes_formula} 
  Let $\a=(\a_\tau)_{\tau\in\Pi}$ be an element of $\ssOmega^{d-1,d}(\xo)$ such that $\a_\tau =0$  for all $\tau \not \in \Pi_\f$. Then, we have
   \[ 
  \int \dm \a=0.
   \]
\end{thm}
\begin{proof} Using~\eqref{eq:omegadd}, we can write $\a =\sum_{\delta\in \Pi_\f} \b(\delta)$ with 
  $\b(\delta)$ a section of $\ssOmega^{d-1,d}(\xo)$ supported on $\delta$, for each $\delta\in \Pi_\f$.
The theorem follows by applying Proposition~\ref{prop:stokes_formula_for_one_face} to each $\b(\delta)$.
\end{proof}

 Let $\CC=\supp{\Pi_\f}$ be the union of all compact faces $\delta \in \Pi$, and denote by  $\interior(\CC)$ its interior, so that $\interior(\CC) = \CC \setminus \partial\CC$.  
 Given a form $\b = (\b_\tau)_{\tau\in \Pi}$ a section of $\ssOmega^{d,d}$, 
we set 
\[
\int_{\interior(\CC)}\b = \sum_{\substack{\tau\in \Pi_f \\ \relint(\tau)\subset\interior(\CC)}} \int_\tau \b_\tau.
\]
 Then, we have the following.

\begin{cor} \label{cor:int_C}
  Let $\a$ be an element of $\ssOmega^{d-1, d}(\xo)$ facewise smooth on $\Pi$ such that $\a_\delta=0$ for all $\delta\not\in\Pi_\f$. Then, we have 
  \[ 
  \int_{\interior(\CC)} \dm \a=-\int_{\partial \CC} \dm \a.
   \]
\end{cor}
\begin{proof}
  Observe that 
\[
\interior(\CC)=\bigsqcup_{\substack{\tau\in \Pi_\f\\\relint(\tau) \subset \interior(\CC)}}\relint(\tau),\quad \text{and}\quad \partial \CC=\bigcup_{\substack{\tau \in \Pi_\f \\\tau \subset \partial \CC}} \tau.
\]
  The statement is then a formal consequence of Theorem \ref{thm:general_stokes_formula}.
\end{proof}

We say that $\a =(\a_\tau)_{\tau\in\Pi}\in \ssOmega^{d-1,d}(\xo)$ has \emph{compact support in the interior of $\CC$} if there exists a compact subset $K \subset \interior(\CC)$ such that 
for each $\tau \in \Pi$, the component $\a_{\tau}$  is supported in $K \cap \tau$. Note in particular that $\a_\tau=0$ for all $\tau\not\in \Pi_\f$.

\begin{cor} \label{cor:compactly_supported_stokes_formula}
   Suppose that $\a$ is a mixed $(d-1, d)$ form with compact support in the interior of $\CC$. Then, we have 
  \[ \int_{\interior(\CC)} \dm \a=0 \]
\end{cor}
\begin{proof}
This follows from the previous corollary by observing that $(\dm\a)_\tau=0$ for all $\tau \subset \partial\CC$.
\end{proof}

\begin{cor}[Tropical integration by parts formula] \label{compactly_supported_integration_by-parts-formula}
  Let $U\subset \xo$ be an open subset. Let $\zeta \in \ssOmega^{d-1,d-1} (U)$ be a mixed form such that $\dm\zeta = \bar\dm\zeta = 0$. Let $\varphi,\psi \in \PSm(U)$ be picewise smooth functions on $U$ 
  such that $\Supp(\varphi) \Subset U$. Then, 
  \[ \int_U(\varphi \cdot \dm\bar\dm\psi \wedge \zeta) = -\int_U(\dm\varphi \wedge \bar\dm\psi \wedge \zeta) = \int_U(\psi \cdot \dm\bar\dm\varphi \wedge \zeta). 
  \]
\end{cor}
\begin{proof}
  Since $\Supp(\varphi) \Subset U$, we may take a polyhedral  structure $\comp\Pi$ on $X$ inducing $\Pi$ on $\xo$ 
  such that $\Supp(\varphi) \Subset \interior(\CC)$ where $\CC = \supp{\Pi_\f}$. Let $\a \coloneqq \varphi \,  \dmb \psi \wedge \zeta \in \ssOmega^{d-1, d}(\xo)$. Then, $\a$ has compact support in the relative interior of $\CC$. Since $\dm \zeta=0$, the Leibniz rule for differential forms implies 
  that 
  \[
  \dm \a=\varphi \, \dm \dmb \psi \wedge \zeta +\dm \varphi \wedge \dmb \psi \wedge \zeta.
  \] Therefore, applying Corollary \ref{cor:compactly_supported_stokes_formula}, we get  $\int_U(\varphi \cdot \dm\bar\dm\psi \wedge \zeta) = -\int_U(\dm\varphi \wedge \bar\dm\psi \wedge \zeta)$. This proves the first equality. The second equality can be obtained similarly.
\end{proof}

\subsection{Local potentials} For future use, we state the following proposition.

\begin{prop} \label{prop:difference_local_potential_is_affine} 
  Let $U$ be an open subset of $\xo$, and $h, h' \in \PSm(U)$. Suppose that $\dm \dmb h=\dm \dmb h'$. Then $h-h'$ is locally an affine function.
\end{prop}
\begin{proof} This is a local question, so we can assume that there exists a polyhedral structure $\ol{\Pi}$ with induced polyhedral structure $\Pi$ on $\xo$ such that $h$ and $h'$ are sections of $\Omega^{0,0}_\Pi(U)$. By the description given in Section~\ref{sec:description-ddbarf} 
  of $\dm\dmb(h)$ and $\dm\dmb(h')$, we infer that for any $\delta\in \Pi$ with $\delta \subset U$, the restriction of $h-h'$ on $\delta$ is affine.
  
  Let $\delta$ be a face of $\Pi$ such that all the faces $\tau \supseteq \delta $ of $\Pi$ are contained in $U$. Then, from the description of $\dm\dmb(f)$ for $f=h-h'$, using the notation in Section~\ref{sec:description-ddbarf}, 
   we deduce that the conewise linear function $g$ on $\Pi^{\delta}$ does not depend on the chosen point $x$ of $\relint(\delta)$, and moreover, since $\dm\dmb(f)=0$, we deduce that $\fl(g)=0$ in the Chow ring. This means that $g$ is the restriction of a global  linear function on $\Pi^\delta$. Therefore, $h-h'$ is affine on a neighborhood of $\relint(\delta)$.

  To conclude, given a point $x\in U$, choose a refinement $\comp{\Pi'}$ of $\comp{\Pi}$ such that $x$ appears in the interior of a face $\delta'$ of $\Pi'$, and in addition each $\tau'\in \Pi'$ with $\tau'\supseteq \delta'$ is included in $U$. What preceded then gives a neighborhood of $x$ over which $h-h'$ is affine. This proves the proposition. 
\end{proof}


\section{Examples of mixed differentials} \label{sec:examples}
We provide examples of mixed differential forms, some coming from existing literature.

\subsection{Metric graphs}\label{sec:example_metric_graphs} Let $G=(V, E)$ be a finite connected graph, and let $\ell \colon E \to \R_+$, $e\mapsto \ell_e$, be an edge length function. 
The pair $(G, \ell)$ yields a metric graph $\Gamma$ obtained by inserting an interval $I_e$ of length $\ell_e$ between the two extremities of each edge $e$. 
The tropical structure on $\Gamma$ turns it into a tropical manifold, see e.g.~\cite[\S\,5]{ACM}, and the graph $G$ puts a unimodular polyhedral structure $\Pi$ on $\Gamma$ with 0-dimensional faces vertices in $V$ and 1-dimensional faces, interval edges in $\Gamma$.
 For each vertex $v$, the star fan $\Pi^v$ of $v$ is 
isomorphic to the tropical line in $\R^{d_v-1}$ where $d_v$ is the valence of $v$ in $G$, and the tropical line has rays $\R_{\geq 0} \e_1, \dots, \R_{\geq0} \e_{d_v-1}$ and $\R_{\geq0}\e_0$, with $\e_0=-\e_1-\dots -\e_{d_v-1}$. 

A section $f\in \ssOmega^{0,0}_\Pi(\Gamma)$ is a continuous function $f\colon \Gamma \to \R$ whose restriction to each inteval edge $I_e$ is smooth.
Choose a parametrization $t_e$ of $I_e$. We have 
\[
\dmb(f) = \sum_{e\in E} f'(t_e)\,\mathrm{d}\bar t_e \in \ssOmega^{0,1}_\Pi(\Gamma).
\]
Moreover, 
\[
\dm\dmb(f) = \sum_{e\in E} f''(t_e)\,\mathrm{d}t_e\wedge \mathrm{d}\bar t_e  +\sum_{v\in V} \left(\sum_{e=vu} \mathrm{sl}_ef(v)\right)\delta_v\in \ssOmega^{1,1}_\Pi(\Gamma).
\]
The term $f''(t_e)\,\mathrm{d}t_e\wedge \mathrm{d}\bar t_e$ is a section of $\ssOmega_e^{1,1,0}(e)$, while the second term $\sum_{v\in V} \left(\sum_{e=vu} \mathrm{sl}_e(v)\right)\delta_v$ is a section of $\ssOmega_v^{1,1,1}(v)$, that is, an element of $A^1(v)\simeq \R$. The dirac symbol $\delta_v$ indicates that it is supported on $v$.
 The slope $\mathrm{sl}_ef(v)$ is the outgoing slope of $f$ at $v$ along the edge $e$. 

 Therefore, we get the equality $-\dm\dmb(f) = \Delta(f)$ where $\Delta$ denotes the metric graph Laplacian. 

\subsection{Smooth tropical Dolbeault forms}\label{sec:tropical-dolbeault}

  Let $X$ be an embedded tropical variety as in Section~\ref{subsubsec:projective_tropical_variety-p1}. This means that $\xo \subset \ssN_\R\simeq \R^n$ and $X$ arises as the compactification of $\xo$ in a tropical toric variety $\TP_\Delta$ defined by a unimodular fan $\Delta$ in $\ssN_\R$. (The rational fan $\Delta$ is required to induce a fan structure on the recession cone of $\xo$.)
  Let $\mathcal A^{\bul,\bul}$ be the sheaf of tropical Dolbeault forms on $X$, in the sense of Lagerberg~\cite{Lag12}. 
  A \emph{smooth tropical Dolbeault form} $\alpha$ of bidegree $(p,q)$ on an open subset of $X$ is locally given by the restriction  to $U\cap \xo$  of a smooth $(p,q)$ form on an open subset $U\subset \R^n$. (The section $\alpha$ is sometimes required to satisfy the extra condition that it is constant near the boundary $X\setminus \xo$ 
  under the projections to the boundary, see \cite{JSS19}.)
 
    We claim that there exists
 an injection $\mathcal A^{\bul, \bul} \hookrightarrow \ssOmega^{\bul,\bul}$.
 Choose a unimodular polyhedral structure $\comp\Pi$ 
 on $X$ with induced polyhedral structure $\Pi$ on $\xo$ such that the recession cones of the faces of $\Pi$ form a subfan of $\Delta$.
  Let $x$ be a point in $\xo$. Let $U$ be an open neighborhood of $x$ in the ambient space $\ssN_{\R}$. Let $\alpha$ be a smooth $(p,q)$-differential form on $U$ inducing a smooth tropical Dolbeault form on $U\cap \xo$. 
  We define a section in $\ssOmega^{p,q}(U \cap \xo)$ as follows. For each face $\delta \in \Pi$, 
  let $\a_{\delta}$ be the element
  \[ 
  \a_\delta = 1 \otimes \alpha\rest{U\cap \delta} \in A^0(\delta) \otimes \nC^{^\infty}_\delta(U\cap \delta)\otimes \bigwedge^{p,q}\ssW_\delta^{^*} = \ssOmega^{p,q,0}_\delta(U\cap \delta).
  \]
  Then, the collection $\a=(\a_\delta)_{\delta\in \Pi}$ is a section of $\ssOmega_\Pi^{p,q,0}(U\cap \xo)$.
The smooth tropical Dolbeault $(p,q)$-forms are precisely sections of $\Omega^{p,q}$ that are locally on $\xo$ of the above form (with the possible extra constraint along the boundary at infinity).

\smallskip  
  We claim moreover that mixed differentials preserve smooth tropical Dolbeault forms, and they coincide with differentials on smooth tropical Dolbeault forms, usually denoted $d'$ and $d''$. To see this, by definition of $\dm$ and $\dmb$, 
  it will be sufficient to check that transversal differentials are trivial on smooth tropical Dolbeault forms. 
  Let $\delta \in \Pi$, $x\in \delta$, and $\alpha$ a $(p,q)$-differential form on a neighborhood of $x$ in the ambient space. 
  Denote by $\a$ the mixed differential form corresponding to $\alpha$, as described above. 
  Then, for any $\v \in \bigwedge^{p,q-1}\ssW_{\delta}$, we have
  \[ \imathh_\v((\dm_\perp\a)\rest\delta(x))=(-1)^{p+q-1}(\dm_\perp\a)\rest\delta(x). \]
  Set $\ell \coloneqq \bar{\imathh_\v(\alpha(x))} \in \ssM_{\R}$. We get
  \[ (-1)^{p+q-1}\sum_{\eta\ssupface\delta} \ell(\nvect_{\eta/\delta})\x_{\eta/\delta} \in A^1(\delta) \]
  which is zero, by the Vanishing Condition in Section~\ref{sec:Chow-rings-p1}.

\subsection{Delta-forms} We now discuss the connection between $\delta$-forms and mixed differentials. 
Before proceeding, we make few remarks. First, by Theorem~\ref{theo:duality_A_MW}, for each simplicial fan of dimension $r$, 
  there exists a perfect pairing 
  \[
  A^j(\Sigma)\times \MW_{j}(\Sigma) \to \R,
  \]
  inducing an isomorphism $\MW_j(\Sigma) \simeq A^j(\Sigma)^\dual$. If $\Sigma$ is a tropical fan endowed with a tropical weight function, the corresponding 
 degree map $\deg\colon A^r(\Sigma) \to \R$ induces a paring $A^j(\Sigma) \times A^{r-j}(\Sigma)\to \R$. 
In general, there is no relation between $A^j(\Sigma)^\dual$ and $A^{r-j}(\Sigma)$. However, if $\Sigma$ satisfies the Poincaré duality, then the pairing between $A^j$ and $A^{r-j}$ is perfect, and we obtain an identification $\MW_j(\Sigma) \simeq A^{r-j}(\Sigma)$.
  Tropical varieties whose local fans satisfy the Poincaré duality are called \emph{tropical homology manifolds}, see~\cite{AAPS}.

  \smallskip

Let now $X$ be an embedded tropical variety as in the previous section.
 A delta-form in the sense of Gubler--Künnemann~\cite{GK17}  is a pair $(Y, \alpha)$ consisting of a tropical cycle $Y$ in $X$ of dimension $k$ and a Dolbeault form $\alpha$ on $Y$ of bidegree $(p,q)$ on $Y$. 
 Let $\comp\Pi$ be a polyhedral structure on $X$ with induced polyhedral structure $\Pi$ on $\xo$ 
 such that $Y$ is a Minkowski weight $\weight_Y$ on $\Pi_k$, the collection of $k$-dimensional faces of $\Pi$.
  For each face $\delta$ of $\Pi$ of dimension $\leq k$, $\weight_Y$ induces a 
  Minkowski weight of dimension $k-\dims{\delta}$ on the star fan $\Pi^\delta$. If $X$ is a tropical homology manifold, by the discussion above we get an element 
  $\z_\delta$ associated to this Minkowski weight in the Chow ring $A^{d-k}(\delta)$ of $\Pi^\delta$ (note that $\Pi^\delta$ is of dimension $d-\dims{\delta}$). Set $\a_\delta \coloneqq \z_\delta\otimes \alpha\rest{\delta} \in \Omega^{p+d-k,q+d-k, d-k}_\delta$. 
  Then, $\a=(\a_\delta)_{\delta \in \Pi}$ 
  is a mixed differential of bidegree $(p+d-k,q+d-k)$ on $X$. 
    This defines an injection from the set of $\delta$-forms into the set of mixed differential forms. 
As in the case of smooth forms, the two differentials $\dm_\perp$ and $\dmb_\perp$ vanish on $\delta$-forms. Therefore, the inclusion of $\delta$-forms in the mixed forms is strict in general.

  Without the assumption that $X$ be a tropical homology manifold, the above picture fails.

   In two recent work~\cite{Mih23, Mih24} (see also~\cite{BGK25}), Mihatsch provides an extension of the framework of $\delta$-forms in $\R^n$. 
   A delta-form in these work is a polyhedral current $T$ such that both $d'T$ and $d''T$ remain polyhedral. It is proven in~\cite[Thm.\,1.2]{Mih23} that $T$ is a delta-form if it is balanced in the sense of Def.\,3.2 in \emph{loc.\,cit.} 
   At this stage, we do not see any relation between these $\delta$-forms and the formalism of mixed differentials.

\subsection{Green forms} Fix a polyhedral structure $\comp\Pi$ on $X$ with induced polyheral structure $\Pi$ on $\xo$. For each vertex $v\in \Pi_0$, choose an element $\beta_v \in A^p(v)$, where $A^\bul(v)$ is the Chow ring of the star fan $\Pi^v$. By linear interpolation, we obtain a mixed $(p,p)$ form $\beta \in \ssOmega^{p,p}(\xo)$. The $(p+1, p+1)$ form $\dm\dmb\beta$ is of the same type. 

Consider now a cycle $Z \subset X$ of codimension $p$ given by a Minkowski weight $w \colon \Pi_{d-p} \to \R$ (sastifying the balancing condition around $d-p-1$ faces of $\Pi$). If $X$ is a tropical homology manifold (see the discussion in the preceding section), by Theorem~\ref{theo:duality_A_MW}, we obtain an element $z_v \in A^p(v)$ for each vertex $v$. For each $\sigma \in \Pi$, and each pair of vertices $u,v$ of $\sigma$, we have $\res_{v\subface\sigma}(z_v)=\res_{u\subface\sigma}(z_u)$, in other words, the section $z$ of $\ssOmega^{p,p}(\xo)$ 
associated to the collection $(z_v)_{v\in \Pi_0}$ by linear interpolation is constant on each face. 
A cycle $Z \subset X$ is called \emph{homologically trivial} if the cycle class $\cl(Z)$ in the tropical cohomology $H^{p,p}(X)$ is zero~\cite{ACM}. It follows from the forthcoming work~\cite{AM26} that if $X$ is a Kähler tropical variety in the sense of~\cite{AP-tht}, then $Z$ admits a \emph{Green form}: there exists a section $\beta \in \ssOmega^{p-1,p-1}(\xo)$ such that $\dm\dmb\beta =z$.


\section{Semipositive forms in mixed differential calculus} \label{sec:semipositive_forms}

Let $X$ be a compact tropical variety of dimension $d$ with open part $\xo$.

\subsection{Locally convex functions}
Let $U \subseteq X$ be an open subset. 
\begin{defi} \label{def_locally_convex_paper_1}
  For a function $u \colon U \to \BR$,  we say that
  \begin{enumerate}
    \item $u$ \emph{admits a local affine support} at a point $x \in U$ if there exist a neighborhood $U'$ of $x$ contained in $U$, and an affine function $l \in \Aff(U')$ such that
      \[
      u(x) = l(x) \quad \text{and} \quad u(y) \geq l(y) \quad \forall\, y \in U'.
      \]
    We call $l$ an affine support function of $u$ at $x$.
    \item $u$ is \emph{locally convex at} $x$ if $u$ is continuous at $x$, and moreover, it admits a local affine support at $x$.
     If this holds for all $x\in U$, then we say that 
      $u$ is \emph{locally convex on} $U$. \qedhere
  \end{enumerate}
\end{defi}

We use $\LConv(U)$ to denote the set of continuous locally convex functions on $U$. We write $\LConv \cap \PSm (U)$ for the set of locally convex piecewise smooth functions on $U$, and $\LConv \cap \PL(U)$ for the set of locally convex PL functions on $U$.

\subsection{Real closed semipositive $(1,1)$-form on $X$}

\begin{defi} \label{def:semipositive-form_paper_1} 
  \begin{enumerate}
    \item A \textit{real closed simplicial $(1,1)$-form on $X$} is an element $\omega \in \ssOmega^{1,1}(\xo)$ that satisfies the following property. For each point $x \in X$, there exist a neighborhood $U$ of $x$ and $h \in \PL(U)$ such that $\omega=\dm \dmb h$ on $U \cap \xo$. If there is no risk of ambiguity, we simply refer to such $\omega$ as a \emph{simplicial form} on $X$. 
    \item A \emph{real closed semipositive $(1,1)$-form on $X$} is an element $\omega \in \ssOmega^{1,1}(\xo)$ that satisfies the following property. For each $x \in X$, there exist a neighborhood $U$ of $x$ and $h \in \LConv(U)$ such that  $\omega=\dm \dmb h\rest{U\cap \xo}$ on $U \cap \xo$ and $h\rest{U \cap \xo} \in \PSm(U \cap \xo)$. If this holds, we refer to $h$ as a \emph{local potential} of $\omega$ on $U$. If there is no risk of ambiguity, we simply call such $\omega$ a \emph{semipositive form} on $X$. 
    \item We use $\CK^{\geq 0}(X)$ for the set of semipositive forms on $X$, and $\CK^{\geq 0}_{\PL}(X)$ for the set of semipositive simplicial forms on $X$. \qedhere
  \end{enumerate}
\end{defi}

\begin{remark} \label{rmk:definition_simplicial_forms_independent_choice_local_potential}
  By Proposition \ref{prop:difference_local_potential_is_affine}, the definition of simplicial forms and semipositive forms does not depend on the choice of local potentials. 
\end{remark}

\begin{defi}[$\omega$-psh PL functions] 
  Let $\omega$ be a semipostive simplicial form on $X$. 
  We say that a PL function $\varphi$ on $X$ is an \emph{$\omega$-psh PL function} if for each point $x \in \xo$, there exists a neighborhood $U$ of $x$ such that $\omega$ admits a local potential $h$ on $U$ (so that $\omega=\dm \dmb h$ on $U$), and for any such $h$, we have $h+\varphi \in \LConv(U)$. We use $\PSH_{\omega} \cap \PL(X) $ to denote the class of $\omega$-psh PL functions on $X$.
\end{defi}

\begin{example} \label{example:simplicial_kahler_form_tropical_toric_variety}
  Let $\TP_{\Xi}$ be a projective tropical toric variety with $\Xi$ a complete unimodular fan in $E=\R^n$. Let $h$ be a convex conewise linear function on $\Xi$. Then, $\omega \coloneqq \dm \dmb h$ is a semipostive simplicial form. In fact, for any $x \in \TP_{\Xi}$ with $\delta =\sed(x)$, by definition, there exists a linear function $l_{\delta}$ on $E$ such that $(l_{\delta})\rest{\delta}=h\rest{\delta}$, and $h>l_{\delta}$ on $E \setminus \delta$. Notice that $h-l_{\delta}$ is also a potential of $\omega$ on $E$. Moreover,  $h-l_{\delta}$ factors through the quotient map $E \to E^{\delta} \coloneqq E/T_{\delta}$ in an open neighborhood $U$ of $x$ in $\TP_{\Xi}$. Hence, by definition, $h-l_{\delta}$ extends to $\LConv \cap \PL(U)$.  
  \end{example}

\begin{remark}
  In the setting of Example \ref{example:simplicial_kahler_form_tropical_toric_variety} above, if $h$ is a convex conewise linear function on a refinement $\Xi'$ of $\Xi$ but not conewise linear on $\Xi$, then $\dm \dmb h$ cannot be extended to a simplicial form or a semipositive form on $\TP_{\Xi}$. 
\end{remark}

\subsection{Semipositive elements in $A^1$}
Let $\Sigma$ be a simplicial rational fan in $\R^n$. Let $\y$ be an element of $A^1(\Sigma)$. We can write 
\[
\y = \sum_{\zeta\in \Sigma_1} a_\zeta \x_\zeta,
\]
for reals $a_\zeta$. Let $f\colon \Sigma \to \R$ be the conewise linear function on $\Sigma$ that takes values $a_\zeta$ at $\e_\zeta$ for each ray $\zeta$ of $\Sigma$. In the notation of Section~\ref{sec:intersection-divisors}, we have $\y=\fl(f)$. We say that $\y$ is \emph{semipositive} if $f$ is locally convex on $\supp{\Sigma}$. 

If $\Sigma'$ is a refinement of $\Sigma$, then the induced map $A^1(\Sigma)\to A^1(\Sigma')$ sends semipositive elements to semipositive elements. 
\begin{remark}[Semipositivity versus nefness]
Let  $\comp{\Sigma}$ be the canonical compactification of $\Sigma$ (obtained by taking the closure of $\supp{\Sigma}$ in the tropical toric variety $\TP_\Sigma$). Denote by $H^{p,q}(\comp{\Sigma})$ the tropical cohomology groups of $\comp{\Sigma}$. There is a bilinear pairing $\langle\cdot\,, \cdot\rangle\colon H^{p,q}(\comp{\Sigma})\times H^{d-p,d-q}(\comp{\Sigma}) \to \R$, and a cycle class map which associates to each tropical subvariety $Z$ of codimension $k$ in $\comp{\Sigma}$, an element $\cl(Z) \in H^{k,k}(\comp{\Sigma})$. By~\cite[Thm.\,1.1]{AP-FY}, for each $p$, $A^p(\Sigma)\simeq H^{p,p}(\comp{\Sigma})$. Moreover, by \cite[Thm.\,1.6]{AP-FY}, an element $\y\in A^1(\Sigma)$ is semipositive in the sense defined above if and only if for each tropical curve $C$ (with positive tropical weight) embedded in $\comp{\Sigma}$, the pairing $\langle \y, \cl(C)\rangle$ is nonnegative. 
\end{remark}

\begin{prop} \label{prop:products-nef-classes} Let $(\Sigma, w)$ be a simplicial fan of dimension $d$ endowed with a nonnegative Minkowski weight $w \in \MWp_d(\Sigma)$, and let $\y_1, \cdots, \y_k$ be $k$ semipositive elements in $A^1(\Sigma)$ with $1 \le k \le d$. Then, we have $\cl_{w}(\y_1 \cdot \dots \y_k) \in \MWp_{d-k}(\Sigma)$. In particular, if $k=d$, then we have $\deg_{w}(\y_1\dots \y_d) \geq 0$.
\end{prop}
\begin{proof} 
  Let $f_1, \dots, f_k$ be conewise linear functions on $\Sigma$ such that $\y_j = \fl(f_j)$. 
  By assumption, $f_j \in \LConv \cap \PL(\Sigma)$.  Then, it follows from \eqref{equation:description_divisors_fans} that $w' \coloneqq \cl_{w}(\y_k)=\div_{w}(f_k) \in \MWp_{d-1}(\Sigma)$. 
  Denote by $\Sigma'$ the support of $w'$ in $\Sigma_{\le (d-1)}$, that we endow with the nonnegative Minkowski weight $\weight'$.
  Furthermore, Proposition~\ref{prop:compatibility_intersection_products_divisor_fans}\,(2) implies that
  \bens
  &&\cl_{w}(\y_1 \cdots \y_k)=\div_{w}(f_1)\cdot {\dots} \cdot\div_{w}(f_{k-1}) \cdot \div_{w}(f_k) \\
  &=&  \div_{w'}(f_1\rest{\Sigma'})\cdot{\dots}\cdot \div_{w'}(f_{k-1}\rest{\Sigma'})= \cl_{w'}(\y_1\rest{\Sigma'} \cdots \y_{k-1}\rest{\Sigma'}).
  \eens
 Note that $(\Sigma', w')$ is of dimension $d-1$, and for each $1 \le i \le k-1$, $f_i\rest{\Sigma'} \in \LConv \cap \PL(\Sigma')$. Therefore, the proof can be completed by an induction on $d$. 
\end{proof}

We end this section with the following lemma.
\begin{lemma} \label{lem:semipositive_elements_are_closed_in_A1}
  Let $\Sigma$ be a simplicial rational fan of dimension $d$ in a real vector space $E=\R^n$. 
  The set of semipositive elements  $A^1_{\ge 0}(\Sigma)$ is closed in $A^1(\Sigma)$ under the Euclidean topology.
\end{lemma}
\begin{proof}
  Let $\{\y_i\}_{i \ge 1} \subset A^1(\Sigma)$ be a sequence such that $\lim_{i \to +\infty}\y_i =\y \in A^1(\Sigma)$. Suppose that $\y_i=\fl(f_i)$ and $\y =\fl(f)$, where  $f_i$ and $f$ are locally convex conewise linear functions on $\Sigma$. Then, by assumption, $\{f_i\}_{i \ge 1}$ converge pointwise to $f$.  Let $l_i \in E^{*}$ be the local affine support function of $f_i$ at $0$. 
  Without loss of generality, we may assume that $\{\y_i\}_{i\ge 1}$ is uniformly bounded in $A^1(\Sigma)$.  This implies that $\{l_i\}_{i \ge 1}$ is uniformly bounded in $E^{*}$. Therefore, after passing to a subsequence, $l_i$ converges to some $l \in E^{*}$. Then, we have $l \le f$ on $E$, and hence $l$ is a local affine support of $f$ at $0$. 

  It remains to show that $f$ is locally convex at $x$ for $x \in \relint (\delta)$, where $\delta$ is a cone in $\Sigma$ of dimension at least one. In this case, it suffices to show that the conewise linear function $f^{\delta}$ induced by $f$ on the star fan $\Sigma^{\delta}$ is locally convex. Note that $\dim \Sigma^{\delta} \le \dim \Sigma -1$ and $f_i^{\delta} \to f^{\delta}$ on $\Sigma^{\delta}$. Therefore, the proof is completed by induction on $\dim \Sigma$. 
\end{proof}

\subsection{Semipositive elements of $\bigwedge^{1,1}\ssW_\delta^{^*}$}
Let $\delta$ be a polyhedron in $\R^n$ with tangent space $\ssT_\delta \subset \R^n$. Recall that $\ssW_{\delta}=\ssT_{\delta}\oplus \ssbarT_{\delta}$. To an element $h \in \bigwedge^{1,1}\ssW^{^*}_\delta$ is associated the bilinear pairing $\langle \cdot\,,\cdot \rangle_h$ on $\ssT_{\delta}$ defined by 
\[
\langle u,v \rangle_h \coloneqq h(u\wedge\bar v)\quad \quad \forall\,\, u,v \in \ssT_{\delta}.
\] 
We say that $h$ is \emph{symmetric} if $\langle \cdot\,,\cdot \rangle_h$ is symmetric. It is easy to see that 
this happens if and only if $\bar h = -h$. 

We say that a symmetric element $h$ is \emph{semipositive}, \resp \emph{positive}, if the corresponding bilinear form is positive semi-definite, \resp positive definite.

If $\gamma$ is a polyhedron included in $\delta$, then we get an inclusion $\ssW_{\gamma} \subseteq \ssW_{\delta}$. This yields a restriction map $\bigwedge^{1,1}\ssW_\delta^{^*} \to \bigwedge^{1,1}\ssW_\gamma^{^*}$. 
The restriction of a semipositive, \resp positive, $(1,1)$-form remains  semipositive, \resp positive.

\subsection{Semipositive sections of $\Omega^{1,1}$} 

Let $U$ be an open subset of $\xo$, and let $\a \in \ssOmega^{1,1}(U)$.  Pick a  polyhedral structure $\comp{\Pi}$ on $X$, with induced polyhedral structure $\Pi$ on $\xo$, so that $\a$ is a section of $\ssOmega^{1,1}_{\Pi}(U)$. Let $\a_\tau \in \ssOmega_\tau^{1,1}(U\cap \tau)$ the $\tau$-component of $\a$, $\tau\in \Pi$.

Let $x \in U$, and let $\delta$ be the face of $\Pi$ containing $x$ in its relative interior. 
The element $\a_\delta(x)$ can be decomposed as the sum of an element $\y \in A^1(\Pi^\delta)$ and an element $h \in \bigwedge^{1,1}\ssW_\delta^{^*}$. 
We say that $\a_\delta$ is \emph{semipositive at $x$} if both $\y$ and $h$ are semipositive (in particular, $h$ is symmetric). We say that $\a$ is a \emph{semipositive element in $\Omega^{1,1}(U)$} if it is semipositive at each point of $U$. 

\begin{remark}
  Take a refinement $\comp{\Pi'}$ of $\comp{\Pi}$, 
  with induced polyhedral structure $\Pi'$ on $\xo$. Suppose that $x$ lies in the relative interior of $\delta' \in \Pi'$. Note that $\delta'\subseteq \delta$. Then, $\a_{\delta'}(x)=\y'+h'$ where $\y'$ is the image of $\y$ in $A^1(\Pi'^{\delta'})$ under the restriction map $A^1(\Pi^\delta) \to A^1(\Pi'^{\delta'})$, and $h'$ is the restriction of $h$, as discussed in the previous section. It follows that both $\y'$ and $h'$ are semipositive. This shows that the definition of semipositivity does not depend on the choice of the polyhedral structure.
\end{remark}

\begin{prop}\label{prop:semipositivity_convexity}
  Let $\omega$ be a semipositive form on $X$. Then, $\omega$ is a semipositive element of $ \ssOmega^{1,1}(\xo)$.
\end{prop}
\begin{proof} 
This statement is local. So we can suppose that $\omega=\dm \dmb f$ for some  $f \in  \LConv(U)$ on an open subset $U\subset \xo$, and a  polyhedral structure $\comp\Pi$ on $X$ with induced polyhedral structure $\Pi$ on $\xo$ such that $f$ is piecewise smooth on $\Pi \cap U$. 
  
Take $\delta\in \Pi$, and let $x\in U$ be a point in the relative interior of $\delta$. The $\delta$-component of $\dm\dmb(f)$ can be written in the form $\y_\delta+\alpha_\delta$ with $\y_\delta\in \Omega_\delta^{1,1,1}$ and $\alpha_\delta \in \Omega_\delta^{1,1,0}$. 
By the description given in Section~\ref{sec:description-ddbarf}, we have $\alpha_\delta = \dh\dhb(f\rest{\delta})$. For the description of $\y_\delta(x)$, recall that for each facec $\tau \supset \delta$, 
$h_\tau$ is the affine function on $\ssT_{\tau}$ given by the differential of $f\rest{U\cap \tau}$ at $x$. Adding an affine function to $f$ if necessary, 
we may assume that $h_{\delta}=0$. 
Thus, $\{h_\tau\}_{\tau \supface \delta}$ induces a conewise linear function $g_x$ on the star fan $\Pi^{\delta}$.  Then, we have $\y_\delta(x)=\fl(g_x)$.  

Since the restriction of $f$ on $\delta$ is convex,  $\alpha_\delta(x)$ is semipositive. It remains to show that $\y_\delta(x)$ is a semipositive element in $A^1(\Pi^{\delta})$. We prove this by induction on $\codim \delta$. If $\codim \delta =0$, there is nothing to prove. Suppose now 
that the statement holds for all faces $\tau$ satisfying $ \dim  \tau> \dim \delta $. Let $l$ be a local affine support function of $f$ at $x$.  By assumption, $l\rest{\delta}=0$. Therefore, $l$ induces an affine function $l^{\delta}$ on $\Pi^{\delta}$, and $l^{\delta}$ is an affine support function for $g_x$ at the origin.

To finish the proof, it suffices to show that $\res_{\delta \subface \tau}(\y_{\delta}(x)) \in A^1_{\ge 0}(\Pi^\tau)$ for every face $\tau \supface \delta$ satisfying $\dim \tau > \dim \delta$. Here, $\res_{\delta \subface \tau} \colon A^1(\Pi^\delta) \to A^1(\Pi^\tau)$ is the restrition map.  
Choose a sequence of points $\{x_m\}_{m \ge 1}$ in the relative interior of $\tau$ with $\lim_{m \to +\infty}x_m=x$. By our induction hypothesis, $\y_{\tau}(x_m)\in A^1_{\ge 0}(\Pi^\tau)$ for each $m \ge 1$. Then, the description of $\y_{\tau}(x_m)$ together with  Lemma \ref{lem:semipositive_elements_are_closed_in_A1} implies that  $\res_{\delta \subface \tau}(\y_{\delta}(x))=\lim_{m \to +\infty} \y_{\tau}(x_m)$ is a semipositive element in $A^1(\Pi^\tau)$,    and the proposition follows. 
\end{proof}

\subsection{Semipositive simplicial forms}
Let $X$ be a compact tropical variety of dimension $d$. Let $\omega$ be a simplicial $(1,1)$-form on $X$. Let $\{U_i\}_{i \in I}$ be a finite open cover of $X$, and $h_i \in \LConv \cap \PL(U_i)$, for every $i \in I$, such that $\omega=\dm \dmb h_i$ on $U_i\cap \xo$. By Proposition \ref{prop:difference_local_potential_is_affine}.
 This implies the existence of a well-defined element $\div(\omega) \in \MW_{d-1}(X)$, locally defined by   $\div(\omega)\rest{U_i\cap\xo}=\div(h_i)$ for each $i \in I$. 
 Similarly, given simplicial forms $\{\omega_j\}_{1 \le j \le k}$ on $X$, we  define the \emph{intersection product} $\div(\omega_1) \cdot {\dots}\cdot \div(\omega_k) \in \MW_{d-k}(X)$ by defining it locally on each $U_i$ 
 as $\div(h_1) \cdot {\dots}\cdot \div(h_k)$, with $h_j$  local potential  of $\omega_j$ on $U_i$, for $j=1, \dots, k$.  

Given a Minkowski weight $\weight_k \in \MWp_{d-k}(X)$, we associate a \emph{real tropical cycle of dimension $(d-k)$} by setting its support to be the closure of the support of $\weight_k$ in $X$, and its real-valued tropical weight given by  $\weight_k$. 
\begin{prop} \label{prop:compatibility_integral_divisors}
  Let $\{\omega_j\}_{1 \le j \le d}$ be semipositive simplicial forms on $X$, and $1 \le k \le d$. Then, $\weight_k \coloneqq \div(\omega_1) \cdot {\dots}\cdot \div(\omega_k) \in \MWp_{d-k}(X)$.  Furthermore, denoting by $Y$ the real tropical cycle of dimension $(d-k)$ associated to $\weight_k$, we have
  \[
  \int_{Y} (\omega_{k+1}\rest{Y}) \wedge \cdots \wedge  (\omega_{d}\rest{Y})=\int_X \omega_1 \wedge \cdots \wedge \omega_d.
  \]
\end{prop}
\begin{proof}
  The first part directly follows from Proposition \ref{prop:products-nef-classes}. The second part immediately follows from Proposition \ref{prop:compatibility_intersection_products_divisor_fans} (3) and Proposition \ref{prop:integration-formula}. 
\end{proof}


\section{Monge-Ampère measures} \label{sec:tropical_monge_ampere}

In this section we define and study Monge--Ampère measures on tropical varieties. 

In the rest of this section, $X$ is a tropical variety of dimension $d$. Given an open subset $U$ of $\xo$, we denote by $\Radonp(U)$ the set of nonnegative Radon measures on $U$.
\subsection{Measures associated to semipositive (1,1)-forms}  Let $\a_1, \dots, \a_d$ be semipositive elements in $\ssOmega^{1,1}(\xo)$. Consider the $(d,d)$-form $\a_1\wedge \cdots \wedge \a_d$. 
\begin{prop} \label{prop:nonnegative-measures-semipositive-tuples}
 For each $\varphi\colon \xo\to \R_{\geq 0}$ with compact support in $\xo$, we have 
  \[ \int \varphi \,\a_1 \wedge \dots \wedge \a_d \geq 0. \]
 That is,  $\a_1 \wedge \dots \wedge \a_d \in \Radonp(\xo)$.
\end{prop}

\begin{proof} We use Proposition~\ref{prop:integration-formula}. By Proposition~\ref{prop:products-nef-classes}, using the notation of that proposition, for $\delta\in \Pi$ of codimension $l=d-\dims{\delta}$, 
  the term $\deg(\y_{\delta, j_1}\dots \y_{\delta,j_l})$ 
  that appears in the integral over $\delta$ is nonnegative. Since $\alpha_{\delta, j}$ are all semipositive, for each $J\subset[d]$ of size $\dims{\delta}$, 
  the Dolbeault $(\dims{\delta},\dims{\delta})$-form $\varepsilon(\delta)\,\bigwedge_{\,j\in J}\, \alpha_{\delta, j}$ on $\delta$ is a measure of nonnegative density everywhere. Therefore, all the terms appearing in the expression of $\int\varphi \a_1 \wedge \dots \wedge \a_d$ in Proposition~\ref{prop:integration-formula} are nonnegative, from which the result follows. 
\end{proof}
As a corollary of
  Proposition~\ref{prop:semipositivity_convexity}, we obtain the following.  
\begin{prop} \label{prop:positive_degree}
  Let $U\subseteq \xo$, and $u_1, \dots, u_d \in \PSm \cap \LConv(U)$. Then for any $\varphi \in C^{\infty}(U)$ with compact support such that $\varphi \ge 0$, we have 
  \[\int_{U} \varphi\ \dm \dmb u_1 \wedge \dots \wedge \dm \dmb u_d \ge 0. \]
That is, $\dm \dmb u_1 \wedge \dots \wedge \dm \dmb u_d \in \Radonp(U)$.
\end{prop}
\begin{proof}
The forms $\dm \dmb u_j$ are all semipositive by Proposition~\ref{prop:semipositivity_convexity}. A local argument similar to the proof of Proposition~\ref{prop:nonnegative-measures-semipositive-tuples} allows to conclude.
\end{proof}

\subsection{Local Bedford--Taylor theory}

In this section, we assume that $U \subset \xo$  is an open subset belonging to a tropical chart of $\xo$. Via this chart, we identify $U$ with an open subset of a tropical fanfold $\supp{\Sigma}$ for a tropical fan $(\Sigma, \varpi)$. The main result of this section is Proposition~\ref{prop:Local_Bedford--Taylor_theory}.

 Given a compact topological space $L$, denote by $\|\cdot\|_{C^0(L)}$ the maximum norm on $C^0(L)$.
\begin{lemma}[Chern-Levine-Nirenberg inequalities]  \label{lem:Chern-Levine-Nirenberg_inequalities}
Let $L, K $ be compact subsets of $U$ such that $K \subset \interior(L)$. Then, the following hold. 
\begin{enumerate}[label=$(\arabic*)$]
\item\label{CLN1} There exists a positive constant $\ssub{C}!_{K,L}$ depending only on  $K$ and $L$ such that for any $u_1, \dots, u_d$ in $\PSm \cap \LConv(L)$, and any $\varphi \in C^0(L)$, we have 
  \[
 \int_K \varphi \dm \dmb u_1 \wedge \dots \wedge \dm \dmb u_d 
\;\leq\; \ssub{C}!_{K,L}\, \|\varphi \|_{C^0(L)}\, 
\|u_1\|_{C^0(L)} \dots \|u_d\|_{C^0(L)}.
\]
\smallskip

\item\label{CLN2} Let $g \in C_{c}^{^{\,\infty}}(K)$. There exists a positive constant $\ssub{C}!_{g,K,L}$ depending only on $g$, $K$, and $L$, such that for any $M >0$ and for any $u_1, \dots, u_d, u'_1, \dots, u'_d \in \PSm \cap \LConv(L)$ satisfying 
\[ \|u_i \|_{C^0(L)}\leq M \quad\text{and}\quad \|u'_i \|_{C^0(L)} \leq M, \qquad \text{for each } 1 \le i \le d,
\]  
we have
\[ \left|\,\int_K g \dm \dmb u_1 \wedge \dots \wedge \dm \dmb u_d-\int_K g \dm \dmb u'_1 \wedge \dots \wedge \dm \dmb u'_d\,\right| \le C_{g, K,L}\, M^{d-1} \sum_{i=1}^{d} \|u_i-u'_i\|_{C^0(L)}.
 \]
\end{enumerate}
\end{lemma}
\begin{proof}

\ref{CLN1} The idea of the proof follows~\cite[\S III.\,3]{Dem}. For each  $0 \le k \le d$, we consider the following statement:

\smallskip

\noindent \textbf{Statement $\mathrm{S}_k$.} Let $L, K $ be compact subsets of $U$ such that $K \subset \interior(L)$, and $u'_{k+1}, \dots, u'_{d} \in \PSm \cap \LConv(L)$. Then, there exists a positive constant $\ssub{C}!_{K, L}(u'_{k+1}, \dots, u'_{d})$ depending only on $K, L$ and $u'_{k+1}, \dots, u'_{d}$, 
such that for each $u_1, \dots, u_k \in \PSm \cap \LConv(L)$, we have 
\[ 
\int_K \varphi \dm \dmb u_1 \wedge \dots \wedge \dm \dmb u_k \wedge \dm \dmb u'_{k+1} \wedge \dots \wedge \dm \dmb u'_d 
\leq \ssub{C}!_{K, L}(u'_{k+1}, \dots, u'_{d})
\|\varphi \|_{C^0(L)} \|u_1\|_{C^0(L)} \dots \|u_k\|_{C^0(L)}
\] 
for each $\varphi\in C^0(L)$. 

Obviously, $\mathrm{S}_{d}$ implies \ref{CLN1}. We prove $\mathrm{S}_{k}$ by induction on $k$. When $k=0$, the statement is automatic. Now, assuming $S_{k-1}$, we show that $S_k$ holds.  
  
To simplify the notation, set $T=\dm \dmb u'_{k+1} \wedge \dots \wedge \dm \dmb u'_d$. Since the measure $\dm \dmb u_1 \wedge \dots \wedge \dm \dmb u_k \wedge T$ is nonnegative, it is enough to prove the statement $\mathrm{S}_k$ for $\varphi=1$.

 We choose a compact subset $L'$ such that $K \Subset \interior(L')$ and $L' \Subset \interior (L)$. Choose $\chi \in C^{^{\,\infty}}(U)$ such that $\chi\rest{K} \equiv 1$ and $\Supp(\chi) \subset \interior(L')$. Since $\chi \in C^{^{\,\infty}}(L')$, we may write $\chi=\chi_1-\chi_2$, where $\chi_1, \chi_2 \in \LConv \cap C^{^{\,\infty}}(L')$. 
Then, we have 
\bens
  &&\int_{K} \dm \dmb u_1 \wedge \dots \wedge \dm \dmb u_k \wedge T \\
  &\leq & \int_{L'} \chi\ \dm \dmb u_1 \wedge \dots \wedge \dm \dmb u_k \wedge T \text{    (by nonnegativity, Proposition \ref{prop:positive_degree})} \\
  &=& \int_{L'} u_k\ \dm \dmb u_1 \wedge \dots \wedge \dm \dmb u_{k-1} \wedge \dm \dmb \chi \wedge T \text{ (by integration-by-parts formula, Corollary \ref{compactly_supported_integration_by-parts-formula})} \\
  &=& \int_{L'} u_k\ \dm \dmb u_1 \wedge \dots \wedge \dm \dmb u_{k-1} \wedge \dm \dmb \chi_1 \wedge T - \int_{L'} u_k\ \dm \dmb u_1 \wedge \dots \wedge \dm \dmb \u_{k-1} \wedge \dm \dmb \chi_2 \wedge T \\
  & \le & \left(\ssub{C}!_{L', L}(\chi_1, u'_{k+1}, \dots, u'_{d})+ \ssub{C}!_{L', L}(\chi_2, u'_{k+1}, \dots, u'_{d})\right) \, \|u_{k}\|_{C^0(L)}  
  \|u_1\|_{C^0(L)} \dots \|u_{k-1}\|_{C^0(L)}.
\eens
Since the choice of $L'$, $\chi$ and $\chi_1, \chi_2$ only depends on $K$ and $L$, we infer the statement $\mathrm{S}_k$ by taking 
\[
\ssub{C}!_{K,L}(u'_{k+1}, \dots, u'_{d}) =\ssub{C}!_{L', L}(\chi_1, u'_{k+1}, \dots, u'_{d})+ \ssub{C}!_{L', L}(\chi_2, u'_{k+1}, \dots, u'_{d}).
\]
\medskip

\ref{CLN2}  We write $g=g_1-g_2$, where $g_1, g_2 \in \PSm \cap \LConv(L)$. Then, by applying integration-by-parts formula and part \ref{CLN1} of the lemma, we have 
\bens
&& \left|\int_K g \dm \dmb u_1 \wedge \dm \dmb u_2\wedge \dots \wedge \dm \dmb u_d-\int_K g \dm \dmb u'_1 \wedge \dm \dmb u_2\wedge \dots \wedge \dm \dmb u_d\right|  \\
& = & \left|\int_K (u_1-u'_1) \dm \dmb g_1 \wedge \dm \dmb u_2\wedge \dots \wedge \dm \dmb u_d - \int_K (u_1-u_1') \dm \dmb g_2 \wedge \dm \dmb u_2 \wedge \dots \wedge \dm \dmb u_d\right|  \\
&\le & 2\ssub{C}!_{K,L} \| g_1 \|_{C^0(L)} M^d + 2\ssub{C}!_{K,L} \| g_2 \|_{C^0(L)} M^{d-1}
\eens
Since the choice of $g_1$ and $g_2$ depends only on $g$, part \ref{CLN2} of the lemma follows by applying the above inequality repeatedly. 
\end{proof}

\begin{defi} \label{def:locally_convex_approximable} 
  We say that a locally convex function $u\in \LConv(U)$ is \emph{locally approximable} by locally convex piecewise linear functions if for each point $x \in U$, there exists an open neighborhood $V$ of $x$ contained in $U$, and a sequence $u_i \in \LConv \cap \PL(V)$, $i\in \mathbb{N}$, such that $u_i \rightrightarrows u$ on $V$. We denote by $\appLConv(U)$ the set of locally approximable locally convex functions on $U$. 
\end{defi}

\begin{remark}
We show in~\cite{APW2} that the equality $\LConv^{\mathrm{app}}(U)=\LConv(U)$ holds.
\end{remark}

\begin{prop} \label{prop:Local_Bedford--Taylor_theory}
There is a unique operator
\bens
\MA \colon  \underbrace{\LConv^{\mathrm{app}}(U)\times\dots \times  \LConv^{\mathrm{app}}(U)}_{d \textrm{ times}} &\longrightarrow& \Radonp(U)\\
(u_1, \dots, u_d) &\lms & \MA(u_1, \dots, u_d)
\eens
such that
\begin{enumerate}[label=$(\arabic*)$]
  \item\label{localMA-ps} If $u_1, \dots, u_d \in \PSm \cap \LConv (U)$, then $\MA(u_1, \dots, u_d) = \dm \dmb u_1 \wedge \dots \wedge \dm \dmb u_d$.
  \smallskip
 
  \item\label{localMA-multilin} $\MA$ is multilinear on $\LConv^{\mathrm{app}}(U)^d$. 

  \smallskip

  \item\label{localMA-continuity} If we equip $\LConv^{\mathrm{app}}(U)$ with the topology of uniform convergence, and $\Radonp(U)$ with the weak topology, then the operator $\MA$ is continuous.
\end{enumerate}
\end{prop}
\begin{proof}
  Fix $u_1, \ldots, u_d \in \LConv^{\mathrm{app}}(U)$ and $\varphi \in C_c^{^{\,\infty}}(U)$. 
  Let $K = \mathrm{supp}(\varphi)$, and choose a compact set $L$ with $K \Subset L \subset U$. 
  Take a finite cover $\{U_s\}_{s \in S}$ of $L$ such that each $u_i$ is uniformly approximable on $U_s$ by locally convex PL functions. Let $\{\chi_s\}_{s \in S}$ be a partition of unity subordinate to this cover. 
  For each $s \in S$ and $1 \le i \le d$, choose a sequence $\{u_i^k\}_{k \ge 1} \subset \PSm \cap \LConv(U_s)$ with $u_i^k \rightrightarrows u_i$. 
  By Lemma~\ref{lem:Chern-Levine-Nirenberg_inequalities}\,\ref{CLN2}, the sequence 
  \[
  \Bigl\{\int_K \chi_s \,\varphi\, \dm \dmb u_1^k \wedge \dots \wedge \dm\dmb u_d^k \Bigr\}_{k \ge 1}
  \]
  is Cauchy. This allows us to define
  \[
  \int_K \chi_s \,\varphi\, \MA(u_1, \ldots, u_d)
  \coloneqq \lim_{k \to \infty} \int_K \chi_s \varphi\, \dm \dmb u_1^k \wedge \dots \wedge \dm\dmb u_d^k.
  \]
  We then set
  \[
  \int_K \varphi\, \MA(u_1, \ldots, u_d)
  \coloneqq \sum_{s \in S} \int_K \chi_s \varphi\, \MA(u_1, \ldots, u_d).
  \]
  Lemma~\ref{lem:Chern-Levine-Nirenberg_inequalities}\,\ref{CLN2} ensures that $\MA(u_1, \ldots, u_d)(\varphi)$ is independent of the chosen approximating sequences \(\{u_i^k\}\). By Proposition \ref{prop:positive_degree}, $\MA(u_1, \dots, u_d)(\varphi) \ge 0$ provided that $\varphi\geq 0$. Since $C_{c}^{^{\,\infty}}(U)$ is dense in $C^{0}_{c}(U)$, $\MA(u_1, \dots, u_d) $ defines a nonnegative functional on $C^{0}_{c}(U)$. Slightly abusing of notation, we define $\MA(u_1, \dots, u_d)$ as the corresponding nonnegative Radon measure on $U$ given by Riesz representation theorem. 
    
  The uniqueness of the operator and the property~\ref{localMA-continuity} also comes from Lemma \ref{lem:Chern-Levine-Nirenberg_inequalities}\,\ref{CLN2}. Finally, the multilinearlity of $\MA$ comes from the multilinearity of the wedge products. Therefore, the proposition is proved. 
\end{proof}

\subsection{A global integration-by-parts formula for PL functions}
In this section, we fix semipositive simpicial forms  $\omega_1, \dots, \omega_d$ on $X$. For each $\varphi \in \PL(X)$, we set 
\[
\omega_{i,\varphi}\coloneqq \omega_i+\dm \dmb \varphi, \qquad i=1, \dots, d.
\]
Notice that for $\varphi_1, \dots, \varphi_d \in \PL(X)$, the section 
 $\omega_{1,\varphi_1} \wedge \dots \wedge \omega_{d,\varphi_d} \in \Omega^{d,d}(\xo)$ has compact support (see Section \ref{subsec:degree_map}). Therefore,  we can associate 
a Radon measure on $X$   to $\omega_{1,\varphi_1} \wedge \dots \wedge \omega_{d,\varphi_d}$ by integrations of compactly supported top-degree mixed differential forms on $X$.
\begin{defi} \label{def:MA_measure_PL_functions}
  Let $\varphi_i \in \PL(X)$. The \emph{mixed \MongeA measure for PL functions} $\MA_{\omega_1, \dots, \omega_d}(\varphi_1, \dots, \varphi_d)$ is the Radon measure on $X$ associated to $\omega_{1,\varphi_1} \wedge \dots \wedge \omega_{d,\varphi_d}$. 
  When no confusion arises, we also write $\omega_{1,\varphi_1} \wedge \dots \wedge \omega_{d,\varphi_d}$ for this measure on $X$. 
\end{defi}

\begin{remark}
  Note that for $\varphi_1, \dots, \varphi_d \in \PL(X)$, we have $\MA_{\omega_1, \cdots, \omega_d}(\varphi_1, \dots, \varphi_d)(\partial X)=0$. 
\end{remark}

The following is the main result of this section.

\begin{prop} \label{prop:PL_global_integration-by-parts_formula_and_Cauchy_Schwartz_inequalities}
  Suppose that $\varphi_i \in \PSH_{\omega_i}\cap \PL(X)$ for $i=1, \dots, d$, and set 
  \[
  T\coloneqq \omega_{1,\varphi_1} \wedge \dots \wedge \omega_{d-1,\varphi_{d-1}} \in \Omega^{n-1, n-1}(\xo).
  \] 
  Then, for any $f, g \in \PL(X)$, the following hold.
  \begin{enumerate}
    \item We have the integration-by-parts
    \[
    \int_X f\ \dm \dmb g \wedge T =\int_X g\ \dm \dmb f \wedge T.
    \]
    \item We have 
    \[
    \deg(\omega_{1,\varphi_1} \wedge \dots \wedge \omega_{d-1,\varphi_{d-1}} \wedge \omega_{d,\varphi_d})=\deg(\omega_1 \wedge \dots \wedge \omega_{d-1} \wedge \omega_d).
    \] 
    \item We have 
    \[
    \int_{X} f \dm\dmb f\wedge T \le 0, 
    \]
    and the following Cauchy--Schwartz inequality holds:
    \[ 
    \left| \int_X f\dm\dmb g \wedge T \right| \leq \left(\int_X -f \dm\dmb f\wedge T\right)^{\frac 12}\left(\int_X -g \dm\dmb g\wedge T\right)^{\frac 12}.
    \]
  \end{enumerate}
\end{prop}
\begin{proof}
  By Proposition \ref{prop:compatibility_integral_divisors}, we have 
  \[
  \int f\ \dm \dmb g \wedge T =\int_{Y} f\rest{Y}\ \dm \dmb (g\rest{Y})=\int_{Y_o} f\rest{Y_o}\ \dm \dmb (g\rest{Y_o}),
  \]
  where $Y_o \subset \xo$ is the tropical curve associated to the support of nonnegative Minkowski weight of dimension one
  \[
  \div(\omega_{\varphi_1}) \cdot \div(\omega_{\varphi_2})\cdot{\dots}\cdot  \div(\omega_{\varphi_{d-1}}) \in \MWp_1(\xo), 
  \]
  and $Y$ is the closure of $Y_o$ in $X$. Therefore, replacing $X$ with $Y$, 
   the proposition is  reduced to the case when $\dim X =1$. 

    We provide in  Lemma~\ref{lem:tropical_curve_differential_calculations} an explicit description of $\int_X f\dm\dmb g$ in the case $X$ is of dimension one.
 Using this lemma and the classical Cauchy---Schwarz inequality, we immediately obtain  the equality stated in (1) and the inequalities in (3).  It remains to prove the equality (2). Applying equality (1), we have
  \[ \deg(\dm\bar\dm\varphi_d \wedge T) = \deg(1 \cdot \dm\bar\dm\varphi_d \wedge T) = \deg(\varphi_d \, \dm\bar\dm 1 \wedge T) = 0. \]
  Hence, repeatedly applying this equality, we infer that
  \[ \deg(\omega_{\varphi_1} \wedge \dots \wedge \omega_{\varphi_{d-1}}  \wedge \omega_{\varphi_d}) = \deg(\omega_{\varphi_1} \wedge \dots \wedge \omega_{\varphi_{d-1}}  \wedge \omega_{d}) = \dots = \deg(\omega_1 \wedge \dots \wedge \omega_d). \qedhere \]
\end{proof}
 Suppose $X$ is a tropical variety of dimension one with positive weight function $\weight$. 
  Let $g\in \PL(X)$. Choose a polyhedral structure $\comp\Pi$ on $X$, with induced structure $\Pi$ on $\xo$ such that $g$ is facewise affine on $\Pi$.
  The compact faces $\Pi_\f$ consists of a finite set of vertices denoted $V$, and a finite set of edges $E$. We associate length $\weight(e)$ to the primitive vector of $\ssN_e$. Let $l_e$ be the length of the edge $e$ with respect to this normalization.
 
  For each $e \in E$, we write $e=uv$ if $u, v$ are two vertices of the edge $e$.
  \begin{lemma} \label{lem:tropical_curve_differential_calculations}
    Let $X$ be a compact tropical curve, $\comp\Pi$ a polyhedral structure on $X$ with induced polyhedral structure $\Pi$ on $\xo$. 
    Let $g \in \PL(X)$ such that $g$ is affine on each face of $\Pi$.  
    Let $G=(V,E)$ be the graph defined by $\Pi_\f$ endowed with the edge length function $l\colon E\to \R_{>0}$, $e\mapsto l_e$ described above.

 Then, for any $f\in C^0(X)$, we have 
  \[ 
  \int_{X} f \dm \dmb g = \sum_{\substack{e=uv \in E}} l_e^{-1} (f(u)-f(v))(g(v)-g(u)). 
  \] 
  \end{lemma}
  \begin{proof}
    Notice that since $g\in \PL(X)$, the slope of $g$ is $0$ on every noncompact edge in $\xo$. For any $v \in V$, we have
     \[
    \dm \dmb g=\sum_{v\in V} m_v \delta_v.
    \]  
   Proceeding similar to Section~\ref{sec:example_metric_graphs}, taking into account the weight function $\weight$ on edges,
    we find that the mass $m_v$ at the vertex $v$ is given by 
    \[
    m_v  = \sum_{e = vu \in E} l_e^{-1} (g(u)-g(v)).
    \] 
   Therefore, we obtain
    \begin{align*}
    \int_{X} &f \dm \dmb g = \sum_{v\in V} m_vf(v) \\
    &= \sum_{v \in V} f(v) \sum_{\substack{e =vu \in E}} l_e^{-1} (g(u)-g(v)) = \sum_{\substack{e =uv\in E}} l_e^{-1} \bigl( f(u)(g(v)-g(u))+f(v)(g(u)-g(v))\bigr) \\
    &= \sum_{\substack{e = uv \in E}} l_e^{-1} (f(u)-f(v))(g(v)-g(u)),
  \end{align*} 
   as required.   \qedhere
  \end{proof}
\subsection{Global Bedford--Taylor Theory on embedded tropical varieties}
\label{sec:global-Bedford--Taylor}

In this section, we assume that the tropical variety $X$ is embedded in a projective tropical toric variety. 
Namely, suppose $X$ is a tropical subvariety of $\TP_{\Xi}$ for a projective fan $\Xi$ supported on $E\simeq \R^n$. 
 
Let $g$ be a strictly convex conewise linear function on $\Xi$ (see Section~\ref{subsubsec:projective_tropical_variety-p1}).
 We set $\theta'=\dm \dmb g$, and $\theta=\theta'\rest{X} = \dm\dmb g\rest{\xo}$ its restriction to $X$. In the rest of this section, we fix 
 the semipositive simplicial form $\theta$ on $X$.
 
 We have the following property. 

\begin{lemma} \label{lem:dpsh_span_PL_function_projective_tropical_varieties}
   For any $f \in \PL(X)$, there exist $C>0$ and $\psi_1, \psi_2 \in \PSH_{\theta} \cap \PL(X)$ such that $f=C(\psi_1-\psi_2)$.
\end{lemma}
\begin{proof}
  Since any $f \in \PL(X)$ can be extended to $\tilde{f} \in \PL(\BT \BP_{\Xi})$, it is enough to prove the lemma for $(\BT \BP_{\Xi}, \theta')$. 
  Let $\comp\Pi$ be a polyhedral structure on $\BT \BP_{\Sigma}$ such that $f$ is piecewise affine on $\comp\Pi$. 
  There exists a refinement $\comp\Pi'$ of $\comp\Pi$ with $\rec(\Pi')=\rec(\Pi)$, and a strictly convex piecewise affine function $\widetilde{g}$ on $\Pi'$ such that $|\widetilde{g}-g|=O(1)$. Here $\Pi'$ and $\Pi$ denote the induced polyhedral structures on $E$ from $\comp\Pi'$ and $\Pi$, respectively.
  Hence, there exists $C \gg 0$ such that $C \widetilde{g}+f$ is convex on $\Pi'$. Therefore,  $\psi_2 \coloneqq \widetilde{g}-g$ and $\psi_1 \coloneqq \frac{1}{C}f +\psi_2$ satisfy the statement in the lemma.  
\end{proof}
We introduce the following definition. 
\begin{defi} \label{def:omega-psh_approximable}
  Let $\omega$ be a semipostive simplicial form on $X$.  
  We say that $\varphi \in \appCPSH_{\omega}(X)$ if there exists a decreasing sequence of positive reals $\{\epsilon_k\}_{k \ge 1}$ with $\epsilon_k \to 0$, and a sequence $\{\varphi_k\}_{k \ge 1}$ with $\varphi_k \in \PSH_{\omega+\epsilon_k \theta} \cap \PL(X)$ for all $k$,  such that $\varphi_k \rightrightarrows \varphi$ as $k\to \infty$. 
\end{defi}

\begin{remark}\label{rem:appCPSH} It follows from tropical analogue of Demailly's regularity theorem proved in~\cite{APW2} that $\appCPSH_{\omega}(X)$ is the set of finite-valued continuous $\omega$-psh functions on $X$.
\end{remark}

\begin{thm} \label{thm:projective_Bedford--Taylor_theory}
  For each tuple $(\omega_1, \dots, \omega_d) \in (\CK_{\PL}^{\ge 0}(X))^d $, there exists a unique operator  
  \begin{align*}
  \MA_{\omega_1, \dots, \omega_d} \colon \appCPSH_{\omega_1}(X) \times \dots \times \appCPSH_{\omega_d}(X)  &\longrightarrow \Radonp(X)\\
  (\varphi_1, \dots, \varphi_d) &\lms \MA_{\omega_1, \dots, \omega_d} (\varphi_1, \dots, \varphi_d)
  \end{align*}
  which extends the \MongeA operator on $\PSH_{\omega_1} \cap \PL(X) \times \cdots \times \PSH_{\omega_d} \cap \PL(X)$ in Definition \ref{def:MA_measure_PL_functions}, and satisfies the following properties:
\begin{enumerate}
  \item Let $\{\epsilon^k_i\}_{k \ge 1}$, $i=1, \dots, d$, be $d$ sequences of positive reals such that $\epsilon_i^k \to 0$ as $k\to\infty$, and let  $\theta_i^k\coloneqq \omega_i+\epsilon^k_i \theta$.
  For each , $i=1, \dots, d$, let $\{\varphi_i^k\}_{k \ge 0} \subset C^0(X)$ be a sequence consisting of functions $\varphi_i^k \in \appCPSH_{\theta_i^k}(X)$ with $\varphi_i^k \rightrightarrows \varphi_i$ as $k\to \infty$.
   Then, we have 
   \[ 
   \MA_{\theta_1^k, \dots, \theta_d^k}(\varphi_1^k, \dots, \varphi_d^k) \rightharpoonup \MA_{\omega_1, \dots, \omega_d}(\varphi_1, \dots, \varphi_d),  \quad  \text{as } k \to +\infty.
   \]   
  In particular, the operator $\MA_{\omega_1, \dots, \omega_d}$ is continuous.
  \item Suppose that $(U, \phi\colon U \to V)$ is a tropical chart of $\xo$ such that for any $1 \le i \le d$, we have $\omega_i=\dm \dmb h_i$ for some $h_i \in \LConv \cap \PL(U)$ on $U$. If $\varphi_1\rest{U}, \dots, \varphi_d\rest{U} \in \PSm \cap \LConv(U)$, then 
  \[
  \MA_{\omega_1, \dots, \omega_d} (\varphi_1, \dots, \varphi_d)\rest{U} = \dm \dmb (h_1+\varphi_1) \wedge \dots  \wedge \dm \dmb (h_d+\varphi_d).
   \]
  \item $\MA_{\omega_1, \dots, \omega_d}$ is multilinear. 
\end{enumerate}
\end{thm}
We need the following global version of Lemma~\ref{lem:Chern-Levine-Nirenberg_inequalities}

\begin{lemma} [Global Chern-Levine-Nirenburg inequality] \label{lem:global_Chern-Levine-Nirenberg inequality}
    Let $\theta_i=\omega_i+\epsilon_i \theta$ and $\theta_i'=\omega_i+\epsilon_i' \theta$ for some $\epsilon_i, \epsilon_i'>0$, $i=1, \dots, d$. 
    Let $\varphi_i \in \PSH_{\theta_i} \cap \PL(X)$,  $\varphi'_i \in \PSH_{\theta'_i} \cap \PL(X)$ and $f \in \PL(X)$. 
    Set $\theta_{i,\varphi_i}\coloneqq \theta_i+\dm \dmb \varphi_i$ and $\theta'_{i,\varphi'_i}\coloneqq \theta'_i+\dm \dmb \varphi'_i$. 
    Then, there exist constants $M_1, M_2>0$ depending only on $X, \theta,  \omega_1, \dots, \omega_d, f$, such that 
    \[ 
    \left| \int_X (f\ \theta_{1,\varphi_1} \wedge \dots \wedge \theta_{d,\varphi_d} - f\ \theta'_{1,\varphi'_1} \wedge \dots \wedge \theta'_{d,\varphi'_d}) \right| \le M_1 \sum_{i=1}^{d}  \| \varphi_i-\varphi'_i \|_{C^{0}(X)} + M_2\,  \sup\{\epsilon_i, \epsilon'_i\}_{1 \le i \le d}.
    \]
  \end{lemma}
  \begin{proof}
    The proof is standard (see e.g. \cite[Lem.\,7.4]{BJ22}). For convenience, we include a proof. 

    For each $1 \le i \le d$, let $\delta_i=\max\{\epsilon_i, \epsilon'_i\}$, and set $\tilde{\theta}_{i} \coloneqq \omega_i+\delta_i \theta$. 
    Then, $\varphi_i, \varphi_i' \in \PSH_{\tilde{\theta}_{i}} \cap \PL(X)$.  
     Furthermore,  setting $\tilde{\theta}_{i,\varphi_i}\coloneqq \tilde{\theta}_{i}+\dm \dmb \varphi_i$, we have 
     \[ 
     \left| \int_X \left(f\ \theta_{1,\varphi_1} \wedge \dots \wedge \theta_{d,\varphi_d} - f\ \tilde{\theta}_{1,\varphi_i} \wedge \dots \wedge \tilde{\theta}_{d,\varphi_i}\right)   \right| \le M_2 \, \max\{\delta_i\}_{1 \le i \le d}\,, \, \text{where}
     \] 
    \[
    M_2\coloneqq 2^d \, \max \left\{\deg(\omega_{i_1} \wedge \dots \wedge \omega_{i_k} \wedge \theta \wedge \dots \wedge \theta) \ \st \ 1 \le i_1 < \dots < i_k \le d \right\}.
    \] 
    We have a similar inequality for $ \{\theta'_{i,\varphi'_i} \}_{1 \le i \le d}$ and $\{\tilde\theta_{i,\varphi_i'}\}_{1\leq i\leq d}$, with $\tilde\theta_{i,\varphi_i'} = \tilde\theta_i +\dm\dmb\varphi'_i$. 
    Hence, it suffices to prove the lemma assuming that  $\theta_i=\theta'_i=\tilde{\theta}_{i}$.
    
    We may assume further that  $\varphi_i=\varphi'_i$ for any $2 \le i \le d$. Write $T\coloneqq\theta_{2,\varphi_2} \wedge \dots \wedge \theta_{d,\varphi_d}$. By Lemma \ref{lem:dpsh_span_PL_function_projective_tropical_varieties}, we can write $f=C(\psi-\psi')$ for a positive constant  $C>0$ and $\psi, \psi' \in \PSH_{\epsilon_1 \theta} \cap \PL(X) \subset \PSH_{\theta_1} \cap \PL(X)$.  
    Therefore, we have
    \begin{align*}
     &\left|\int_X (f\ \theta_{1,\varphi_1} \wedge \theta_{2,\varphi_2} \wedge \dots \wedge \theta_{d,\varphi_d} - f\ \theta_{1,\varphi'_1} \wedge \theta_{2,\varphi_2} \wedge \dots \wedge \theta_{d,\varphi_d}) \right| \\
     &= \left| \int_X C  (\psi-\psi') \ \dm \dmb (\varphi_1-\varphi'_1) \wedge T \right| = \left| \int_X C (\varphi_1-\varphi'_1) \ \dm \dmb (\psi-\psi') \wedge T \right| \text{ (Proposition \ref{prop:PL_global_integration-by-parts_formula_and_Cauchy_Schwartz_inequalities}\,(1))} \\
    &=  \left| \int_X  C (\varphi_1-\varphi'_1) \ \theta_{1,\psi} \wedge T - \int_X C (\varphi_1-\varphi')\ \theta_{1,\psi'} \wedge T \right| \\
    & \le  2C \| \varphi_1-\varphi'_1 \|_{C^{0}(L)} \deg(\theta_1, \theta_2,\dots, \theta_d).
    \end{align*}
    Here, $\theta_{1,\psi_1} \coloneqq \theta_1 +\dm \dmb \psi$ and $\theta_{1,\psi'} \coloneqq \theta_1 +\dm \dmb \psi'$. In the last step, we use the positivity of $\theta_{1,\psi} \wedge T$ and $\theta_{1,\psi'} \wedge T$ (see Proposition \ref{prop:positive_degree}), and Proposition \ref{prop:PL_global_integration-by-parts_formula_and_Cauchy_Schwartz_inequalities}\,(2). Therefore, the lemma is proved.
  \end{proof}

\begin{proof} [Proof of Theorem \ref{thm:projective_Bedford--Taylor_theory}] \label{proof:Theorem_thm:projective_Bedford--Taylor_theory}
  For any tuple $(\omega_1, \dots, \omega_d) \in (\CK_{\PL}^{\ge 0}(X))^{n}$, and $\varphi_i \in \PSH_{\omega_i} \cap \PL(X)$, we define the Radon measure $\MA_{\omega_1, \dots, \omega_d}(\varphi_1, \dots, \varphi_d)$ as $\omega_{1,\varphi_1} \wedge \dots \wedge \omega_{d,\varphi_d}$. 

  Notation as in the statement of the theorem, let $(\varphi_1 , \dots, \varphi_d) \in \appCPSH_{\omega_1} \times \dots \times \appCPSH_{\omega_d}$. We choose sequences $\{ \varphi_i^k \}_{1\le k \le +\infty} \subset \PSH_{\omega_i} \cap \PL(X)$ such that $\varphi_i^k \rightrightarrows \varphi_i$ on $X$ for any $1 \le i \le d$. Lemma \ref{lem:global_Chern-Levine-Nirenberg inequality} implies that \[ \left\{ \int_{X} f\ \MA_{\theta_1^k, \dots, \theta_d^k}(\varphi_1^k, \dots, \varphi_d^k) \right\}_{k \ge 1}\] 
  is a Cauchy sequence for any $1 \le i \le d$. Therefore, we define \[ \int_X f\ \MA_{\omega_1, \dots, \omega_d}(\varphi_1, \dots, \varphi_d)=\lim_{k \to +\infty} \int_{X} f\ \MA_{\theta_1^k, \dots, \theta_d^k}(\varphi_1^k, \dots, \varphi_d^k) \]
  as in the proof of Proposition \ref{prop:Local_Bedford--Taylor_theory}.
  
  Riesz' representation theorem implies that $\MA_{\omega_1, \dots, \omega_d}(\varphi_1, \dots, \varphi_d)$ defines a nonnegative Radon measure. Lemma \ref{lem:global_Chern-Levine-Nirenberg inequality} further implies that the limit is independent of the choice of the approximating sequences $\{\varphi^k_i\}_{k \ge 1}$, $1\leq i\leq d$. This implies (1), and the uniqueness of the operator.

It is not hard to see that $\MA_{\omega_1, \dots, \omega_d}(\varphi_1, \dots, \varphi_d)$ is multilinear on $(\PSH_{\omega_1} \cap \PL(X)) \times \dots (\PSH_{\omega_d} \cap \PL(X))$, so the multilinearity on $\appCPSH_{\omega_1} \times \dots \times \appCPSH_{\omega_d}$ follows.  

It remains to show the property (2). Let $\{\varphi_i^k\}_{k \ge 1} \subset \PSH_{\theta_i^k} \cap \PL(X)$ be a  sequence with $\varphi_i^k \rightrightarrows \varphi_i$. By definition, $(g_i^k+\varphi_i^k)\rest{U} \in \LConv \cap \PL(U)$, and $\MA_{\theta_1^k, \dots, \theta_d^k}(\varphi_1^k, \dots, \varphi_d^k)\rest{U}=\dm \dmb (g_1^k+\varphi^k_1) \wedge \dots  \wedge \dm \dmb (g_d^k+\varphi^k_d)$, where $g_i^k\coloneqq h_i+\epsilon_i g$.  By Proposition \ref{prop:Local_Bedford--Taylor_theory}, we have $\dm \dmb (g_1^k+\varphi^k_1) \wedge \dots  \wedge \dm \dmb (g_d^k+\varphi^k_d) \rightharpoonup \dm \dmb (h_1+\varphi_1) \wedge \dots  \wedge \dm \dmb (h_d+\varphi_d)$ on $U$. 
On the other hand, $\MA_{\theta_1^k, \dots, \theta_d^k}(\varphi_1^k, \dots, \varphi_d^k) \rightharpoonup \MA_{\omega_1, \dots, \omega_d}(\varphi_1, \dots, \varphi_d)$. Hence, (2) follows. 
\end{proof}

The nonnegative Radon measure defined by the above theorem is called the \emph{mixed \MongeA measure} associated to the collection of pairs $\{(\omega_1, \varphi_1), \dots, (\omega_d, \varphi_d)\}$.  When $\omega_1 = \dots = \omega_d =\omega$, we abbreviate the mixed \MongeA measure as $\MAo(\varphi_1, \dots, \varphi_d)$. For $\varphi \in \appCPSH_{\omega}(X)$, the \MongeA measure associated to $\varphi$ is defined by 
\[
\MAo(\varphi)\coloneqq\MAo(\varphi, \dots, \varphi).
\]

In the rest of this section, we assume that  $\omega_1, \dots, \omega_{d-1}$ are semipositive simplicial forms on $X$, and $(\varphi_{1}, \dots, \varphi_{d-1}) \in \appCPSH_{\omega_1}(X) \times \dots \times \appCPSH_{\omega_{d-1}}(X)$. Let 
\[
T\coloneqq (\omega_1+\dm \dmb \varphi_1) \wedge \dots \wedge (\omega_{d-1}+\dm \dmb \varphi_{d-1}).
\]
\begin{defi} \label{def:dpsh_approximable}
  We say that $f \in \appdCPSH(X)$ if there exists $\omega \in \CK_{\PL}^{\ge 0}(X)$ and  $\psi_1, \psi_2 \in \appCPSH_{\omega}(X)$, such that $f=\psi_1-\psi_2$. We then set  
  \[
  \dm \dmb f \wedge T \coloneqq (\omega+\dm \dmb \psi_1) \wedge T- (\omega+\dm \dmb \psi_2) \wedge T. \qedhere
  \]
\end{defi}

\begin{cor} [Cauchy-Schwartz inequality] \label{cor:projective_Cauchy_Schwartz_inequality}
  For any $f,g \in \appdCPSH(X)$, we have
  \[
  \int_{X} f \dm\dmb f\wedge T \le 0, \quad \text{and}
  \]
  \[ 
  \left| \int_{X} f\dm\dmb g \wedge T \right| \leq \left(\int_{X} -f \dm\dmb f\wedge T\right)^{\frac 12}\left(\int_{X} -g \dm\dmb g\wedge T \right)^{\frac 12}.
  \]
\end{cor}
In preparation for the proof, note that for $f,g\in \appdCPSH(X)$, we can find $\omega \in \CK_{\PL}^{\ge 0}(X)$ such that we can write 
$f=\psi_1-\psi_2$ and $g=\psi_3-\psi_4$ with $\psi_1, \psi_2,\psi_3, \psi_4 \in \CPSH_{\omega}(X)$.
We choose approximating sequences $\{\psi_i^k\}_{ k \ge 1} $, $1\leq i\leq 4$, such that $\psi_i^k \in \PSH_{\omega+\epsilon_k \theta} \cap \PL(X)$ for some deceasing sequence of positive reals satisfying $\epsilon_k \to 0$ such that $\psi_i^k \rightrightarrows \psi_i$, for $1\leq i\leq 4$.  
  \begin{lemma} \label{lem:positive_product_convergence}
    For each $i\in\{1,2\}$ and each $j\in \{3,4\}$, we have 
    \[ 
    \lim_{k \to +\infty} \int_X \psi_i^k\ \dm \dmb \psi_j^k \wedge T = \int_X \psi_i \ \dm \dmb \psi_j \wedge T. \]
  \end{lemma}
  \begin{proof}
   Let $\theta_k\coloneqq \omega+\epsilon_k\theta$. It is enough to prove that 
   \[
   (1) \, \int_X \psi_i^k \  (\theta_k+\dm \dmb \psi_j^k) \wedge T \to \int_X \psi_i \  (\theta+\dm \dmb \psi_j) \wedge T\quad \text{and}  
   \quad (2)\, \int_X \psi_i^k\ \theta_k \wedge T \to \int_X \psi_i\ \theta \wedge T.
   \] 
    To simplify the notation, we set $\mu_k\coloneqq(\theta_k+\dm \dmb \psi_j^k) \wedge T$, and $\mu\coloneqq(\theta_{\epsilon}+\dm \dmb \psi_j) \wedge T$. 
 We have $\int_X \psi_i^k \mu_k=\int_X (\psi_i^k-\psi_i) \mu_k + \int_X \psi_i \mu_k $.
  
  Since $\mu_k \rightharpoonup \mu$, we get $\int_X \psi_i \mu_k \to  \int_X \psi_i \mu$. On the other hand, the $\mu_k$ and $\mu$ are all nonnegative measures satisfying 
  \[
  \mu_k(X), \mu(X) \le M\coloneqq \deg((\omega+\epsilon \theta) \wedge \omega_1 \wedge \dots \wedge \omega_{d-1}) \quad \text{for all }k,
  \] 
  where $\epsilon$ is a positive real satisfying $\epsilon \ge \epsilon_k$ for all $k \ge 1$. 
   Therefore, 
   \[
   \left|\int_X (\psi_i^k-\psi_i) \mu_k \right| \le M \| \psi_i^k-\psi_i \|_{C^{0}(X)} \to 0. 
   \]
   This implies $\int_X \psi_i^k \mu_k \to \int_X \psi_i \mu$, proving the convergence in (1).
The convergence $\int_X \psi_i^k\ \theta_k \wedge T \to \int_X \psi_i\ \theta \wedge T$ in (2) can be proved in a similar manner.  
\end{proof}
We can now proof the Cauchy--Schwartz inequality.
\begin{proof}[Proof of Corollary~\ref{cor:projective_Cauchy_Schwartz_inequality}]
  Notation as above, set $f_k=\psi_1^k-\psi_2^k$, and $g_k:=\psi_3^k-\psi_4^k$. Then, one has 
  \[
  \int f_k \dm\dmb f_k \wedge T= \int (\psi_1^k-\psi_2^k)(\dm\dmb \psi_1^k-\dm\dmb \psi_2^k)\wedge T \to \int(\psi_1-\psi_2)(\dm\dmb \psi_1-\dm\dmb \psi_2)\wedge T= \int f \dm\dmb f \wedge T \]
  Similarly, $\int f_k \dm\dmb g_k \wedge T \to \int f \dm\dmb g \wedge T$, and $\int g_k \dm\dmb g_k \wedge T \to \int g \dm\dmb g \wedge T$. Therefore, the two inequalities in the corollary follow 
  from Proposition \ref{prop:PL_global_integration-by-parts_formula_and_Cauchy_Schwartz_inequalities}\,(3).
\end{proof}
We state the following corollary of the results of this section.
\begin{cor} \label{cor:projective_integration-by-parts_formula_and_volume_omega_psh}
  \begin{enumerate}
    \item For each pair $\varphi, \psi \in \appdCPSH(X)$, we have
  \[\int_{X} \psi\ \dm \dmb \varphi \wedge T =\int_{X} \varphi\ \dm \dmb \psi \wedge T \]
   \item For each tuple $(\varphi_1, \dots, \varphi_d) \in \appCPSH_{\omega_1}(X) \times \dots \times \appCPSH_{\omega_{d}}(X)$, we have 
  \[
  \int_X \MA_{\omega_1, \dots, \omega_d}(\varphi_1, \dots, \varphi_d) = \deg(\omega_1 \wedge \dots \wedge \omega_d).
  \]
  \end{enumerate}
\end{cor}
\begin{proof}
  These are immediate consequences of Theorem \ref{thm:projective_Bedford--Taylor_theory}\,(1), Proposition \ref{prop:PL_global_integration-by-parts_formula_and_Cauchy_Schwartz_inequalities}\,(1)-(2), and Lemma \ref{lem:positive_product_convergence}.
\end{proof}

\subsection{\MongeA masses on the boundary} 
In this section, we prove the following theorem.
\begin{thm} \label{thm:projective_Monge-Ampere-measure-takes-no-mass-boundary}
  Let $X \subset \TP_\Xi$ be a projective tropical variety of dimension $d$, and $\partial X=X \setminus \xo$. For any semipostive simplicial forms $\omega_1, \dots, \omega_d$, and any $(\varphi_1, \dots, \varphi_d) \in \appCPSH_{\omega_1}(X) \times \dots \times \appCPSH_{\omega_d}(X)$, we have $\MA_{\omega_1, \dots, \omega_d}(\varphi_1, \dots, \varphi_d)(\partial X)=0$.
\end{thm}
\begin{proof} 
This proof follows closely the proof of \cite[Prop.\,3.7]{BFJ15}. Let $h$ be a strictly convex conewise linear function on $\Xi$. Adding an affine function, we may assume that $h(x)>0$ for any $x \in E \setminus \{0\}$, where $E\simeq \R^n$ is the ambient space where $\Xi$ lives. Let $\theta=\dm \dmb h \in \CK_{\PL}^{\ge 0}(X)$ as defined in Example \ref{example:simplicial_kahler_form_tropical_toric_variety}. Set $\psi\coloneqq -h$. For each $C >0 $, let $\psi_C\coloneqq \max \{\psi, -C\}$. Since $h$ is strictly convex, it is not hard to see that $\{\psi=-\infty\}=\partial X$, and $\psi_C \in \PSH_{\theta} \cap \PL(X)$.

Let $M_1 \coloneqq \max\limits_{i=1,\dots, d} \left\|\varphi_i\right\|_{C^0(X)}$, and 
\[
M_2 \coloneqq \max\left\{\deg(\omega'_1 \wedge \cdots \wedge \omega'_d) \ \st \ \omega'_1, \dots, \omega'_d \in \{\theta, \omega_1, \cdots, \omega_d \} \right\}.
\] 
For each $C >0$, we have
  \bens
  0 &\le& \int_X \psi_C\ \MA_{\omega_1, \dots, \omega_d}(\varphi_1, \dots, \varphi_d) \\   
  &=& \int_X \psi_C (\omega_{1} \wedge T) +\int_X \varphi_1 ((\theta + \dm\dmb \psi_C) \wedge T)-\int_X \varphi_1 (\theta \wedge T)  
  \le   \int_X \psi_C (\omega_{1} \wedge T) +  M_1M_2
  \eens
  where $T$ denote $(\omega_2+\dm \dmb \varphi_2) \wedge \dots \wedge (\omega_d+\dm \dmb \varphi_d)$. Iterating this argument yields
  \[
  0 \le \int_X \psi_C\ \MA_{\omega_1, \dots, \omega_d}(\varphi_1, \dots, \varphi_d) \le \int_X \psi_C (\omega_1 \wedge \omega_2 \wedge \cdots \wedge \omega_d) + nM_1 M_2, \quad \text{for all } C>0.
  \]
  We choose a polyhedral structure $\comp\Pi$ on $X$ with induced polyhedral structure $\Pi$ on $\xo$ 
  such that $\omega_{i}$ are all facewise linear on $\Pi$. Let $V$ denote the finite set of vertices of $\Pi$. 
  Since $\omega_1 \wedge \omega_2 \wedge \cdots \wedge \omega_d$ is supported on $\Pi_0$, for  $C$ large enough, we get
  \[
  \int_X \psi (\omega_1 \wedge \omega_2 \wedge \cdots \omega_d) = \int_{V}  \psi (\omega_1 \wedge \omega_2 \wedge \cdots \omega_d) 
  \]
  Therefore, monotone convergence theorem implies that 
  \[ 
  0 \le \int_X \psi \ \MA_{\omega_1, \dots, \omega_d}(\varphi_1, \dots, \varphi_d) \le \int_{X}  \psi (\omega_1 \wedge \omega_2 \wedge \cdots \omega_d) + nM_1 M_2 < +\infty
  \]
  Hence, $\MA_{\omega_1, \dots, \omega_d}(\varphi_1, \dots, \varphi_d)(\{\psi=-\infty\})=\MA_{\omega_1, \dots, \omega_d}(\varphi_1, \dots, \varphi_d)(\partial X)=0$.
\end{proof}

\subsection{Compatibility} We prove the following compatibility result.

\begin{prop} \label{prop:compatibility_Monge-Ampere_projections}
 Suppose that $U'$ is an open subset of a tropical variety $Y'$ of dimension $d$ embedded in $E'=\R^n$. Let $\pi\colon E' \to E\simeq \R^m$ be a projection of vector spaces defined by a map $\mathbb Z^n \to \mathbb Z^m$. 
 We endow $Y=\pi(Y')$ with the structure of a tropical variety, with $\weight_Y$ defined by Equation \ref{equation:definition_weight_projection}. Let $U =\pi(U')$. 
 Then, for any $\varphi_1, \dots , \varphi_d \in \appLConv(U)$, we have 
  \bes
  \pi_{*}(\MA( (\varphi_1 \circ \pi) , \dots , (\varphi_d \circ \pi)))= \MA( \varphi_1, \dots, \varphi_d).
  \ees
\end{prop}
\begin{proof}
  It is enough to prove the proposition for $\varphi_i \in \LConv \cap \PL(U)$. For any $x \in U$, there is a neighborhood $W$ of $x$ in $U$, 
  such that for any $1 \le i \le d$, 
  one has $\varphi_i=\psi_{i,1}|_{W}-\psi_{i,2}|_{W}$, 
  where $\psi_{i,1}, \psi_{i,2} \in \Conv \cap \PL (\co(W))$, and $\co(W)$ denotes the convex hull of $W$ in $E$. After possibly shrinking $W$, 
  there exists $\{ \psi_{i,j}^k\}_{1 \le k \le +\infty} \subset C{^{\,\infty}} \cap \Conv(\co(W))$ for any $1 \le i \le d$ and $1 \le j \le 2$, 
  such that $\psi_{i,j}^k \rightrightarrows \psi_{i,j}$.
  Therefore, by multilinearity and continuity of the \MongeA operator, it is enough to prove the proposition when $\varphi_i \in C^{^{\,\infty}}(W)$. In this case, we choose polyhedral structures $\Pi$ and $\Pi'$ on $U$ and $U'$ respectively, such that for any $\sigma' \in \Pi'$, $\pi(\sigma')=\sigma$ for some $\sigma \in \Pi$. For $\sigma' \in \Pi'$ and $\sigma \in \Pi$, we say that $\sigma' \in \pi^{-1}(\sigma)$ if there exists $y \in \interior(\sigma')$ such that $\pi(x) \in \interior(\sigma)$. When $\sigma \in \Pi_d$, the equation \ref{equation:definition_weight_projection} implies that $\sum_{\sigma' \in \pi^{-1}(\sigma)} \int_{\interior(\sigma')} \MA( (\varphi_1 \circ \pi) , \dots , (\varphi_d \circ \pi))= \int_{\interior(\sigma)}\MA( \varphi_1, \dots, \varphi_d)$. On the other hand, when $\sigma \in \Pi_{<d}$, since $\varphi_i$ and $\varphi_i \circ \pi$ are smooth, Proposition \ref{prop:integration-formula} implies that  $\int_{\interior(\sigma)}\MA( \varphi_1, \dots, \varphi_d)=0$ and $\sum_{\sigma' \in \pi^{-1}(\sigma) \cap \Pi'_{<d}} \int_{\interior(\sigma')} \MA( (\varphi_1 \circ \pi) , \dots , (\varphi_d \circ \pi))=0$;  $\sum_{\sigma' \in \pi^{-1}(\sigma) \cap \Pi'_d} \int_{\interior(\sigma')} \MA( (\varphi_1 \circ \pi) , \dots , (\varphi_d \circ \pi))=0$ because of the dimension reason. Therefore, the proposition is proved.  
\end{proof}


\section{Comparison theorem} \label{sec:comparison_theorem}

The main theorem of this section is Theorem~\ref{thm:comparison} which relates the tropical and non-Archimedean \MongeA measures.
In Sections~\ref{subsec:Berkovich_analytification}--\ref{subsec:MA_NA}, we briefly review the construction of non-Archimedean \MongeA measures. 

\subsection{Berkovich analytification and tropicalization} \label{subsec:Berkovich_analytification}
Let $\valfield$ be a discretely valued field with valuation $\nu!_\valfield\colon \valfield \to \Z\cup\{\infty\}$.
Denote by  $\valring$ its valuation ring, by $\maxideal$ the maximal ideal of $\valring$, 
and by $\kappa = R/\maxideal$ its residue field. Suppose that $\kappa$ is of characteristic zero. 
Let $\uniform$ be a uniformizer of $\valring$ with $\nu!_\valfield(\uniform)=1$.
We have $\nu!_{\valfield} (x)=n$ for $x \in \maxideal^n \setminus \maxideal^{n+1}$ for $n\in \Z_{\geq 0}$, 
and $\nu!_{\valfield} (x)=-\nu!_{\valfield} (x^{-1})$ for $x \in \valfield \setminus \valring$. 

Let $\varX$ be an irreducible smooth projective variety over $\valfield$ with function field $\valfield(\varX)$. A \emph{valuation on $\varX$} is a real-valued valuation
\[
v \colon \valfield(\varX) \to \R\cup\{\infty\} \quad \text{ with }v\rest{\valfield}=\nu!_{\valfield}.
\]
(That is, $v$ satisfies $v(ab)=v(a)+v(b)$, $v(a+b) \ge \min \{ v(a), v(b)\}$  for all $a,b\in \valfield(\varX)$.)
A \emph{semivaluation on $\varX$} is a valuation $v$ on some irreducible subvariety $\varY$ of $\varX$, in which case $\varY$ is called the support of $v$.  

The \emph{Berkovich analytification $\varX^{\an}$} of $\varX$ is a topological space with underlying set consisting of all semivaluations on $\varX$ endowed with the coarsest topology  that satisfies the following: 
for each closed irreducible subvariety $\varY \subset \varX$, we have 
\begin{itemize}
  \item the subset $\varX^\an \setminus \varY^{\an} \subset \varX^{\an}$ of semivaluations with support not included in $\varY$ is open;
  \item for each regular function $f$ on $\varX \setminus \varY$, the evaluation $\varX^{\an}\setminus \varY^{\an} \to \R\cup\{\infty\}$, $v \mapsto v(f)$, is continuous.
\end{itemize}
Denote by  $\varX^{\val}$ the subspace of $\varX^{\an}$ formed by valuations on $\varX$. We thus have $\varX^{\an}=\coprod\limits_{\varY \subset \varX} \varY^{\val}$, with $\varY$ ranging over closed irreducible subvarieties of $\varX$. 

Let $N\simeq \Z^n$ be a free abelian group of rank $n$, and let $\Sigma$ be a simplicial rational fan in $\ssN_{\R}\simeq \R^n$. 
Consider the toric variety $\P_\Sigma$, with big torus $\varT \subset \P_{\Sigma}$. Recall that $N$ is the cocharacter lattice of $\varT$, and the dual lattice $M \coloneqq \Hom(N, \Z)$ is the character lattice of $\varT$.  
Suppose that $\varX$ admits an embedding $\iota \colon \varX \to \P_{\Sigma}$, and set $\varX_o \coloneqq \varX \cap \varT$ with the embedding $\iota_o \colon \varX_o \to \varT$, the restriction of $\iota$ on $\varX_o$. 
The  \emph{tropicalization map} is defined by  
\bens
\Trop \colon (\varX_o)^{\an} &\longrightarrow& N_{\R} \\
v &\longmapsto& (f \mapsto v(f), \ f \in M)
\eens
It can be naturally extended to $\Trop \colon \varX^{\an} \to \TP_{\Sigma}$, see~\cite{Pay09}.

Denote by  $\Trop(\varX, \iota)$ the image of $\varX$ under the tropicalization map, and by $\Trop(\varX_o, \iota_o)$ the image of $\varX_o$. By the fundamental theorem of tropical geometry, 
$\Trop(\varX_o, \iota_o)$ is a polyhedral space in $N_{\R}$ of pure dimension $d=\dim(\varX)$ 
equipped with a canonical weight function $\weight$ on the set of regular points of $\Trop(\varX_o, \iota_o)$ (encoding geometric information on the embedding $\varX_o \hookrightarrow \varT$) that satisfies the balancing condition. 
By an abuse of notation, we still use $\Trop(\varX_o, \iota_o)$ to denote the corresponding tropical variety. The space $\Trop(\varX, \iota)$ is the closure of $\Trop(\varX_o, \iota_o)$ inside $\TP_{\Sigma}$. It is however not necessarily a tropical variety in the definition of this paper (because of possible singularities at infinity).

\subsection{Models and closed (semi-)positive (1,1)-forms} \label{subsec:models_and_NA_semipositive forms}
A \emph{model of $\varX$} is a flat and proper scheme $\fX$ over $\Spec(\valring)$ whose generic fiber is $\varX$. We denote by $\fX_s$ its special fiber. A \emph{vertical $\R$-Cartier divisor} on $\fX$ is a real Cartier divisor supported in the special fibre $\fX_s$.
Such divisors form a finite dimensional real vector space that we denote by $\mathrm{VCar}(\fX)_{\R}$.

Let $\varL$ be a line bundle on $\varX$.  A \emph{model of $\varL$} is a pair $(\fX, \fL)$ consisting of a model $\fX$ of $\varX$ and a real line bundle $\fL$ on $\fX$ whose restriction to $\varX$ (as generic fiber of $\fX$), denoted by $\fL_{\valfield}$, is isomorphic to $\varL$. 
When there is no risk of ambiguity, we simply say that  $\fL$ is a model of $\varL$. 

We say that  \emph{a model $\fX'$ dominates another model $\fX$} if there exists a proper birational morphism $\pi \colon \fX' \to \fX$ over $\mathrm{Spec}(\valring)$ such that $\pi\rest{\varX}=\mathrm{id}_{\varX}$. We say that a \emph{model $(\fX', \fL')$ of $\varL$ dominates another model $(\fX, \fL)$\,of $\varL$} if $\fX'$ dominates $\fX$, and we have $\pi^{*}\fL=\fL'$ for the corresponding map $\pi\colon \fX' \to \fX$. 
Two models $(\fX', \fL')$ and $(\fX'', \fL'')$ of $\varL$ are called \emph{equivalent} if there exists a model $(\fX, \fL)$ dominating both $(\fX', \fL')$ and $(\fX'', \fL'')$.

Let $\fX$ be a model of $\varX$, and let $\fL, \fL'$ be two real line bundles on $\fX$ (without necessary identical restriction to $\varX$). We say that they are \emph{numerically equivalent
 over $\valring$} provided that for each complete curve $\varC$ in $\varX$ and each complete curve $C$ supported in $\fX_s$,
  we have $\mathrm{deg}(\fL\rest{\varC})=\mathrm{deg}(\fL'\rest{\varC})$ and $\mathrm{deg}(\fL\rest{C})=\mathrm{deg}(\fL'\rest{C})$. In particular, $\fL\rest{\varX}$ is numerically equivalent to $\fL'\rest{\varX}$.
  We say that $\fL$ is \emph{relatively nef} if $\fL\rest{\varX}$ is nef on $\varX$, and for each complete curve $C$ supported in the specical fibre $\fX_s$, we have $\mathrm{deg}(\fL\rest{C}) \ge 0$. 
  Being relatively nef is a property of numerical equivalence class, and is stable under birational equivalence. We use  $N^1(\fX/\Spec(\valring))$ to denote the numerical equivalence classes of real line bundles $\fL$ on $\fX$, and write $\mathrm{Nef}(\fX/\Spec(\valring))$ for the nef classes. 
  Following~\cite{BFJ15}, we define the space of \emph{closed semipositive $(1,1)$-forms} on $\varX^{\an}$  as   
\[
\calZ^{1,1}(\varX^{\an}) \coloneqq \varinjlim_{\fX} \mathrm{Nef}(\fX/\Spec(\valring)),
\]
with  $\fX$ ranging over all models of $\varX$. 

For a polarized variety $(\varX, \varL)$ over $\valfield$, we use $N^1(\fX/\Spec(\valring))_{\varL}$ (\resp $\mathrm{Nef}(\fX/\Spec(\valring))_{\varL}$) to denote the numerical equivalence classes of real line bundles (\resp of nef real line bundles)  $\fL$ on $\fX$ satisfying $\fL\rest{\varX}=\varL$, and we set
\[
\calZ^{1,1}(\varX^{\an}, \varL^{\an}) \coloneqq \varinjlim_{\fX} N^1(\fX/\Spec(\valring))_{\varL}.
\]

\subsection{PL functions on $\varX^{\an}$}  \label{subsec:NA_PL_functions}
Let $\fX$ be a model of $\varX$ over $\valring$. For each $v \in \varX^{\an}$, the \emph{center of $v$} denoted by $c(v)$ is the unique point $\xi \in \fX_s$ satisfying $v(f) \ge 0$ for any $f \in \CO_{\fX, \xi}$ with $v(f)>0$ provided that $f \in \fm_{\fX, \xi}$ (maximal ideal of the local ring $\CO_{\fX, \xi}$ of the structure sheaf $\CO_{\fX}$ at $\xi$). The valuative criterion of properness guarantees the existence and uniqueness of $c(v)$. 

For a real vertical Cartier divisor $D \in \mathrm{VCar}(\fX)_{\R}$, we define $v(D)$ as follows. Choose a local equation $f=0$ defining $D$ around $c(v)$, with $f \in \valfield(\varX)$. Then, $v(D)\coloneqq v(f)$. 
If another element $f' \in \valfield(\varX)$ also defines $D$ locally around $c(v)$, then $f'/f \in \CO_{\fX, c(v)}$ is a unit. Consequently, $v(f')=v(f)$, so the definition of $v(D)$ does not depend on the choice of the defining function. This yields a continuous function 
\[
\varphi_D \colon \varX^{\an} \to \R, \qquad \varphi_D(v) \coloneqq v(D).
\] 
Note that if  $\fX'$ is a model dominating $\fX$ with the morphism 
$\pi \colon \fX' \to \fX$, then $\varphi_D=\varphi_{\pi^{*}D}$ for $D \in \mathrm{VCar}(\fX)_{\R}$.  

We define the space of PL functions on $\varX^{\an}$  denoted by $\PL(\varX^{\an})$  as  the real vector space generated by $\varphi_D$, with $D\in \varinjlim_{\fX} \mathrm{VCar}(\fX)_{\R}$.

\begin{prop} [Theorem 2.7 in \cite{BJ22}] \label{prop:BJ_correspondence_PL_functions_and_models} 
  The map $D \mapsto \varphi_D$ induces an isomorphism of real vector spaces 
  \[
  \varinjlim_{\fX} \mathrm{VCar}(\fX)_{\R}  \xrightarrow{\cong}   \PL(\varX^{\an}).
  \] 
\end{prop}

\begin{remark}
 The definition we give above uses models. There is an alternatvie definition in~\cite[Def.\,2.8]{GM19}. Theorem 1.1 in \emph{loc.cit.} shows that the two definitions are equivalent.  
\end{remark}

\subsection{Non-archimedean psh functions and \MongeA measures}\label{subsec:MA_NA}
Fix a relatively nef model $(\fX_0, \fL_0)$ of $(\varX, \varL)$. Let $\omega!_{\NA}$ be the corresponding closed semipositive  $(1,1)$-form.

\begin{defi}
  Let $\varphi =\varphi_D \in \PL(\varX^{\an})$ for $D \in \mathrm{VCar}(\fX)_{\R}$ for some model $\fX$ with $\pi\colon \fX\to \fX_0$ the dominating map to $\fX_0$. 
  We say that $\varphi$ is \emph{$\omega_{\NA}$-psh}  if $\fL_{D}\coloneqq \pi^*\fL_0 +\CO(D)$  is  relatively nef on $\fX$. We use $\PSH_{\omega, \NA} \cap \PL (\varX^{\an})$ to denote the set of all $\omega_{\NA}$-psh PL functions on $\varX^{\an}$. 
\end{defi}
 
 We have the following definition of $\omega_{\NA}$-psh functions on $\varX^{\an}$, adapted from \cite{BJ22}.

\begin{defi}
  A function $\varphi \colon \varX^{\an} \to  \R \cup \{-\infty\}$ is called \emph{$\omega!_{\NA}$-psh} if
  \begin{enumerate}
    \item $\varphi$ is upper semi-continuous.
    \item There exists a closed  semipositive $(1,1)$-form $\theta_{\NA} \in \CZ^{1,1}(\varX^{\an})$, a decreasing sequence of positive reals $\{\epsilon_i\}_{i \ge 1}$ converging to $0$, and a decreasing sequence of functions $\{\varphi_i\}_{i \ge 1}$ with $\varphi_i \in \PSH_{\omega+\epsilon_i \theta, \NA} \cap \PL(\varX^{\an})$ for all $i$ such that $\varphi_i$ converges pointwise to $\varphi$. \qedhere
  \end{enumerate}
\end{defi}

We use $\PSH_{\omega, \NA}(\varX^{\an})$ and $\CPSH_{\omega, \NA}(\varX^{\an})$ to denote the class of $\omega_{\NA}$-psh functions and the class of continuous $\omega_{\NA}$-psh functions respectively. 

Let $\varphi \in \PSH_{\omega, \NA}(\varX^{\an})$ and $\fL_{D}$ be the corresponding model on a model $\fX$ of $\varX$. Let $\pi^{\nu} \colon \fX^{\nu} \to \fX$ be the normalization map, and set $\fL_{D}^{\nu} \coloneqq (\pi^{\nu})^*(\fL_{D})$. 
Write the special fiber $(\fX^{\nu})_s=\div(\mathsf{t})=\sum_{j \in J} b_j E_j$ on $\fX^{\nu}$, where $\{E_j\}_{j \in J}$ the set of reduced irreducible components of $(\fX^{\nu})_s$. For $j \in J$, denote by $\zeta_j$ the generic point of $E_j$, and 
note that $\CO_{\fX^{\nu}, \zeta_j}$ is a DVR (by the normality of $\fX^
\nu$). This yields a divisorial point $v_{E_j} \in \varX^{\an}$ obtained by rescaling the valuation $\ord_{E_j} \coloneqq \valfield(X)^{\times} \to \R$ by $b_j^{-1}$ (to have the compatibility with $\nu!_\valfield$).  
The non-archimedean \MongeA measure $\MA_{\omega, \NA} (\varphi)$ associated to $\varphi$ 
is the Radon measure on $\varX^{\an}$ defined by
\[
\MA_{\omega, \NA} (\varphi) \coloneqq \sum_{j \in J} b_j ((\fL_{D}^{\nu})|_{E_j})^d \, \delta_{v_{E_j}}
\]
We have a similar Bedford--Taylor theory for non-archimedean psh functions. 
\begin{prop} [Non-archimedean Bedford--Taylor theory~{\cite[Thm.\,7.18]{BJ22}}] \label{thm:NA_Bedford_Taylor_theory_paper_1}
  There is a unique operator
\bens
\MA_{\omega, \NA} \colon  \CPSH_{\omega, \NA}(\varX^{\an}) &\longrightarrow& \Radonp(\varX^{\an})
\eens
such that
\begin{enumerate}[label=$(\arabic*)$]
  \item It extends the \MongeA measure associated to $\omega!_{\NA}$-psh PL functions.
  \item Equipping $\CPSH_{\omega, \NA}(\varX^{\an})$ with the topology of uniform convergence, and $\Radonp(\varX^{\an})$ with the weak topology, the operator $\MA_{\omega, \NA}$ is continuous.
\end{enumerate}
\end{prop}

\subsection{Toric varieties} \label{subsec:toric_varieties}
We recall some standard results in toric geometry, and refer to classical textbooks such as~\cite{Ful-toric} for missing details.
Let $K$ be a field ($\valfield$ or $\kappa$ in our case).
Let $N \cong \Z^n$ be a lattice and let $M$ be its dual, with associated real vector spaces $\ssN_{\R}$ and $\ssM_{\R}$. 
Recall from Section~\ref{subsubsec:canonical-compactifications} that 
for a strongly convex rational polyhedral cone $\sigma \subset N_\mathbb{R}$, we denote its dual cone by $\sigma^\vee = \{ u \in M_\mathbb{R} \mid \langle u, v \rangle \geq 0 \text{ for all } v \in \sigma \}$, and its orthogonal subspace $\sigma^{\perp} \coloneqq \{ u \in M_\mathbb{R} \mid \langle u, v \rangle = 0 \text{ for all } v \in \sigma \}$. 
Let $S_{\sigma} \coloneqq \sigma^\vee \cap M$ the semigroup of integer points, $M^{\sigma} \coloneqq \sigma^{\perp} \cap M$,  and set $S_{\sigma}^{+} \coloneqq S_{\sigma} \setminus M^{\sigma}$. To each such cone $\sigma$, we associate the affine scheme $U_\sigma = \Spec(K[S_{\sigma}])$. Note that $U_{\conezero}=\Spec(K[M]) = \varT$, is the algebraic torus of dimension $n$ over $K$.

Let $\Sigma$ be a rational fan in $N_\mathbb{R}$. The toric variety $\P_\Sigma$  is defined by taking the disjoint union of the affine schemes $U_\sigma$ for all $\sigma \in \Sigma$, and gluing $U_\sigma$ and $U_\tau$ along the open subscheme $U_{\sigma \cap \tau}$ for every pair of cones $\sigma, \tau \in \Sigma$.

The lattice $M$ is identified with the character lattice of $\varT$ and $N$ is identified with the cocharacter lattice of $\varT$. For $m \in M$, we use $\chi^m \in K[\varT]$ to denote the corresponding character. 
The torus $\varT$ acts naturally on $\P_\Sigma$. Under this action, $\P_\Sigma$ decomposes into a disjoint union of $\varT$-orbits (strata), which are in an inclusion-reversing bijection with the cones of $\Sigma$. 
Specifically, each cone $\sigma \in \Sigma$ corresponds to a locally closed $\varT$-orbit $\BO_\sigma$ of dimension $n - \dim(\sigma)$. This is the closed subscheme of $U_\sigma$ corresponding to the ideal $I_\sigma \subset K[S_{\sigma}]$ generated by all characters $\chi^m$ such that $m \in S_{\sigma}^{+}$.  
The coordinate ring of $\BO_\sigma$ is thus given by the quotient $k[S_{\sigma}]/I_\sigma \cong k[M^{\sigma}]$, which is precisely the coordinate ring of a torus of dimension $n - \dim(\sigma)$. 
The affine chart $U_\sigma$ is the union of the orbits $O_\tau$ for all faces $\tau \subset \sigma$. We use $\P^{\sigma}$ to denote the closed strata which equals to the closure of $\BO_\sigma$ in $\P_\Sigma$. Then, $\P^{\sigma} =\bigcup_{\gamma \supface \sigma} \BO_{\gamma}$, and $\P^{\sigma}$ is isomorphic to the toric variety corresponding to the star fan $\Sigma^{\sigma}$. 

For $m \in M$,  the order of vanishing along the divisor $\P^{\rho} \subset\P_\Sigma$, for a ray $\rho$ 
of $\Sigma$ is given by $\langle m, \e_{\rho}\rangle$, where $\e_{\rho}$ is the primitive vector of $\rho$.
 The zero locus $(\chi^m=0)$ is the union of closed strata $\P^{\rho}$ for those rays $\rho$ of $\Sigma$ with $\langle m,\e_{\rho} \rangle$ is positive. 
 It follows that $\P^{\sigma} \subset Z(\chi^m)$ iff $ m \in S_{\sigma }^{+}$.  

For each ray $\rho \in \Sigma$, there exists an element $m_{\rho} \in \sigma^{\vee} \cap M$ such that $\langle m_{\rho}, \e_{\rho} \rangle=1$. For any choice of such $m_{\rho}$, the element $\chi^{m_{\rho}} \in K[M]$ is a local equation of 
$\P^{\rho}$. Note that when $\sigma \in \Sigma$ is unimodular with rays $\rho_{1}, \dots, \rho_k$, $k=\dims{\sigma}$, 
we can choose $m_{\rho_i} \in M$ such that $\langle m_{\rho_i}, \e_{\rho_i} \rangle=1$, and $\langle m_{\rho_i}, \e_{\rho_j} \rangle=0$ for $j\neq i$.

  Let $\mathrm{CH}^\bul (\P_{\Sigma})$ be the Chow ring of the toric variety $\P_{\Sigma}$. We have the following result.
\begin{thm} \label{thm:comparison_chow_ring_tropical_algebraic_toric_varieties}
  If $\Sigma$ is unimodular, we have $\ssA^\bul (\Sigma)=\mathrm{CH}^\bul (\P_{\Sigma})$.
\end{thm}
\begin{proof}  \cite[Thm\,12.5.3]{CLS11}   gives a description of the Chow ring $\mathrm{CH}^\bul (\P_{\Sigma})$ by generators $\x_{\rho}$ associated to $\P^{\rho}$, for $\rho$ a ray of $\Sigma$, and relations. This is precisely the definition of $A^\bul(\Sigma)$.
\end{proof}

\subsection{Toric schemes over $\valring$} The reference for this sections is~\cite{KKMS}.
Notation as before,  $\valring$ is a discrete valuation ring with fraction field $\valfield$, residue field $\resfield$, and uniformizer $\mathsf{t} \in \valring$. 
We define the extended lattices $\sswtN \coloneqq N \oplus \Z$ and $\sswtM \coloneqq M \oplus \Z$, with associated real vector spaces $\sswtN_{\R} = \ssN_{\R}\oplus \R$ and $\sswtM_{\R} = \ssM_\R \oplus \R$. 

To each (strongly convex) rational polyhedron $\sigma \subset \ssN_\R$, we associate a (strongly convex) rational polyhedral cone $\widetilde{\sigma} \subset \ssN_\R$ 
by taking the closure in $\sswtN_\R$ of the cone generated by $\sigma \times \{1\}$. Consider its dual $\widetilde{\sigma}^\vee$, its orthogonal $\widetilde{\sigma}^{\perp}$, the semigroup $S_{\widetilde{\sigma}}= \widetilde{\sigma}^\vee \cap \sswtM$, the orthogonal lattice $\sswtM^{\widetilde{\sigma}}\subset \widetilde{\sigma}^{\perp}$, 
and $S_{\widetilde{\sigma}}^{+} = S_{\widetilde{\sigma}} \setminus \widetilde{M}^{\widetilde{\sigma}}$. Since $\sigma \times \{1\} \subset \widetilde{\sigma}$, the element $(0,1)$ belongs to $S_{\widetilde{\sigma}}$. 
To each such polyhedron $\sigma$, we associate the affine $\valring$-scheme 
\[
\widetilde{U}_\sigma = \Spec(\rquot{\valring[S_{\widetilde{\sigma}}]}{(\chi^{(0,1)} - \mathsf{t})}.
\] 

Let now $\Pi$ be a strongly convex rational polyhedral complex in $\ssN_\R$. 
The \emph{toric scheme $\P_\Pi$ over $\valring$} associated to $\Pi$ is defined by taking the disjoint union of the affine $\valring$-schemes $\widetilde U_\sigma$ for all $\sigma \in \Pi$, and gluing $\widetilde U_\sigma$ and $\widetilde U_\tau$ along the open $\valring$-subscheme $\widetilde U_{\sigma \cap \tau}$ for each pair of polyhedra $\sigma, \tau \in \Pi$ with nonempty intersection.

The algebraic torus $\varT_{\valring} = \Spec(\valring[M])$ over $\valring$ naturally acts  on $\P_\Pi$. The special fiber $\P_{\Pi, s} \coloneqq \P_\Pi \times_{\operatorname{Spec}(\valring)} \Spec(\resfield)$ decomposes into a disjoint union of $\varT_\resfield$-orbit strata, which are in an inclusion-reversing bijection with the polyhedra of $\Pi$. Specifically, each polyhedron $\sigma \in \Pi$ corresponds to a locally closed $\varT_\resfield$-orbit $\BO_\sigma$ of dimension $n - \dim(\sigma)$. The orbit $\BO_\sigma$ is the closed subscheme of the special fiber $\widetilde U_{\sigma, s} = \Spec(\rquot{\resfield[S_{\widetilde{\sigma}}]}{(\chi^{(0,1)})})$ of $\widetilde U_{\sigma}$ corresponding to the ideal $I_\sigma \subset \resfield[S_{\widetilde{\sigma}}]$ generated by all characters $\chi^{(m,l)}$ such that $(m,l) \in S_{\widehat{\sigma}}^{+}$. 
Since $(0,1) \in S_{\widetilde{\sigma}}^{+}$, this ideal contains $\chi^{(0,1)}$. The coordinate ring of $\BO_\sigma$ is thus given by the quotient $\rquot{\resfield[S_{\widetilde{\sigma}}]}{I_\sigma}\cong \resfield[\widetilde{M}^{\widetilde{\sigma}}]$, which is precisely the coordinate ring of a torus over $\resfield$ of dimension $n - \dim(\sigma)$. The affine chart $\widetilde U_{\sigma, s}$ is the union of the orbits $\BO_\tau$ for all faces $\tau \supface \sigma$. We use $\P^{\sigma}$ to denote the closed stratum given as the closure of $\BO_\sigma$ in $\P_{\Pi, s}$. Then, $\P^{\sigma} =\bigcup_{\tau \supface \sigma} \BO_{\tau}$, and is canonically isomorphic to the toric variety over the residue field $\resfield$ associated to the star fan $\Pi^\sigma$. 
The starta $\P^u$ for $u$ a vertex of $\Pi$ form the irreducible components of $\P_\Pi$.

Consider the collection $\Sigma \coloneqq \rec(\Pi) = \left\{ \rec(\sigma) \st \sigma \in \Pi \right\}$, consisting of recession cones of polyhedra in $\Pi$. Suppose that $\Sigma$ 
forms a rational fan in $N_\mathbb{R}$. Then, we have
\[
\widetilde{\Pi} = \left\{\widetilde{\sigma} \st  \sigma \in \Pi \right\} \cup \left\{ \tau \st \tau \in \Sigma \right\}.
\]

The generic fiber $\P_{\Pi, \eta} \coloneqq \P_\Pi \times_{\Spec(\valring)} \Spec(\valfield)$ is then canonically isomorphic to the toric variety $\P_\Sigma$ over $\valfield$. 
Indeed, the uniformizer $\mathsf{t}$ being invertible in $\valfield$, we get a natural identification of the generic fiber of each affine chart $\widetilde U_\sigma$ with the affine toric variety $U_{\rec(\sigma)}$ associated to the recession cone of $\sigma$. 

For a ray $\varrho \in \Sigma$, let $D_{\varrho}$ denote the corresponding boundary divisor in  the generic fiber $\P_\Sigma$, and denote by $\mathcal{D}_{\varrho}$ its closure in $\P_{\Pi}$.

\subsection{Compactifications}
We assume that $K$ is a field with trivial valuation, and $\varY$ is a variety of pure dimension $d$ over $K$ with an embedding map $\iota_o \colon \varY \to \varT$ into the $n$-dimensional torus $\varT=\varT_K$. Denote by $N_{\R}$ the cocharacter space of $\varT$.
\begin{prop} \label{prop:support_tropical_compactification} 
Let $\Sigma$ be a simplicial rational fan supported on $N_{\R}$.  Let $\overline{\varY}$ be the closure of $\varY$ in the toric variety $\P_\Sigma$. 
\begin{enumerate}
    \item[(1)] The variety $\overline{\varY}$ is complete if and only if $\Trop(\varY, \iota_o) \subseteq |\Sigma|$.
    \item[(2)] Suppose the equivalent conditions in (1) hold. Then $\Trop(\varY, \iota_o) = |\Sigma|$ if and only if $\overline{\varY} \cap \mathcal{O}_\sigma$ is nonempty and of pure dimension $d - \dim(\sigma)$ for all $\sigma \in \Sigma$.
\end{enumerate}
\end{prop}
\begin{proof}
  When $\varY$ is irreducible, this is proved in Proposition 6.4.7 in \cite{MS15}. In general, the proposition follows easily from the observation that $\Trop(\varY, \iota_o)=\bigcup_{1 \le i \le k} \Trop(\varY_i, \iota_o)$ for $\varY=\bigcup_{1 \le i \le k} \varY_i$.
\end{proof}

In the rest of this section, by a tropical compactification of $\varY$ we mean its closure $\overline{\varY}$ in a toric variety $\P_{\Sigma}$ with $\Trop(\varY, \iota_o) =|\Sigma|$. (This is weaker than tropical compactification in the sense of Tevelev~\cite{Tev07}.)

Then, we have the following result.

\begin{prop} [Theorem 6.7.7 in \cite{MS15}] \label{prop:weights_tropical_compactification}
  Let $\Sigma$ be a simplicial rational fan supported on $N_{\R}$. Suppose that $\overline{\varY}$ is a tropical compactification in a toric variety $\P_\Sigma$. Then, for any maximal dimensional cone $\sigma \in \Sigma$ the weight of $\sigma$ in $\Trop(\varY, \iota_o)$ is given by the intersection product $\weight(\sigma) = \overline{Y} \cdot \CO(\sigma)$ in $\P_{\Sigma}$.
  \end{prop}

We end this section with the following application of Propositions \ref{prop:support_tropical_compactification} and \ref{prop:weights_tropical_compactification}. Let $\Sigma$ be a unimodular fan supported on $N_{\R}$. For each ray $\varrho$ in $\Sigma$, let $D_\varrho$ be the corresponding 
boundary divisor in $\P_\Sigma$, defined over $K$. Let $h \colon \Sigma \to \R$ be a conewise linear function on $\Sigma$, and let $D_h \coloneqq \sum_{\varrho \in \Sigma_1} h(\e_\varrho)D_\varrho$
be the corresponding $\R$-divisor on $\P_\Sigma$. 
\begin{prop} \label{prop:nef-criterion_trivial_val} 
  If $h \in \LConv \cap \PL (\Sigma)$, then $D_h$ is nef in $\P_{\Sigma}$, \textit{i.e.} for any complete curve $C \subset \P_{\Sigma}$, the intersection number $C \cdot D_h \coloneqq \deg(\mathcal O(D_h)\rest{C}) \ge 0$. 
\end{prop}

\begin{proof}
  Let $C$ be a complete curve embedded in $\P_\Sigma$. First, assume that the intersection $C \cap \varT$ of $C$ with the big torus $\varT$ of $\P_\Sigma$ is nonempty. Let $\Gamma$ be the tropicalization of $C\cap \varT$ with weight function $w\colon \Gamma_1\to \Z$.  Since $C=\overline{C \cap \varT} \subset \P_{\Sigma}$ is complete, Proposition \ref{prop:support_tropical_compactification} implies that $\Gamma$ is included in the support of $\Sigma$. 
  
  Let $\Sigma'$ be a refinement of $\Sigma$ such that $\Gamma$ is a subfan of $\Sigma'$. Denote by $\pi \colon \P_{\Sigma'} \to \P_{\Sigma}$ the induced toric morphism. Denote by $D'_{h} \coloneqq \sum_{\varrho \in \Sigma'_1} h(\e_\varrho)D_\varrho$ the corresponding $\R$-divisor on $\P_{\Sigma'}$, and $C'$ the closure of  $C \cap \varT$ in $\P_{\Sigma'}$. Remark that $D'_h=\pi^* D_h$ and $C=\pi(C')$. Hence, by the projection formula, $C \cdot D_h=C' \cdot D'_h$. On the other hand,  $C'$ is a tropical compactification of $C \cap \varT$ inside $\P_{\Gamma} \subset \P_{\Sigma'}$. Thus, by Proposition \ref{prop:weights_tropical_compactification}\,(1), we have
\[
C \cdot D_h = C' \cdot D'_h = \sum_{\varrho\in \Sigma'_1} h(\e_\varrho)C' \cdot D'_\varrho = \sum_{\varrho\in \Gamma_1} h(\e_\varrho) \cdot w(\rho) \ge \sum_{\varrho\in \Gamma_1} l(\e_\varrho)w(\varrho) = 0
\]
where $l$ is a linear support function of $h$ at $0$, and the last equality follows from the balancing condition of the weight function $w$. This concludes the case when $C \cap \varT$ is nonempty. 

Now, suppose that $C \cap \varT$ is empty. Without loss of generality, we may assume that $C$ is irreducible. Then, there exists a smallest cone $\sigma \in \Sigma$ such that $C \subset \P^{\sigma}$. 
Let $h^{\sigma}$ be a conewise linear function on $\Sigma^{\sigma}$ induced by $h$, given by $h-\ell$ for a linear function $\ell$ that coincides with $h$ on $\sigma$. 
Then, $h^{\sigma}$ is locally convex, and $D_{h^{\sigma}} \coloneqq \sum_{\varrho \in \Sigma_1^{\sigma}} h^{\sigma}(\e_{\varrho}) D_{\varrho}$. By Theorem \ref{thm:comparison_chow_ring_tropical_algebraic_toric_varieties}, $D_h \cdot \P^{\sigma}=D_{h^{\sigma}} \in \mathrm{CH}^{\bul}(\P_{\Sigma})$.  Therefore, we have $C \cdot D_h = C \cdot D_{h^\sigma} \geq 0$, by the case treated above. This concludes the proposition. 
\end{proof}

\subsection{Tropical models} \label{sec:tropical-models}

Let $\Xi$ be a projective unimodular fan on $E=N_{\R}$, and $\P_{\Xi}$ be the corresponding  projective toric variety of dimension $n$ over $\valfield$. 
Let $\varX$ be a closed irreducible  subvariety of dimension $d$ in $\P_{\Xi}$ with the closed embedding $\iota \colon \varX \hookrightarrow \P_{\Xi}$, and nonempety open part $\varX_o =\varX \cap \varT$. 

 Consider the tropicalization map $\Trop\colon \varX^\an \to \TP_{\Xi}$, and let $X \coloneqq \Trop(\varX, \iota)$ and $\xo \coloneqq \Trop(\varX_o, \iota_o) \subseteq E$. Denote by $\weight$ the tropical weight function on $\xo$.
  Recall that, a priori, $X$ is not necessarily a compact tropical variety in the sense of this paper. However, in the remaining part of the section, we suppose that this is the case.  We moreover assume that there exists 
  a polyhedral structure $\comp\Pi$ on $X$, with induced polyhedral structure 
  $\Pi$ on $\xo$, such that the recession cone of $\Pi$ is a fan.   We fix such a polyhedral structure and denote $\Sigma \coloneqq \rec(\Pi)$.  In this case, $\Sigma$ is a subfan of $\Xi$.
(Then, $X$ is the compactification of $\xo$ obtained by taking the closure of $\xo$ in the tropical toric variety $\P_{\Sigma}$.) 

Given $\Pi$ as above, let $ \fX_\Pi$ be the scheme over $\valring$ obtained by taking the closure of $\varX_o$ in $\P_{\Pi}$. Since the generic fiber of $\P_{\Pi}$ is $\P_{\Sigma}$, the generic fiber of $\fX_{\Pi}$ is $\varX$. Denote by $(\fX_{\Pi})_s$ the special fiber of $\fX_{\Pi}$.  For each $\tau \in \Pi$, denote by $(\fX_{\Pi})_{s}^\tau \coloneqq (\fX_{\Pi})_s \cap \P^\tau$.  Notice that $(\fX_{\Pi})^{\tau}_s \hookrightarrow \P^{\tau}$ is the closure of the intersection $(\fX_{\Pi})^{\tau}_s \cap \varT^{\tau}$, where $\varT^{\tau}$ is the big torus in $\P^{\tau}$ (all defined over $\resfield$).

The following proposition is the toric scheme version of Propositions \ref{prop:support_tropical_compactification} and \ref{prop:weights_tropical_compactification}. The proof is similar, and omitted.
\begin{prop}  \label{prop:star_fan_tropical_model}
 Notation as above, $\fX_{\Pi}$ is proper over $\valring$. Moreover, for each $d$-dimensional face $\sigma$ in $\Pi$, $\weight(\sigma)=\fX_{\Pi} \cdot \P^{\sigma}$. Here, $\weight(\sigma)$ denotes the weight of $\sigma$ in $\Trop(\varX, \iota)$, and $\cdot$ denotes the intersection number in $\P_{\Pi}$. 
\end{prop}

Let $g$ be a strictly convex conewise  linear function on $\Xi$. By an above of the notation, 
we simply use $g$ instead of $g\rest{\xo}$. Note that $\omega \coloneqq \dm \dmb g$ defines a semipositive simplicial  $(1,1)$-form on $X$ (see Example \ref{example:simplicial_kahler_form_tropical_toric_variety}).  

The function $g$ gives rise to an ample real divisor $D_g$ on $\P_{\Xi}$ (explicitely, $D_g = \sum_{\varrho\in \Xi_1} g(\e_\varrho)\P^\varrho$).
  Let $\varphi \in \PL(X)$. Refining $\Pi$ if necessary without changing its recession fan and $\rec(\Pi)=\Sigma$, 
we may assume that $\varphi$ is facewise affine on $\Pi$ and $\widetilde{\Pi}$ is a unimodular fan in $\widetilde{N}_{\R}$. Then, $\varphi$ extends uniquely to a conewise linear function on $\widetilde{\Pi}$.  
For each vertex $\tau \in \Pi_0$, let $\e_{\widetilde\tau}$ 
denote the primitive vector of $\widetilde{\tau}$. Define the vertical $\R$-divisor $D_{\varphi, \Pi}$ on $\P_\Pi$ by
\[
D_{\varphi, \Pi} = \sum_{\tau \in  \Pi_0} \varphi(\e_{\widetilde{\tau}})\P^{\tau}.
\]
Consdier the boundary divisor $D_{\varrho}$ in $\P_{\Sigma}=(\P_{\Pi})_{\eta}$ corresponding to the ray $\varrho$, and its closure $\mathcal{D}_{\varrho}$ in $\P_{\Pi}$. Define in $\P_{\Pi}$ the $\R$-divisor 
\[
\mathcal{D}_g \coloneqq \sum_{\varrho \text{ ray of } \Sigma} g(\e_\varrho)\mathcal D_\varrho.
\]

We denote by $\varL \coloneqq \CO(D_g)\rest{\varX}$. Let $\fL \coloneqq \CO(\mathcal{D}_g)\rest{\fX_{\Pi}}$, and $\fL_{D_{\varphi, \Pi}} \coloneqq \fL+ \mathcal O(D_{\varphi, \Pi})\rest{\fX}$.  Then, $\fL\rest{\varX}=(\fL_{D_{\varphi, \Pi}})\rest{\varX}=\varL$. Thus, $(\fX_{\Pi}, \fL_{\varphi, \Pi})$ is a model of $(\varX, \varL)$, to which we refer as a \emph{tropical model} of $(\varX, \varL)$.

\begin{prop} \label{prop:nef-criterion-global}
  Assume that $\varphi \in \PSH_{\omega}\cap \PL(X)$. Then, $\fL_{D_{\varphi, \Pi}}$ is relatively nef on $\fX_{\Pi}$.
\end{prop}

\begin{proof}
Since $(\fL_{D_{\varphi, \Pi}})\rest{\varX}=\varL$ is ample, it is enough to show that $\fL_{\varphi, \Pi}\rest{\P^{\tau}}$ is nef for any vertex $\tau \in \Pi$. Set $h \coloneqq g+\varphi$. Let $h^{\tau}$ be the conewise linear function on the star fan $\Pi^{\tau}$ induced by $h$, and $D_{h^{\tau}}$ is the boundary divisor on $\P^{\tau}$ associated to $h^{\tau}$. Then, Theorem \ref{thm:comparison_chow_ring_tropical_algebraic_toric_varieties} implies that 
\[
(\mathcal{D}_g+D_{\varphi, \Pi}) \cdot (\P^{\tau})=D_{h^{\tau}} \in \mathrm{CH}^{\bullet} (\P^{\tau}).
\]
Since $h \in \LConv(\Pi)$, we have  $h^{\tau} \in \LConv(\Pi^{\tau})$. Hence, by Proposition \ref{prop:nef-criterion_trivial_val}, $D_{h^{\tau}}$ is nef in $\P^{\tau}$. This proves the proposition.
\end{proof}
Since $0 \in \PSH_{\omega} \cap \PL(X)$, $\fL$ is a relatively nef model of $\varL$. We use $\omega_{\NA}$ to denote the corresponding closed semipositive $(1,1)$-form on $\varX^{\an}$, see Section~\ref{subsec:models_and_NA_semipositive forms}. We have  the following.

\begin{prop} \label{prop:pl-trop} Notation as above, let $\varphi_{D_{\varphi, \Pi}} \in \PL(\varX^{\an})$ induced by the isomorphism in Proposition \ref{prop:BJ_correspondence_PL_functions_and_models}. Then, we have
  \[
  \varphi_{D_{\varphi, \Pi}}=\varphi \circ \Trop \in \PL(\varX^{\an}).
  \] 
\end{prop}

\begin{proof} Let $v$ be a point of $\varX^{\val} \subset \varX^{\an}$, 
  and let $\sigma \in \Pi$  such that $\Trop(v) \in \relint(\sigma$).  Then, for any $m \in S_{\widetilde{\sigma}}^{+}$, we have $v(\chi^m)=\langle m, \Trop(v) \rangle>0$.  Denote by $\xi \coloneqq c_{\fX}(v)$ the center of $v$. Let $\P^{\sigma'}$ be the smallest stratum in $(\P_{\Pi})_s$ such that $\xi \in  \P^{\sigma'} \cap \fX$, \textit{i.e.} $\xi \in \BO(\sigma')$.  

  We claim that $\sigma'=\sigma$. First, we show that $\xi \in \P^{\sigma} \cap \fX$. Suppose not, then $\sigma' \nsubseteq \sigma$, which implies that $S_{\widetilde{\sigma}}^{+} \nsubseteq S_{\widetilde{\sigma}'}^{+}$. Let $m \in S_{\widetilde{\sigma}}^{+} \setminus S_{\widetilde{\sigma}'}^{+}$.  
Then, the zero locus $(\chi^m=0) \cap \BO(\sigma')=\emptyset$. This implies that $(\chi^{-m}) \in \CO_{\fX, \xi}$. However, $v((\chi^{-m} ))<0$, which contradicts the condition that $v$ is nonnegative on $\CO_{\fX, \xi}$.  

 We now show the equality $\sigma'=\sigma$. 
 Suppose this is not the case. Then, $\widetilde{\sigma}$ is a proper face of $\widetilde{\sigma}'$. 
 This implies that the lattice $\widetilde{M}^{\widetilde{\sigma}'}$ is a proper sublattice of $\widetilde{M}^{\widetilde{\sigma}}$. 
 On the other hand, $\widetilde{\sigma}^{\perp} \cap (\widetilde{\sigma}')^{\vee}$ is a cone of full dimension in $\widetilde{\sigma}^{\perp}$.  Therefore, there exists a nonzero element $m \in S_{\widetilde{\sigma}'}^{+} \cap \widetilde{M}^{\widetilde{\sigma}}$. Then, $v(\chi^m)=\langle m, \Trop(v) \rangle=0$. However, $\chi^m \in \fm_{\fX, \xi}$, which contradicts with the condition that $v$ is positive on $\fm_{\fX, \xi}$.

Let $\{\rho_i\}_{i \in I} \subset \widetilde{N}$ be the set of rays  of $\widetilde{\sigma}$, and 
$\e_{\rho_i}$ be the primitive vector of $\rho_i$.  Since $\widetilde{\sigma}$ is 
unimodular, there exists $m_i \in \widetilde{M}$ such that $\langle m_i, \e_{\rho_i} \rangle=1$ and $\langle m_i, \e_{\rho_j} \rangle =0$ for $j \neq i$ in $I$. 
 Then, for each $i \in I$,  $\chi^{m_i}$ defines $\P^{\rho_i}$ around the generic point of $\P^{\sigma}$, and $v(\chi^{m_i})>0$.

Suppose that $I=I_1 \sqcup I_2$ such that we have $\rho_i = \widetilde{\tau}_i$ for $\tau_i\in \Pi_0$ for all $i\in I_1$, and $\rho_i \in \Sigma_1$ for all $i\in I_2$. 
Then, we have 
 \[
 D_{\varphi, \Pi}=\sum_{i \in I_1} \varphi(\e_{\widetilde{\tau}_i)}) \P^{\tau_i},
 \]  
 and therefore, $D_{\varphi, \Pi}$ coincides with the sum $\sum_{i \in I_1} \varphi(\e_{\widetilde{\tau}_i}) \div(\chi^{m_i})$ around $\xi$. 

View $\Trop(v)$ in $\xo \times \{1\} \subset \sswtN_\R$ and write it in the form $\Trop(v)=\sum_{i \in I} a_i \e_{\rho_i} \in \sigma\times\{1\} \subset \widetilde{\sigma}$. 
Note that  $\varphi$ is affine on $\widetilde{\sigma}$, 
and $\varphi(\e_{\varrho_i})=0$ for any $i \in I_2$, since $\varphi\in \PL(X)$. 
Thus, $\varphi(\Trop(v))=\sum_{i \in I_1} a_i \varphi(\e_{\widetilde{\tau}_i})$. On the other hand, $v(\chi^{m_i})=\langle m_i, \Trop(v) \rangle=a_i$ for any $i \in I$.  This implies that 
\[
\varphi_{D_{\varphi, \Pi}}(v)=v(D_{\varphi, \Pi})= \sum_{i \in I_1} \varphi(\e_{\widetilde{\tau}_i}) v(\chi^{m_i})=\varphi(\Trop(v)),
\]
as required.
\end{proof}

\subsection{Comparison theorem}

Notation as in the previous section. The main theorem of this section is the following.

\begin{thm}\label{thm:comparison} Let $\varphi \in \appCPSH_{\omega}(X)$. Then, $\varphi\circ\Trop\in \CPSH_{\omega, \NA}(\varX^{\an})$, and we have 
  \[
  \Trop_*(\MA_{\omega, \NA}(\varphi\circ\Trop)) = \MA_{\omega, \trop}(\varphi).
  \] 
\end{thm}
\begin{proof}
By Theorem \ref{thm:projective_Bedford--Taylor_theory} and Theorem \ref{thm:NA_Bedford_Taylor_theory_paper_1}, it is enough to prove the theorem in the case when $\varphi \in \PSH_{\omega} \cap \PL(X)$.
Refininig $\Pi$ if necessary without changing its recession fan $\rec(\Pi)=\Sigma$, we can suppose that $\varphi$ is facewise affine on $\Pi$, and $\widetilde{\Pi}$ is a  unimodular rational fan in $\widetilde{N}$.   Let $\fX_{\Pi}$ be the tropical model of $\varX$ associated to $\Pi$, and $\fL_{D_{\varphi, \Pi}}$ be the corresponding model of $\varL$. By Proposition \ref{prop:pl-trop}, we have $\varphi \circ \Trop=\varphi_{D_{\varphi, \Pi}}$, and $\fL_{D_{\varphi, \Pi}}$ is relatively nef by Proposition \ref{prop:nef-criterion-global}. 
This implies that $\varphi \circ \Trop \in \PSH_{\omega, \NA} \cap \PL(\varX^{\an})$, proving the first part of the theorem.

We now prove the compatibility of the two \MongeA measures. Let $\{E_j\}_{j \in J}$ be the set of irreducible components of $\fX_{\Pi,s}$. For each vertex $\tau \in \Pi_0$, let $J_{\tau}$ be the subset of all $j \in J$ with $E_j \subset \P^{\tau}$. 
Let $E_{\tau} \coloneqq \bigcup_{j \in J_\tau} E_j$, and $E_{\tau}^{\circ} =E_{\tau} \cap \varT^{\tau}$.  For each $\sigma \in \Pi$, $\fX_{\Pi,s} \cap \P^{\sigma}$ is of pure dimension  $d+1-\dim\widetilde{\sigma}$ 
(Proposition \ref{prop:star_fan_tropical_model}). This implies that  $E_j \nsubseteq \P^{\sigma}$ for any $\sigma$ with $\dim \P^{\sigma} \le n-1$. Thus, we have $\fX_s=\cup_{\tau \in \Pi_0} E_{\tau}$, and for each $j \in J_{\tau}$, $E_j \cap E_{\tau}^{\circ}$ is nonempty. 

Let $\pi^{\nu} \colon \fX_\Pi^{\nu} \to \fX_\Pi$ be the normalization map. Let $\{\widetilde{E}_i\}_{i \in I}$ denote the set of irreducible components of $\fX^{\nu}_{\Pi,s}$. For each vertex $\tau \in \Pi_0$, let $I_{\tau}$ be the subset of all $i \in I$ with $\pi^{\nu}(\widetilde{E}_i) \subset E_{\tau}$ and $\dim \pi^{\nu}(\widetilde{E}_i)=d$. In this case, $\pi^{\nu}(\widetilde{E}_i)=E_j$ for some $j \in J_{\tau}$. 

We claim that  $\Trop(v_{\widetilde{E}_i})=\tau$ for any $i \in I_{\tau}$. Let $\{m_1, \cdots, m_{n+1}\}$ be a basis of $\widetilde{M}$ such that $\{m_1, \cdots, m_n\}$ is a basis of $\widetilde{M}^{\widetilde{\tau}}$, 
and $m_{n+1} \in S_{\widetilde{\tau}}^{+}$. 
For each $1 \le k \le n$, the zero locus $(\chi^{m_{k}}=0) \cap E_{\tau}^{\circ}= \emptyset$. Also, note that $\widetilde{E}_i \cap (\pi^{\nu})^{-1}(E_{\tau}^{\circ})$ is a Zariski open dense subset in $ \widetilde{E}_i$.  
Therefore, denoting by $\widetilde{\xi}_i$ the generic point of $\widetilde{E}_i$, we have 
$\chi^{m_{k}} \in \CO_{\fX_\Pi^{\nu}, \widetilde{\xi}_i} \setminus \fm_{\fX_\Pi^{\nu}, \widetilde{\xi}_i}$, hence $v_{\widetilde{E}_i}(\chi^{m_{k}})=0$. 
On the other hand, $\chi^{m_{n+1}}\rest{E_{\tau}}=0$.  This implies that $\chi^{m_{n+1}} \in \fm_{\fX_\Pi^{\nu}, \widetilde{\xi}_i}$, and hence $v_{\widetilde E_i}(\chi^{m_{n+1}})>0$.  
Therefore, the claim is proved.

Suppose that $\fX_{\Pi,s} =\div(\mathsf{t})=\sum_{j \in J} b_j E_j$, and  $\fX^{\nu}_{\Pi,s}=\div(\mathsf{t})=\sum_{i \in I} \widetilde{b}_i \widetilde{E}_i$. Let $\tau \in \Pi_0$. 
Then, the projection formula implies that 
\[
\sum_{i \in I_{\tau}} \widetilde{b}_i \deg_{\widetilde{E}_i} \left( ((\pi^{\nu})^{*} \fL_{D_{\varphi, \Pi}})^d \right) = \sum_{j \in J_{\tau}} b_j \deg_{E_{j}}((\fL_{D_{\varphi, \Pi}})^d) = \fX \cdot  (\mathcal{D}_g+D_{\varphi, \Pi})^d \cdot \P^{\tau}.
\]

Let $h \coloneqq g+\varphi$. Let $h^{\tau}$ be the conewise linear function on the star fan $\Pi^{\tau}$ induced by $h$, and $D_{h^{\tau}}$ is the boundary divisor on $\P^{\tau}$ associated to $h^{\tau}$. Recall that $(\mathcal{D}_g+D_{\varphi, \Pi}) \cdot (\P^{\tau})=D_{h^{\tau}} \in \mathrm{CH}^{\bullet}(\P^{\tau})$, which implies further that $(\mathcal{D}_g+D_{\varphi, \Pi})^d \cdot \P^{\tau}=D_{h^{\tau}}^d$. Denote by $\fl(\tau)=\fl(h^{\tau})$ the element of the Chow ring $A^\bullet(\Pi^{\tau})$ associated to $h^{\tau}$.  Then, Theorem \ref{thm:comparison_chow_ring_tropical_algebraic_toric_varieties} together with Proposition \ref{prop:star_fan_tropical_model} implies that 
\[
\fX \cdot  (\mathcal{D}_g+D_{\varphi, \Pi})^d \cdot \P^{\tau}=\fX \cdot D_{h^{\tau}}^d=\deg_{\Pi^{\tau}}(\fl(\tau)^d). 
\]
Therefore, combining the above equations, we get
\begin{align*}
\Trop_*(\MA_{\omega, \NA}(\varphi\circ\Trop)) 
&= \Trop_*\left( \sum_{i \in I}  \widetilde{b}_i \deg_{\widetilde{E}_i} \left( ((\pi^{\nu})^{*} \fL_{D_{\varphi, \Pi}})^d \right) \, \delta_{v_{\widetilde{E}_i}}  \right) \\
&= \sum_{\tau \in \Pi_0} \,\,\sum_{i \in I_\tau} \widetilde{b}_i \deg_{\widetilde{E}_i} \left( ( (\pi^{\nu})^{*} \fL_{D_{\varphi, \Pi}}^d) \right) \, \delta_{\tau} 
= \sum_{\tau \in \Pi_0} \deg_{\Pi^{\tau}}(\fl(\tau)^d) \,     \delta_{\tau} = \omega_{\varphi}^d. 
\end{align*}
This proves the theorem. 
\end{proof}


\section{Intermediate degeneration of hypersurfaces} \label{sec:intermediate_degeneration}

We consider in this section the intermediate degenerations of Calabi--Yau hypersurfaces studied in~\cite{Li25Intermediate}. Li showed in \textit{loc. cit.} that the NA Calabi--Yau potential $u$ is given by the solution to an optimal transport problem, and described the structure of $u$. However, Li connects the optimal transport solution to the NA Calabi--Yau potential through complex methods: the connection is deduced from one of the main theorems of \cite{Li25Intermediate}, which states that the NA Calabi--Yau potential is the $C^0$-limit of complex Calabi--Yau potentials in this setting. In this section, we establish this connection directly, using the formalism of tropical \MongeA equations and the comparison theorem (Theorem~\ref{thm:comparison}).  We also give a more precise description of the structure of $u$ (Section~\ref{subsec:structure_of_u}).

\subsection{Hypersurfaces in Fano varieties}
We consider the set-up of \cite{Li25Intermediate} and use the notation from there. Let $\fanM$ be a Fano variety of dimension $n+1$ over the field of complex numbers, 
$\fanL$ a polarization on $\fanM$, $1\leq m\leq n-1$, and $d_0,d_1, \dots, d_m$ a sequence of positive integers such that 
$-\ssK_{\fanM}= (d_0+\dots + d_m)\fanL$. Let $\mathbb D = \{|t|<1\}$ be the unit disk in $\BC$, and $\mathbb D^* = \mathbb D\setminus\{0\}$.
Let $F_j \in H^0(\fanM, d_j\fanL)$ and $F \in H^0(\fanM, -\ssK_\fanM)$ be sufficiently generic so that the divisors $E_j = (F_j=0)$ and $E=(F=0)$ are all smooth, and the intersections are all transverse.
By Lefschetz hyperplane theorem, the intersection $\bigcap E_j$ is connected. 

Consider the family $(\X_t)_{t\in \mathbb D}$ of Calabi--Yau 
hypersurfaces in $\fanM$ given by 
\[
\X_t= \left( F_0\dots F_m + tF =0\right).
\] 
Denote by $\varX$ the corresponding smooth projective variety over $\valfield = \BC((t))$, endowed with the $t$-adic valuation. 
By an abuse of the notation, we denote also by $\fX$ the model of $\varX$ over $\valring$ induced from the family, with special fiber $\fX_0$, the fiber at $0$.  
Let $\varL$ be the induced polarization on $\varX$, and denote by $\fL$ the model over $\fX$ given by $\fanL$. Denote by $\theta_{\NA}$ the closed semipositive $(1,1)$-form on $\varX^{\an}$ corresponding to $\fL$. 

The essential skeleton $\Sk(\varX)$ of $\varX$ coincides with the dual complex of $\fX_0$, and is a simplex of dimension $m$ naturally identified with the standard simplex $\delta^{\std} \coloneqq  \{x \in \R^{m+1}_{\ge 0}\ |\ \sum_{j=0}^m  x_j=1 \}$. By the main theorem of \cite{BJ17}, the Calabi--Yau measures $\mu_{\mathrm{CY},t}$ on $\X_t$ converge to the Lebesgue measure on $\delta^{\std}$. We denote this limiting measure by $\ssub{\mu}!_{\mathrm{CY}, \NA}$. 

By an abuse of notation as in~\cite{Li25Intermediate}, we use the same letter $F_j$ to denote 
the induced section in $H^0(\varX, d_j\varL)$.
Let $d \coloneqq \prod_{j=0}^m d_j$, and set $G_j \coloneqq F_j^{d/d_j} \in H^0(\varX, d\varL)$.

\begin{prop}\label{prop:fano_embedding}
  Suppose that $\{F_j\}_{0 \le j \le m}$ are sufficiently generic. Then, one can take sufficiently generic sections $G_{m+1}, G_{m+2}, \dots G_{n}$  of $H^0(\varX, d\varL)$ such that the sections $G_0, \dots, G_n$ have no common zeros. In this case,
  \bens
  \iota \colon \varX &\longrightarrow& \BP^n \\
  x &\longmapsto& [G_0(x): \dots: G_n(x)]
  \eens
  is generically finite and surjective, and $\iota^{*} \CO(1)=\varL^{\otimes d}$. 
\end{prop}
\begin{proof} Follows from Bertini theorem.
\end{proof}

Denote by $\TP^n$ the tropical projective space of dimenision $n$. Define $g \colon \R^n \to \R$ by setting $g(x) \coloneqq \max \{0, x_0, \cdots, x_{n-1}\}$. Note that $\varL(g)=\CO(1)$ on $\P^n$. We  embed $\R^n$ into   $\TP^n$ by identifying $(x_0, \cdots x_{n-1})$ with $[x_0 : \dots : x_{n-1}: 0]$. Consider the diagram
\begin{equation}\label{eq:tropicaization1}
\begin{tikzcd}
  \R^{n+1} \arrow[d, "\mathfrak q"]\arrow[r, "\mathfrak p"] & \R^{n} \cong \rquot{\R^{n+1}}{\R(1, \dots, 1)} &  x=(x_0, \dots, x_n)  \arrow[d, mapsto]\arrow[r, mapsto] & (x_0-x_n, \dots, x_{n-1}-x_{n})\\
\R^{m+1} && (x_0, \dots, x_m)
\end{tikzcd}.
\end{equation}

Let $s \in H^0(\varX, k\varL)$ for some $k\in \N$, and let $Z(s)$ denote the divisor of $\varX$ associated to $s$. For $v \in \varX^{\an}$, we set $v(s) \coloneqq v(Z(s))$, where the latter is defined in Section \ref{subsec:NA_PL_functions}. Denote $\varX_o \coloneqq \iota^{-1}(\varT)$, where $\varT \subset \P^n$ is the big torus.  Note that $0 \le v(G_i)<+\infty$ for any $0 \le i \le n$. Therefore, we have the log map
\[
-\log|G| = (-\log|G_0|, \dots, -\log|G_n|) \colon \varX_o^{\an} \to \R_{\geq 0}^{n+1}, \quad v\mapsto (v(G_0), \dots, v(G_n)).
\]
Consider the tropicalization map $\Trop\colon \varX_o^{\an}\to \R^n$ induced by $\iota$ as in Proposition~\ref{prop:fano_embedding}. Then, we have $\Trop=\fp \circ (-\log|G|)$, with $\fp$ given in the diagram~\eqref{eq:tropicaization1}. 

Consider $\partial \R_{\ge 0}^{n+1}=\bigcup_{0 \le i \le n} \left\{x \in \R^n_{\ge 0} \st x_i=0\right\}$, and observe that $\fp|_{\partial \R_{\ge 0}^{n+1}}$ is bijective. Moreover,   $\Trop$ is surjective, and $(-\log|G|)(\varX_o^{\an})=\partial \R_{\ge 0}^{n+1}$.

Now, we define the weighted simplex
\[ 
\delta^{\wt} \coloneqq \left\{x \in \R^n_{\ge 0} \st \sum_{j=0}^m d_j x_j=d,\ x_{m+1}=x_{m+2} =\dots x_{n-1}=0 \right\} \subseteq \R^n.
\]
Note that $\dim \delta^{\wt}=m$. 

\begin{prop}
  Notation as above, $\Trop\rest{\Sk(\varX)}$ is injective, and we have
  \[\Trop(\Sk(\varX))=\delta^{\wt} \subset \R^n \subset \TP^n.\]
\end{prop}
\begin{proof} Each point $y=(y_0, \dots, y_m)$ of $\delta^{\std}=\Sk(\varX)$ corresponds to a quasimonomial valuations on $\valfield(\varX)$ which gives value $y_i$ to a local equation $z_i$ around the generic point of $(F_i=0)$ in $\fX$, for $i=0, \dots, m$, and gives value zero to a local equation around the generic point of $(G_{j}=0)$ for $j=m+1, \dots, n$. 
  Under the tropicalization map $\Trop$, the point $y$ is sent to  
  $(x_0, \dots, x_n) \in \R^n$ where $x_j=dy_j/d_j$ for $j=0, \dots, m$, and $x_j=0$ for $j=m+1, \dots, n-1$.
   This map identifies $\delta^{\std}$ with the simplex $\delta^\wt$.
\end{proof}

Let $\mu$ be a measure on $\varX^{\an}$ supported on the essential skeleton $\Sk(\varX^{\an})$. 
Let $\varphi_{\NA} \colon \varX^{\an}\to\R$ be the solution to the non-Archimedean Monge--Ampère equation verifying 
$\MA_{\theta, \NA}(\varphi_{\NA}) = \mu$. 

In \cite[Prop.\,3.8]{Li25Intermediate}, it is shown that there exists a function $\psi\colon \R^{m+1} \to \R$ such that $\varphi_{\NA} = \psi\circ(-\log|F|)$, where  $-\log|F|=(-\log|F_0|, \dots, -\log|F_m|) \colon \varX^{\an}\to \R^{m+1}$. Through the diagram~\ref{eq:tropicaization1}, the function $-\log|F|$ concides with the composition of  the linear map 
\[
\R^{m+1} \to \R^{m+1}, \qquad (y_0, \dots, y_m) \mapsto (x_0, \dots, x_m) \text{ with } x_j = dy_j/d_j.
\]
and $\fq \circ (-\log|G|)$. Therefore, there exists $\psi' \colon \R^{n+1} \to \R$ such that $\varphi_{\NA}=\psi' \circ (-\log|G|)$. Recall that $\fp$ is bijective on $(-\log|G|)(\varX_o^{\an})$. Therefore, we have the following.
\begin{prop}\label{prop:factorization}
  The potential $\varphi_{\NA}$ factors through the tropicalization map $\Trop$. That is, there exists $\varphi \colon \R^{n}\to \R$ such that $\varphi_{\NA} = \varphi\circ \Trop$. Moreover, $\varphi+g$ is convex on $\R^n$. 
\end{prop}

In the following, we set $u \coloneqq \varphi+g$, for the potential $\varphi$ given in the proposition.

\subsection{Legendre transform of $u$} 
Let $E=\R^n$, and $E^*$ be its dual, and denote by $\langle \cdot\,, \cdot\rangle\colon E^*\times E\to \R$ the duality pairing.  
Let $u=\varphi+g$ be as in Proposition \ref{prop:factorization}. For $x_0 \in E$, we define the subdifferential of $u$ at $x_0$ by 
\[
\partial u (x_0) \coloneqq \left\{y \in E^* \st u(x) \ge u(x_0)+\langle y, x-x_0 \rangle \right\} \subseteq E^*, 
\]
and denote its Legendre transform  $u^* \in \Conv( E^* )$ by 
\[
 u^* (y) \coloneqq \sup_{x \in E} (\langle y,x \rangle-u(x)), \quad y \in E.
\]
Denote by $u^{**} \in \Conv(E)$ the double Legendre transform of $u$.

Let 
\[ 
\Delta_n \coloneq \left\{y \in \R^n_{\le 0} \st \sum_{j=0}^{n-1} y_j \ge -1 \right\}. 
\]  
Denote by $\e_0, \dots, \e_{n-1}$ the standard basis of $\R^n$, and set $\e_{-1} \coloneq -(\e_0 + \e_1 + \dots +\e_{n-1})$.
Let $\Sigma$ be the fan of $\P^n$, with rays generates by $\e_{-1}, \e_0,\dots, \e_{n-1}$.

\begin{prop}  \label{prop:description_of_subdifferential}
  Let $x_0 \in E$ and $y_0 \in E^*$. We have
  \begin{enumerate}
    \item $y_0 \in \partial u(x_0)$ if and only if $u(x_0)+u^{*}(y_0)=\langle y_0, x_0 \rangle$.
    \item $\partial u(x_0) \subseteq \Delta_n$, and we have $u^{*}(y_0)<+\infty$ if and only if $y_0 \in \Delta_n$. 
    \item Suppose $y_0 \in \Delta_n$. Then, we have
    \[
      u^{*}(y_0)=\sup_{ x \in \delta^{\wt} } \bigl(\langle y_0, x \rangle - u(x)\bigr), \quad \text{ and } \quad u(x_0)=\sup_{ y \in \Delta_n } \bigl(\langle x_0, y \rangle - u^{*}(y)\bigr).
    \]
  \end{enumerate}
\end{prop}
\begin{proof} 
  (1) is a classical result in convex analysis, see e.g. \cite[Thm.\,23.5]{Roc97}. 
  
  Let $\mathrm{dom}(u^*) \coloneqq \left\{y \in E^* \st u^*(y) < +\infty \right\}$. Then, part (1) implies that  $\partial u(E)\subseteq \mathrm{dom}(u^*)$.  Since $\mathrm{dom}(g^*)=\Delta_n$, and $|u-g|=O(1)$, we have $\mathrm{dom}(u^*) =\mathrm{dom}(g^*)=\Delta_n$. Combined together, this proves part (2). 
  
  Since $u^{**}=u$ for $u \in \Conv(E)$, the second equality in (3) follows from the first.
  
  It remains to prove the first equality in (3). By domination principle for NA psh functions, we have
  \be \label{equation:real_domination_principle}
  \varphi=\sup \left\{ \psi \in \PSH_{\theta, \NA} (\varX^{\an}) \st  \psi \le \varphi \text{ on } \delta^{\wt} \right\}.
  \ee
  Denote
  \[
  \Conv_g(E) \coloneqq \left\{ v \in \Conv (E) \st |v-g|=O(1) \text{ on } E \right\} \subset \Conv(E).
  \]
  Note that for any $v \in \Conv_g(E)$, there exists a sequence $\{v_i\}_{i \ge 1} \subset \Conv_g \cap \PL(E)$ converging uniformly to $v$. Therefore, $(v-g) \circ \Trop \in \CPSH(\varX^{\an})$ by Theorem \ref{thm:comparison}. This yields
  \[
  u=\sup \left\{ v \in \Conv_g (E) \st \ v \le u \text{ on } \delta^{\wt} \right\}.
  \]
  
Define  $f_1 \colon E \to \R\cup\{+\infty\}$ by setting $f_1$ equals to $u$ on $\delta^{\wt}$, and $f_1$ equals to $+\infty$ otherwise. Then, $f_1^{**} \in \Conv(E)$ and $f_1^{**} \le f_1$. 
Let $f_2 \colon E^* \to \R\cup\{+\infty\}$ by setting $f_2(y) = \sup_{ x \in \delta^{\wt} } \bigl(\langle y_0, x \rangle - u(x)\bigr)$ for all $y \in \Delta_n$, and $f_2$ equals to $+\infty$ otherwise. Then, $f_2|_{\Delta_n}=f_1^*|_{\Delta_n}$, and $f_2 \ge f_1^*$ on $E^*$. 
Hence, $f_2^* \le f_1^{**} \le f_1$. That is to say, $f_2^* \le u$ on $\delta^{\wt}$.  On the other hand, since $f_2<+\infty$ on $\Delta_n$, we have $f_2^* \in \Conv_g(E)$. 

For any $v \in \Conv_g(E)$ satisfying $v \le f_1$,  we have $v^* \ge f_1^*$. Since $\{v^* <+\infty\}=\Delta_n$ and $f_1^*=f_2$ on $\Delta_n$, we have $v^* \ge f_2$, which implies further that $v=v^{**} \le f_2^*$. Therefore, Equation \eqref{equation:real_domination_principle} implies that $u=f_2^*$.  Now $f_1^* \le f_2$ implies that $f_1^{*}=f_1^{***} \le f_2^{**}$. Thus, $f_2\rest{\Delta_n}= f_1^{*}\rest{\Delta_n} \le f_2^{**}\rest{\Delta_n}$.  On the other hand, $f_2^{**} \le f_2$. 
Therefore, $u^{*}\rest{\Delta_n}=f_2^{**}\rest{\Delta_n}=f_2\rest{\Delta_n}$. Since $\{u^{*}<+\infty\}=\{f_2<+\infty\}=\Delta_n$, the first equality in (3) is proved. 
\end{proof}

Given a real number $t$ and a vector $s =(s_{m+1}, \dots, s_{n-1}) \in \R^{n-m-1}$, 
define 
\[
y(t,s) \coloneq (td_0, td_1, \dots, td_{m}, s_{m+1}, \dots, s_{n-1}) \in E^*. 
\]
For each point $y\in \Delta_n$, define 
\[
L_y \coloneqq \left\{y+y(t,s) \st t \in \R, s \in R^{n-m-1} \right\} \cap \Delta_n \subset \Delta_n.
\]
Note that $L_y$ is a polyhedron of dimension $n-m$.

\begin{prop}\label{prop:description_of_foliations} 
  Notation as above. Let $x_0 \in \delta^{\wt}$ and $y_0 \in \Delta_n$. Then, 
  \begin{enumerate}
    \item $\langle y(t, s), x_0 \rangle=td$.
    \item $u^{*}(y_0+ y(t,s)) = td+u^{*}(y_0)$, and  the function $y \mapsto \langle y, x_0 \rangle - u^{*}(y)$ is constant on $L_{y_0}$.
    \item  If $y_0 \in \partial u(x_0)$, then $L_{y_0} \subset \partial u(x_0)$. 
  \end{enumerate}
\end{prop}
\begin{proof} 
  Part (1) is a direct calculation. Part (2) follows directly from Proposition \ref{prop:description_of_subdifferential}\,(3). Part (3) follows from (2) and Proposition \ref{prop:description_of_subdifferential}\,(1). 
\end{proof}

Note that $\Delta_n$ has $(n+1)$ facets that we denote by $\Delta_{n,-1}, \dots \Delta_{n,n-1}$ given by 
\[
\Delta_{n,j} = \{y_j=0\} \cap \Delta_n \,\text{ for }\,0 \le j \le n-1, \quad \text{and} \quad  \Delta_{n,-1} = \Bigl\{ \sum_{j=0}^{n-1} y_j = -1 \Bigr\} \cap \Delta_n. 
\]
Define
\[
\Delta_{m+1} \coloneqq \left\{y \in \Delta_n \st y_{m+1}= y_{m+2} = \cdots =y_{n-1}=0\right\}.
\]
Similarly, we enumerate the facets of $\Delta_{m+1}$ as $\Delta_{m+1,j}$, $j=-1,0, \dots, m$.

Denote $(\delta^{\wt})^{\vee} \coloneqq \bigcup_{0 \le j \le m} \Delta_{m+1, j} \subset \Delta_m$. For each $y \in \Delta_n$, the intersection $L_y \cap \Delta_{m+1}$ is a nonempty segment. Furthermore, this segment intersects $(\delta^{\wt})^{\vee}$ at a unique point denoted by $p_1(y)$, and it intersects   $\Delta_{m+1, -1}$ at a unique point denoted by $p_2(y)$.

\subsection{Calculation of \MongeA measures} 

We have $\MA_{\theta,\NA}(\varphi_{\NA})=\MA_{\Trop}(u)$ on $\delta^{\wt}$, by Theorem \ref{thm:comparison}. Since $\deg \iota=d$ (for $\iota$ as in Proposition~\ref{prop:fano_embedding}), it follows that $\MA_{\Trop}(u)=d^n n! \MA_{\R} (u)$.

Let $0 \le i \le m$. Let $\pi_i$ denote the projection map that sends $(y_0, \cdots, y_{n-1})$ to the point $(y_i, y_{m+1}, y_{m+2}, \cdots, y_{n-1})$. Then, 
\[
\vol_{n-m}(\pi_i(L_0))=\frac{d_i}{(n-m)! d}\,.
\]
For $y \in \Delta_{m+1, i}$, we have $\pi_i(L_y)= (1+\sum_{i=0}^m y_i) \pi_i(L_0)$. This yields 
\[
\vol_{n-m}(\pi_i(L_y))= \frac{d_i}{(n-m)! d}  \left(1+\sum_{i=0}^m y_i \right)^{n-m}.
\] 
For a subset $S \subset (\delta^{\wt})^{\vee}$, let $L_S \coloneqq \bigcup_{y \in S} L_y$. Then, if $S \subseteq \Delta_{m+1, i}$, we get
\[
\vol_{n}(L_S)= \int_S \vol_{n-m}(\pi_i(L_y)) \ d \ssub{\mu}!_{\mathrm{Leb}}(y) = \int_{S} \frac{d_i}{(n-m)! d}  \left(1+\sum_{i=0}^m y_i \right)^{n-m} \ d\ssub{\mu}!_{\mathrm{Leb}}(y).
\]
Here, $\ssub{\mu}!_{\mathrm{Leb}}$ is the Lebsegue measure on $\Delta_{m+1, i}$.

Let $T$ be a subset of $\delta^{\wt}$. Proposition \ref{prop:description_of_foliations} implies that $\partial u(T)=L_{p_1(\partial u(T))} \subseteq \Delta_n$. Combining the equations above, we obtain
\begin{align}
\MA_{\theta, \NA}(\varphi_{\NA})(T) &= d^n\, n!\, \MA_{\R} (u) (T) = d^n\, n!\, \vol_n (\partial u(S_0)) =d^n\, n!\, \vol_n  (L_{p_1(\partial u(S_0))})  \\
&=   \frac{d^n\, n!}{(n-m)!}  \left(1+\sum_{i=0}^m y_i \right)^{n-m} \ d\mu  \label{equation:calculation_real_MA_measures}
\end{align}
where $\mu$ is the measure on $(\delta^{\wt})^{\vee}$  equal to $\frac{d_i}{d} \cdot \ssub{\mu}!_{\mathrm{Leb}}$ on $\Delta_{m+1,i}$ for each $0 \le i \le m$.  

\begin{remark}
  Up to a linear transform on $E^{*}$, $(\delta^{\wt})^{\vee}$ coincides with $\Delta^{\vee}$ defined in \cite{Li25Intermediate}. 
  Moreover, $p_1(\partial(S_0))$ coincides with $\nabla u(S_0)$ defined in \textit{loc.\ cit.}  Under this identification, Equation \ref{equation:calculation_real_MA_measures} matches the real \MongeA type measure defined in \cite[\S\,4.1]{Li25Intermediate}.
   This provides a direct comparison between the NA \MongeA measure and the real type \MongeA measure, whereas  this comparison was established in \cite{Li25Intermediate} via complex geometric methods.   
\end{remark}

\subsection{The structure of $u$} \label{subsec:structure_of_u}
Let $x_0 \in \delta^{\wt}$, such that $p_1(\partial u(x_0)) \subset \relint (\Delta_{m+1,i})$ for some $0 \le i \le m$. In this section, we describe the structure of $u$ near $x_0$.  

Take $y_0 \in p_1(\partial u(x_0))$ and consider $L_{y_0} \subseteq \Delta_n$. We have 
\[
L_{y_0} \cap \partial \Delta_{n} = \left(L_{y_0} \cap \Delta_{n,-1}\right) \cup \left(L_{y_0} \cap \Delta_{n,i}\right)  \cup \bigcup_{j=m+1}^{n-1}\left(L_{y_0} \cap \Delta_{n,j}\right),
\]
and all the intersections in the right hand side term are nonempty.

For $0 \le i \le n-1$, consider the standard basis element $\e_i$, and as before, set $\e_{-1}= -(\e_0 + \e_1 + \dots +\e_{n-1})$. Set $J \coloneqq \{-1, i, m+1, \cdots, n-1\}$, and for each $J_0 \subseteq J$, define $\Delta_{n, J_0} \coloneqq \bigcap_{j \in J_0} \Delta_{n, j} \subset \Delta_n$, and $\sssigma_{J_{0}} \coloneqq \mathrm{cone}(\e_j)_{j \in J_0} \subset E$.  The collection of cones
\[
\Sigma \coloneqq  \left\{ \sigma_{J_0} \st J_0 \subset J,\, |J_0| \le n-m \right\}
\]
defines a fan supported on $E$.

Let $h$ be the conewise linear function on $\Sigma$ defined by setting $h(\e_{-1})=1$ and $h(\e_j)=0$ for $j \in J \setminus \{-1\}$.

By Proposition~\ref{prop:description_of_foliations}\,(3), we have $L_{y_0} \subseteq \partial u(x_0)$. Moreover, Proposition \ref{prop:description_of_subdifferential}\,(2) implies that  $u(x_0)= \langle y' ,x_0\rangle -u^*(y') = \sup_{y \in \Delta_n} \ ( \langle y ,x_0\rangle -u^*(y))$ for any $y' \in L_{y_0}$. Let $e \in \relint(\sigma_{J_0})$ for $\sigma_{J_0} \in \Sigma$. Then, $\langle \cdot , e \rangle$ is a constant function equal to $h(e)$ on $\Delta_{n, J_0}$. Furthermore, \( \sup_{y \in \Delta_n} \langle y, e \rangle = h(e) \). On the other hand, $L_{y_0} \cap \Delta_{n, J_0}$ is nonempty. Therefore, for $y' \in L_{y_0} \cap \Delta_{n, J_0}$, we have 
\bens
u(x_0+e) &=& \sup_{y \in \Delta_n} \big( (\langle y, x_0 \rangle - u(y)) + \langle y, e \rangle \big)   \\
&=& \langle y', x_0 \rangle - u(y') + \langle y', e \rangle =u(x_0)+h(e).
\eens
There exists an open neighborhood $U$ of $x_0$ in $\delta^{\wt}$ such that $p_1(\partial u(x)) \subset \relint(\Delta_{m+1, i})$ for each $x \in U$. Therefore, we obtain that $u(x+e)=u(x)+h(e)$ for any $x \in U$ and $e \in |\Sigma|$.

\bibliographystyle{alpha}
\bibliography{bibliography1}
\end{document}